\documentclass[12pt]{article}

\usepackage[margin=1in]{geometry}
\usepackage{amsmath}
\usepackage{amsfonts}
\usepackage{amsthm}
\usepackage{mathtools}
\usepackage{hyperref}
\usepackage{amssymb}
\usepackage{color}
\usepackage[all,cmtip]{xy}
\newtheorem{thm}{Theorem}[section]
\newtheorem{lem}[thm]{Lemma}
\newtheorem{prop}[thm]{Proposition}
\newtheorem{cor}[thm]{Corollary}

\newtheorem{remark}[thm]{Remark}
\newtheorem{defn}[thm]{Definition}
\theoremstyle{plain}

\newcommand{\ddc}{\sqrt{-1}\partial\bar\partial}
\newcommand{\RR}{\mathbb R}
\newcommand{\Pol}{\operatorname{Pol}}
\newcommand{\one}{\mathbf 1}
\newcommand{\Id}{\mathrm{Id}}
\newcommand{\ac}{\mathrm{ac}}
\newcommand{\an}{\mathrm{an}}
\newcommand{\bir}{\mathrm{bir}}
\newcommand{\loc}{\mathrm{loc}}
\newcommand{\tr}{\operatorname{tr}}
\newcommand{\Vol}{\operatorname{Vol}}
\newcommand{\QP}{\mathrm{QP}}

\newcommand{\C}{\mathbb C}
\newcommand{\OO}{\mathcal O}
\newcommand{\Supp}{\operatorname{Supp}}

\newcommand{\np}[1]{\left\langle #1\right\rangle}
\numberwithin{equation}{section}

\makeatletter
\newcommand{\appendixheading}[3]{\begingroup
  \renewcommand{\@seccntformat}[1]{\appendixname{} \thesection.\enspace}
  \@startsection{section}{1}{\z@}
    {-3.5ex \@plus -1ex \@minus -.2ex}{2.3ex \@plus .2ex}
    {\centering\normalfont\large}
    [#1 (by #2)]{#1\\{\normalfont\normalsize (by #2)}}\label{#3}\endgroup}
\makeatother
\hypersetup{pdfauthor={Gao Chen, Junbang Liu, Sijie Nie, and Santai Qu}}

\begin{document}
\title{Birational critical slopes and cone duality}
\author{Gao Chen, Junbang Liu, Sijie Nie, and Santai Qu}
\date{}
\maketitle
\begin{center}
  \vspace{-2.5em}
  {\small Appendix by Yulun Xu\par}
\end{center}

\begin{abstract}

We study generalised Hessian quotient equations associated to two right-Noetherian polynomials in strict proper position. We prove that the critical Hessian quotient for currents can be computed using intersection numbers on all of its birational models. As a corollary, we extend Tosatti's transcendental Morse inequality to the $d$-volume and prove a duality theorem for the $d$-pseudoeffective cone.
\end{abstract}

\tableofcontents

\section{Introduction}\label{sec:intro}
One of the main motivations to study this paper is to extend the important results in gauge theory to complex Hessian-type equations. By the Donaldson-Uhlenbeck-Yau theorem \cite{DonaldsonAntiSelfDual,UhlenbeckYauHermitianYangMills}, every stable bundle admits a Hermitian-Einstein metric.
For a semistable bundle, the Seshadri filtration \cite{SeshadriUnitaryVectorBundles} has been extended to the most general case by Jacob \cite{JacobYangMillsLimit}. For an unstable bundle, Sibley \cite{SibleyYangMillsAsymptotics} proved that the Yang-Mills flow converges to the Harder-Narasimhan-Seshadri filtration \cite{HarderNarasimhanModuliSpaces}.

In a different direction, Yau's solution to the Calabi conjecture \cite{YauCalabiConjecture} brings attentions to the study of complex Monge-Amp\`{e}re equation. This was used by Demailly and P\u{a}un to characterize the K\"ahler cone \cite{DemaillyPaunKahlerCone}. Later, the pseudo-effective cone was also characterized in the projective case by Boucksom-Demailly-P\u{a}un-Peternell \cite{BoucksomDemaillyPaunPeternellPseudoeffectiveCone} and in the K\"ahler case by a more recent paper by Tosatti \cite{TosattiMorse}. Another main motivation to study this paper is to extend Tosatti's results to $d$-pseudoeffective classes.

The complex Monge-Amp\`{e}re equation is closely related to the $J$-equation introduced by Donaldson \cite{DonaldsonMomentMaps} through moment maps and by Chen \cite{ChenLowerBoundMabuchi} through the study of the Mabuchi energy. The smooth solvability of $J$-equation is now well understood through three equivalent aspects: the analytic subsolution theory by Song-Weinkove \cite{SongWeinkoveJFlow}, variational coerciveness criterion by Collins-Sz\'ekelyhidi \cite{CollinsSzekelyhidiJFlow}, and numerical criterion by the first author \cite{ChenJEquationDHYM}, and improved by Datar-Pingali \cite{DatarPingaliNumericalCriterion} and Song \cite{SongNakaiMoishezon}. In the semistable case, there are also many important new results \cite{MurakamiWeakSolutions, LiuSemistableJEquation, LiuBoundaryConeCondition, LiuFinitenessNullSubvarieties, FuZhangBoundaryJEquation, FangMaJNullLocus}. 

In the unstable case, Datar-Mete-Song \cite{DatarMeteSongMinimalSlopes} proposed that the concept of birational minimal slope: the infimum of the $J$-slope of big and nef classes on modifications. They conjectured the existence and uniqueness of a K\"ahler current solving the equation at this slope, and proved the case for K\"ahler surfaces. The second author \cite{LiuBirationalMinimalSlope} gave an analytic characterization of the birational minimal slope, and based on that, proved the existence, uniqueness, and smoothness outside a proper analytic subset in all dimensions.

In the paper, we want to understand this picture for a broader class of complex Hessian equations, including the $k$-Hessian equations, Hessian quotient equations, and Leung-Yau-Zaslow's deformed Hermitian-Yang-Mills equations \cite{LeungYauZaslowFourierMukai}, and we want to use them to extend Tosatti's results to $d$-pseudoeffective classes. The right-Noetherian polynomials introduced by Lin \cite{LinInverseSigmaConvexity,LinInverseSigmaSolvability} provide a unified algebraic framework for those Hessian equation in the top degree case. Fang-Ma \cite{FangMaGarding,FangMaIdealGarding,FangMaSpectral} extended this to lower degrees, and established the associated Fang-Ma-G\aa rding theory, which proves convexity properties that plays an important role in the elliptic estimates. 

Within this framework, the first and third authors, together with Xu \cite{ChenNieXuNumericalCriterion}, obtained numerical criterion on projective manifolds. This was extended to compact K\"ahler manifolds by Fu-Li-Zhang-Zhang \cite{FuLiZhangZhangNumerical}. For the analytic subsolution theory, this is established by Fang-Ma \cite{FangMaSpectral} and the second author with Xu \cite{LiuXuSolvabilityHessian}. The variational coerciveness theory was studied by the first three authors, Ghosh, and Wang \cite{ChenGhoshWangCoerciveness,ChenLiuNieCoerciveness}. And the geodesic theory was developed by Ghosh-Jin-Wang-Xu \cite{GhoshJinWangXuGeodesics}. Thus the stable case in this framework was done. The semistable case has also been studied in this general setting, by Fu-Li-Zhang-Zhang \cite{FuLiZhangZhangSemistableHessian}.

In this paper, we study the unstable case in the general setting and study its application to a cone duality theorem. Our first main theorem proves that the analytic critical slope is exactly equal to the birational critical slope in the case of full degree $d=n$. Moreover, the critical slope is attained by an admissible positive current. 
\begin{thm}\label{thm:main}
If $(X,\omega)$ is a K\"ahler manifold, $f_1,f_2$ are two monic right-Noetherian polynomials with the same degree $d=n$ such that $f_2\prec f_1$ strictly as in Definition \ref{def:proper-position}, and $[\chi]$ is $(f_2,\omega)$-big as in Defintion \ref{def:f2-big}. Then the critical slopes in Definition \ref{def:thresholds} satisfies
\[
 s_{\an}=s_{\bir}<1 .
\]
Moreover, there exists a positive current $T\in [\chi]$ such that the absolute continuous part with respect to the Lebesgue measure $T_{\ac}\in\overline\Upsilon_{g_{s_{\an}}}(\omega)$ a.e., where $\Upsilon_{g_{s_{\an}}}$ is the Fang-Ma-G\aa rding component of $f_{s_\an}=f_1-s_{\an}f_2$.
\end{thm}

Following Lemma 3.1 of \cite{ChenNieXuNumericalCriterion}, we can lift the pair $(f_1,f_2)$ with $d<n$ to top degree pairs $(f_{1,T},f_{2,T})$ in \eqref{eq:lifted-polynomials}.
Our second theorem shows that for $d<n$, the critical slope can be approximated by the critical slopes of $(f_{1,T},f_{2,T})$ as $T\to \infty$.

\begin{thm}\label{thm:lower-degree}
If $(X,\omega)$ is a K\"ahler manifold, $f_1,f_2$ are two monic right-Noetherian polynomials with the same degree $2\le d<n$ such that $f_2\prec f_1$ strictly, and $[\chi]$ is QP-$(f_2,\omega)$-big as in Defintion \ref{def:QP-big}. For every sufficiently large $T$, the pair $(f_{1,T},f_{2,T})$ satisfies the hypotheses of Theorem \ref{thm:main} after a shift. Its common critical slope $s_T$ satisfies
\[
 s_T\nearrow s_{\an}=s_{\bir}<1\qquad (T\to\infty).
\]
\end{thm}

We now turn to see some applications of the above theorems. 
Boucksom \cite{BoucksomVolume} defined the volume $\Vol([\chi])$ of a big $(1,1)$-class on a compact K\"ahler manifold by \eqref{eq:Boucksom-volume}. Using a Morse inequality on $\Vol([\chi])$, Boucksom-Demailly-P\u{a}un-Peternell \cite{BoucksomDemaillyPaunPeternellPseudoeffectiveCone} showed the duality between the pseudoeffective cone and movable cone on projective manifolds. Tosatti extended this result to the K\"ahler case in \cite{TosattiMorse}. We refer to these papers and the references therein for further background. 

Here, we consider the case $2\le d<n$. We apply Theorem \ref{thm:lower-degree} to $f_1=x^d-1$ and $f_2=x^d$. The G\aa rding branch for $f_2$ is
$\Gamma_d=\{\sigma_1>0,\ldots,\sigma_d>0\}$. Then we get the following:
\begin{cor}\label{cor:hessian-volume}
For $2\le d<n$, let $\mathcal E_{d,\omega,\QP}$ be the cone of $\QP$-$(x^d,\omega)$ big classes as in Defintion \ref{def:QP-big}, and suppose $[\chi]\in \mathcal E_{d,\omega,\QP}$. Define
\[
 \Vol_{d,\omega}([\chi]):=\sup_{(\pi,D)}\int_Y L^d[\pi^*\omega]^{n-d},
\]
where $\pi:Y\to X$ is a modification, $D$ is an effective real divisor on $Y$, and $L=[\pi^*\chi]-[D]$ is $(x^d,\pi^*\omega)$-nef. Then $0<\Vol_{d,\omega}([\chi])<\infty$ and
\begin{equation}\label{analytic-volume}
 \frac{\Vol_{d,\omega}([\chi])}{\int_X\omega^n}=\sup\{v\in\RR:\ \exists\, T\in [\chi]\ \text{quasi-positive with }T_{\ac}\in\Gamma_d\,\,\text{and}\,\, T_{\ac}^d\wedge\omega^{n-d}\ge v\omega^n\,\,\text{a.e.}\}.
\end{equation}
\end{cor}
This is a natural extension of Boucksom's volume function \cite{BoucksomVolume}. Then we can extend Tosatti's transcendental Morse inequality \cite{TosattiMorse} to the $d$-positive case, see Theorem \ref{morse inequality}.

\begin{thm}\label{thm:dual}
The $d$-pseudoeffective cone $\mathcal E_{d,\omega}$ and the $d$-movable cone
$\mathcal M_{d,\omega}$, both defined in Definition \ref{def:d-classes}, are dual under the Poincar\'e pairing.
\end{thm}

As a biproduct, we also prove the analogy of other two parts of Corollary 1.2 of \cite{TosattiMorse}; see Theorem \ref{thm:orthogonality} and Theorem \ref{thm:gradient} in Section \ref{sec:hessian-volume}.

Section \ref{sec:geom} collects all definitions, recalls known results in the literature, and proves several useful lemmas. Section \ref{sec:reg} uses the Bergman regularization to prove $s_{\rm an}\le s_{\rm bir}$ following Demailly \cite{DemaillyRegularization} and the second author \cite{LiuBirationalMinimalSlope}. Section \ref{sec:lower} proves $s_{\rm an}\ge s_{\rm bir}$ using the estimates on the penalized equation due to Yulun Xu, and Lamari’s criterion developed by \cite{TosattiMorse} and \cite{FuLiZhangZhangNumerical}. Since Xu thinks it is too small to be a single paper, we include it in the appendix. Section \ref{sec:degree-raising} uses cone inclusion lemmas to prove a variant of Theorem \ref{thm:lower-degree} which we assume the $f_{2,T}$-nef instead of $f_2$-nef. 

To remove the $f_{2,T}$-nef assumption in Section \ref{sec:degree-raising},
The key ingredient in this paper is the approximation theorem in Section \ref{sec:lower-models}. 
More precisely, Theorem \ref{thm:model-approx} shows that every admissible $f_2$-nef
model $(\pi\colon Y\to X, L)$ can be approximated by $f_{2,T}$-nef models
with approximating all intersection numbers $\int_YL^k(\pi^*\omega)^{n-k}$
of order $0\leq k\leq d$.  The difficulty is that a curve $C$ contracted
by $\pi$ may have $L\cdot C<0$.  Since $\pi^*[\omega]\cdot C=0$, adding
a multiple of $\pi^*[\omega]$ cannot remove this obstruction to nefness.
By using the structure theory on the space of curves on compact K\"ahler manifolds,
the main geometric step is to show the images of all such negative curves 
lies in a countable union of analytic sets of dimension less than $n-d$; see Lemma \ref{negative fiber}. 
This dimension bound allows us, after perturbing $L$ and passing to higher modifications, 
to perturb further by an effective divisor whose support maps to a subset of $X$ dimension
less than $n-d$.  This correction makes the perturbed class nef after
adding a multiple of the pullback of $[\omega]$, while preserving the
intersection numbers of orders $0\le k\le d$ needed for the slope.

Finally, in Section \ref{sec:hessian-volume}, using the characterization of the $d$-volume in Corollary \ref{cor:hessian-volume} and the mass concentration technique from \cite{TosattiMorse} and \cite{FuLiZhangZhangNumerical}, we prove the Morse inequality for the Hessian volume and then prove our cone duality Theorem \ref{thm:dual} similar to \cite{BoucksomDemaillyPaunPeternellPseudoeffectiveCone} and \cite{TosattiMorse}. 

In the final round of review before submitting this paper to arXiv, we are informed by ChatGPT dot that our paper is closely related to the recent preprint by Pang-Sun-Wang-Zhou \cite{PangSunWangZhouOptimalIntegrability}. So we decide to add Section \ref{sec:volume-equivalence} without changing any other parts of this paper.

\paragraph{Declaration on the use of AI.}
The main idea of using the Bergman approximation as in \cite{LiuBirationalMinimalSlope}, the Lamari-type characterization as in \cite{TosattiMorse} and \cite{FuLiZhangZhangNumerical}, the envelop method as in \cite{XuRegularizationHolder}, the degree-lifting method as in \cite{ChenNieXuNumericalCriterion}, the Transcendental Morse inequality as in \cite{TosattiMorse} and several algebraic geometry techniques is due to the authors. ChatGPT 6.2 Astra generated the first draft of this paper based on our inputs of these ideas. Then we reconstructed many proofs, removed  unnecessary steps, and added many missing details to make this paper readable for mathematicians. We take full responsibility for all mathematical arguments and conclusions in the current version.

\section{Preliminaries}\label{sec:geom}
We recall the polynomial conventions and geometric setup used in
\cite{LinInverseSigmaConvexity, FangMaGarding, FangMaIdealGarding, ChenGhoshWangCoerciveness}, introduce several definitions, and prove several useful lemmas in this section. By assumption, $(X,\omega)$ is a compact connected K\"ahler manifold of complex dimension $n$, and $\chi$ is a smooth real closed $(1,1)$-form.

We first recall the definition of right-Noetherian polynomials:

\begin{defn}[Definition 2.1 of \cite{LinInverseSigmaConvexity}]
\label{def:right-Noetherian}
Let $f\in\RR[x]$ be a polynomial with degree $1\le d\le n$ and positive leading coefficient. We call $f$
\emph{right-Noetherian} if the largest real root $r(f^{(k)})$ of $f^{(k)}$ exists for every $0\le k\le d-1$ and
\begin{equation}\label{eq:monotone-root-sequence}
 r(f)\ge r(f')\ge\cdots\ge r(f^{(d-1)}).
\end{equation}
For $d\ge2$, $f$ is \emph{strictly right-Noetherian} if $r(f)>r(f')$.
\end{defn}
By abuse of notations, sometimes we require the polynomial be monic. This can always be achieved by the multiple of a positive constant.

Next we recall the definition of proper position in \cite{FangMaGarding} and its strict version as in \cite{ChenGhoshWangCoerciveness}.

\begin{defn}[Theorem 10.12 of \cite{FangMaGarding}, Section 3 of \cite{ChenGhoshWangCoerciveness}]
\label{def:proper-position}
Let $f_1,f_2$ be monic right-Noetherian polynomials of degree $d$. We say that $f_2$ and $f_1$ are \emph{in proper position}, and write $f_2\prec f_1$, if, for every $0\le k\le d-1$,
\begin{equation}\label{eq:univariate-proper-position}
 r(f_2^{(k)})\le r(f_1^{(k)}),\qquad \text{and }
 f_1^{(k)}(x)\le 0\quad\text{for }r(f_2^{(k)})\le x<r(f_1^{(k)}).
\end{equation}
We say that $f_2\prec f_1$ strictly if in addition,
\begin{equation}\label{eq:strict-proper-position-pole}
 \lim_{x\downarrow r(f_2)}\frac{f_1(x)}{f_2(x)}=-\infty.
\end{equation}
\end{defn}

Now we introduce the polarization for $f_2\prec f_1$ strictly. We define
\begin{equation}\label{eq:forms}
\begin{aligned}
 f_i(x)&=\sum_{k=0}^d c_k^{(i)}\binom nk x^k,\qquad
 g_i(\lambda)=\Pol_n f_i(\lambda)=\sum_{k=0}^d c_k^{(i)}\sigma_k(\lambda),\\
 G_i(\chi,\omega)&=\sum_{k=0}^d c_k^{(i)}\binom nk \chi^k\wedge \omega^{n-k},
\end{aligned}
\end{equation}
where $\sigma_k$ is the elementary symmetric polynomial with $\sigma_0=1$. For $s<1$, set $f_s=f_1-sf_2$ and $g_s=\Pol_n f_s=g_1-sg_2$. 

The following theorem is one of the main theorems in \cite{FangMaIdealGarding}:
\begin{thm}[Theorem 8.2 of \cite{FangMaIdealGarding}]
If $f$ is monic right-Noetherian, then $g=\Pol_n(f)$ is ideal
Fang-Ma-G\aa rding. In other words, there exists a unique convex connected component $\Upsilon_g$ of $\{g>0\}$ which passes the positive-ray test (PRT)
\begin{equation}\label{eq:PRT}
 \Upsilon_g+\RR_{\ge0}^n\subseteq\Upsilon_g.
\end{equation}
The same conclusions hold for every nonzero partial derivative
$\partial_I g:=(\prod_{j\in I}\partial_j)g$, with
$\partial_{\varnothing}g=g$. Moreover,
$\Upsilon_{\partial_I g}\subseteq\Upsilon_{\partial_J g}$
whenever $I\subseteq J\subseteq\{1,\ldots,n\}$ and
$\partial_Jg\not\equiv0$. For a positive constant polynomial $c$,
we define $\Upsilon_c=\RR^n$. The connected component $\Upsilon_g$ is called the Fang-Ma-G\aa rding component of $g$. We also denote $\Upsilon^k_g:=\cap_{|I|=k}\Upsilon_{\partial_Ig}$. 
\end{thm}

When $d=n$. We can shift both $f_i$ and $\chi$ to $\tilde{f_i}(x) = f_i(x-c_{n-1}^{(2)})$ and $\tilde\chi = \chi+c_{n-1}^{(2)}\omega$.
So we can without loss of generality assume that $c_{n-1}^{(2)}=0$. This implies that $\Upsilon_{g_2}\subset \Upsilon^{n-1}_{g_2}=\RR_{>0}^n$, which makes our statements easier. 

Recall the following theorem proved in \cite{FangMaGarding} and \cite{ChenGhoshWangCoerciveness}:
\begin{thm}[Theorem 6.14 of \cite{FangMaGarding} and Proposition 3.1 of \cite{ChenGhoshWangCoerciveness}]
\label{Monotonicity}
$f_2\prec f_1$ implies
\begin{equation}\label{eq:polarized-proper-position}
 \Upsilon_{g_1}=\Upsilon_{g_2}\cap\{g_1>0\},\qquad
 \partial_j\!\left(\frac{g_1}{g_2}\right)
 =\frac{g_2\partial_jg_1-g_1\partial_jg_2}{g_2^2}\ge0
 \quad\text{on }\Upsilon_{g_2}.
\end{equation}
If $f_2\prec f_1$, then $f_2\prec f_1$ strictly if and only if $\partial_j(\frac{g_1}{g_2})>0$ on $\Upsilon_{g_2}$.
\end{thm}

The slope studied in this paper is the Hessian quotient
\[
 F=g_1/g_2\ \text{ on }\Upsilon_{g_2},\qquad
 F_\omega(\chi)=F(\lambda(\omega^{-1}\chi)),
\]
where $\Upsilon_{g_2}$ is the Fang-Ma-G\aa rding component of $g_2$. 

\begin{prop}\label{prop:level-sets}
Assume that $f_2,f_1$ are univariate monic right-Noetherian polynomials of the same degree $d$, and $f_2\prec f_1$ strictly. Then for any $s<1$, the linear combination $f_s=f_1-sf_2$ is strictly right-Noetherian, and $f_2\prec f_s$ strictly. Moreover,
\[
\Upsilon_{g_s}=\Upsilon_{g_2}\cap \{F>s\}, \quad \bar\Upsilon_{g_s}=\Upsilon_{g_2}\cap \{F\ge s\}.
\]
\end{prop}
\begin{proof}
By reading the proof of Lemma 3.4 and Proposition 4.1 of \cite{ChenGhoshWangCoerciveness}, we see that the strongly strict proper position condition there can be replaced by strict proper position.
\end{proof}

Now we make several definitions about the cohomology classes. We start with the big class:
\begin{defn}\label{def:f2-big}
Suppose that $d=n$. We call $[\chi]$ a $(f_2,\omega)$ big class, if there exists a positive current $\Theta\in[\chi]$ and $\delta>0$ such that
\begin{equation}\label{eq:full-degree-margin}
 \Theta_{\ac}-2\delta\omega\in\overline\Upsilon_{g_2}(\omega)\qquad\text{almost everywhere on }X.
\end{equation}
\end{defn}
Here $\Theta_{\rm ac}$ is the absolutely continuous part of $\Theta$ with respect to the Lebesgue measure. 
When $f_2=x^n$, then $[\chi]$ is $(f_2,\omega)$ big if and only if it is big in the classical case.

When $d<n$, we cannot expect $\Upsilon_{g_2}\subset \RR_{>0}^n$. Instead, we have to add the condition that $\Theta$ is quasi-positive, i.e., there exists $M>0$ such that $\Theta+M\omega$ is a positive current. 
\begin{defn}\label{def:QP-big}
If $(X,\omega)$ is a K\"ahler manifold, and $\chi$ is a real closed (1,1)-form, then we call $[\chi]$  a QP-$(f_2,\omega)$ big class, if there exists a quasi-positive current $\Theta\in[\chi]$ and $\delta>0$ such that
\begin{equation}\label{margin}
 \Theta_{\ac}-2\delta\omega\in\overline\Upsilon_{g_2}(\omega)\qquad\text{almost everywhere on }X.
\end{equation}
\end{defn}
If there exists a smooth form $\chi_\varphi=\chi+\ddc\varphi$ such that $\chi_\varphi\in\Upsilon_{g_2}(\omega)$ everywhere, then $\chi$ is QP-$(f_2,\omega)$ big by compactness.

\begin{defn}
    Let $X$ be a compact K\"ahler manifold.  A \emph{smooth K\"ahler modification} 
    (or just a \emph{modification}) of $X$
    is a proper bimeromorphic morphism $\pi\colon Y\to X$
    from a compact K\"ahler manifold $Y$.
\end{defn}

We are ready to define the critical slopes:
\begin{defn}\label{def:thresholds}
Suppose that $[\chi]$ is a QP-$(f_2,\omega)$ big class.
\begin{enumerate}
  \item We define the analytic critical slope as
\[
 s_{\an}=\sup\{s<1:\ \exists\, T\in [\chi]\ \text{quasi-positive with }T_{\ac}\in\overline\Upsilon_{g_s}(\omega)
       \quad\text{a.e.}\}.
\]
\item 
For a smooth K\"ahler modification $\pi:Y\to X$ and an effective real divisor $D$ on $Y$, put $L=[\pi^*\chi]-[D]$. We say that $L$ is \emph{$(f_2,\pi^*\omega)$-nef} if there are a Kähler form $\kappa$ on $Y$, $\varepsilon_j\downarrow0$, and smooth closed forms $\chi_j\in\Upsilon_{g_2}(\pi^*\omega+\varepsilon_j\kappa)$ with $[\chi_j]\to L$.
\item We define the birational critical slope as
\begin{equation}\label{eq:bir}
 V_i(L)=\int_Y G_i(L,[\pi^*\omega]),\qquad
 s_{\bir}=\sup_{(\pi,D)}\frac{V_1(L)}{V_2(L)},
\end{equation}
where the supremum is over all $(\pi,D)$ such that $L$ is $(f_2,\pi^*\omega)$-nef and $V_2(L)>0$.
\end{enumerate}
\end{defn}

Next we define the degree lifting. For lower-degree case $1\le d<n$, following Lemma 3.1 of \cite{ChenNieXuNumericalCriterion}, we lift the pair $(f_1,f_2)$ to the full degree by multiplying a term $(x+T)^{n-d}$. For $i=1,2$, and $s<1$, define the lifted polynomials and their $n$-variable polarizations by
\begin{equation}\label{eq:lifted-polynomials}
\begin{aligned}
 f_{i,T}(x)&=(x+T)^{n-d}f_i(x), & g_{i,T}&=\Pol_n f_{i,T},\\
 f_{s,T}(x)&=(x+T)^{n-d}f_s(x), & g_{s,T}&=\Pol_n f_{s,T}.
\end{aligned}
\end{equation}
Then $f_{s,T}=f_{1,T}-sf_{2,T}$ and $g_{s,T}=g_{1,T}-sg_{2,T}$. Write $F_T=g_{1,T}/g_{2,T}$ on $\Upsilon_{g_{2,T}}$.

Then we make the following definitions.
\begin{defn}\label{def:d-classes}
For a K\"ahler form $\omega$,  a closed real (1,1)-current $\Theta$ is called a \emph{$d$-positive} current if \[\Theta\wedge\xi_1\wedge\ldots\wedge\xi_{d-1}\wedge\omega^{n-d}\ge 0\] for all smooth real (1,1)-forms $\xi_i\in\Gamma_d(\omega)$ which are allowed to be non-closed.
A real $(1,1)$-class $[\chi]$ is called a \emph{$d$-pseudoeffective} class if it contains a $d$-positive current. We denote $\mathcal E_{d,\omega}$ as the cone of $d$-pseudoeffective classes. A class $[\chi]$ is called a \emph{$d$-big} class if $[\chi-\delta\omega]$ is $d$-pseudoeffective for some $\delta>0$. Finally, we define $\mathcal M_{d,\omega}$ as the closed convex cone generated by the classes
$\pi_*(L_1\cdots L_{d-1}[\pi^*\omega]^{n-d})$, where $\pi:Y\to X$ ranges over smooth Kähler modifications and the $L_i$ are $(x^d,\pi^*\omega)$ nef on $Y$.
\end{defn}

To motivate the definition of $d$-volume, now we recall the volume $\Vol([\chi])$ of a big $(1,1)$-class on a compact K\"ahler manifold defined and proved by Boucksom \cite{BoucksomVolume} to have a birational characterization as \begin{equation}\label{eq:Boucksom-volume}
 \Vol([\chi])=\sup_{\substack{T\in[\chi]\\T\ge0}}\int_X T_{\ac}^n=\sup_{\substack{\pi:Y\to X,\ D\ge0, 
       \pi^*[\chi]-[D]\\ \text{big and nef}}}
       \int_Y\bigl(\pi^*[\chi]-[D]\bigr)^n.
\end{equation}
Here $T$ ranges over closed positive $(1,1)$-currents, $\pi:Y\to X$ over smooth K\"ahler modifications, and $D$ over effective real divisors on $Y$. 

Finally, we prove several lemmas:
\begin{lem}\label{finite}
Let $\Upsilon$ be a closed subset of $[0,\infty)^n$ which passes PRT. For any $\delta>0$, the cover 
\[\Upsilon \subset \bigcup_{\lambda \in \Upsilon} (\lambda-\delta\one + \RR_{>0}^n)\]
has a finite subcover.
\end{lem}
\begin{proof}
We first compactify $[0,\infty)^n$ to $[0,\infty]^n$. For example, we can embed $\lambda_i\in [0,\infty)$ to $\mu=(\arctan\lambda_i)_{i=1}^n \in [0,\frac{\pi}{2})^n$ and then take the closure to get $\mu\in [0,\frac{\pi}{2}]^n$. Then 
\[\overline{\{\mu=\arctan(\lambda_i),\lambda\in\Upsilon\}}\subset \bigcup_{\lambda \in \Upsilon} \{\mu\in[0,\frac{\pi}{2}]^n: \mu_i>\arctan(\lambda_i-\delta),\forall i\}\]
is an open cover of a compact subset of $[0,\frac{\pi}{2}]^n$, where we use the subspace topology on $[0,\frac{\pi}{2}]^n$ to define the closure and openness. So it has a finite subcover, which implies that $\Upsilon$ also has a finite subcover.
\end{proof}

\begin{lem}
\label{lem:Finite-perturbation}
If $A, C$ are positive definite, $B$ is Hermitian, and $M>0$ is a constant such that $MA-B$ is positive semi-definite. Then \[\lambda_i((A+C)^{-1}(B+MC))\ge \lambda_i(A^{-1}B)\] for all $i=1,2,\ldots,n$, where $\lambda_i$ means the $i$-th largest eigenvalue.
\end{lem}
\begin{proof}
By the Courant-Fischer-Weyl min-max principle,
\[
\lambda_i\!\left((A+C)^{-1}(B+MC)\right)
= M - \min_{\dim V=i}\ \max_{0\ne x\in V} \frac{x^*(MA-B)x}{x^*Ax+\,x^*Cx}.
\]
\[
\lambda_i\!\left(A^{-1}B\right)
= M - \min_{\dim V=i}\ \max_{0\ne x\in V} \frac{x^*(MA-B)x}{x^*Ax}.
\]
\end{proof}

We can combine them to prove the following proposition:
\begin{prop}
\label{prop:PRT-perturbation}
Let $C_T$ be any real number, and $\Upsilon$ be a closed symmetric subset of $[-C_T,\infty)^n$ which passes PRT. For any constant $N>0$, there exists another constant $\varepsilon>0$ such that if $A, C$ are positive definite, $B$ is Hermitian with $\lambda(A^{-1}B)\in\Upsilon$, and $C-NA$ is positive semi-definite. Then we have
\[\lambda((A+\varepsilon C)^{-1}(B+C))\in \Upsilon.\]
\end{prop}
\begin{proof}
Applying Lemma \ref{finite} to $\Upsilon+C_T\one$ with $\delta=N/2$ and translating back, we obtain points $\lambda^{(1)},\ldots,\lambda^{(k)}\in\Upsilon$ such that
\[
\Upsilon\subseteq\bigcup_{\alpha=1}^k
\bigl(\lambda^{(\alpha)}-\delta\one+\RR_{>0}^n\bigr).
\]
Choose $M>0$ such that $\lambda_i^{(\alpha)}\le M$ for every $\alpha$ and $i$, and define $\varepsilon=\frac{1}{2M}$.

Now we simultaneously diagonalize $A=I$ and
$B=\operatorname{diag}(\lambda_1,\ldots,\lambda_n)$. Then there exists $\lambda^{(\alpha)}$ such that $\lambda_i>\lambda^{(\alpha)}_i-\delta$ for every $i$. Define $D=\operatorname{diag}(\lambda^{(\alpha)}_1,\ldots,\lambda^{(\alpha)}_n)$. Then
\[
B+C\ge D-\delta I+C\ge D+\tfrac12 C=D+\varepsilon MC.
\]
By the Courant-Fischer-Weyl min-max principle and Lemma \ref{lem:Finite-perturbation}, we get
\[
\lambda_i\bigl((I+\varepsilon C)^{-1}(B+C)\bigr)
\ge \lambda_i\bigl((I+\varepsilon C)^{-1}(D+\varepsilon MC)\bigr)
\ge \lambda_i(D)
\]
for every $i$. This finishes the proof since $\Upsilon$ is symmetric and passes PRT.
\end{proof}

Another useful proposition is the following:
\begin{prop}
\label{prop:rescaling}
Let $\Upsilon$ be a closed symmetric subset of $[0,\infty)^n$ which passes PRT. For any $\delta>0$, there exists $\varepsilon$ such that for all $\lambda\in\Upsilon$, we have $(1-\varepsilon)\lambda+\delta\one\in\Upsilon$.
\end{prop}
\begin{proof}
By Lemma \ref{finite}, there exists $\lambda^{(\alpha)}\in \Upsilon$ such that
\[
\Upsilon\subseteq\bigcup_{\alpha=1}^k
\bigl(\lambda^{(\alpha)}-\frac{\delta}{2}\one+\RR_{>0}^n\bigr).
\]
Then we choose $\varepsilon$ sufficiently small such that
$(1-\varepsilon)\lambda_i^{(\alpha)}+\frac{\delta}{2}\ge \lambda_i^{(\alpha)}$ for all $\alpha$ and all $i$.
\end{proof}

\section{Bergman approximations}\label{sec:reg}

In this section, we assume that $d=n$, and after the shift, we have $\Upsilon_{g_2}\subset \RR_{>0}^n$.

We adapt the Bergman regularization in \cite[Section 3]{LiuBirationalMinimalSlope}, which originates from the work of Demailly \cite{DemaillyRegularization}, to the closed convex superlevel sets $\bar\Upsilon_{g_s}$. For the local estimates, we add a large positive quadratic term to the Bergman weight. After subtracting it, the Hessian belongs to $\bar\Upsilon_{g_s}$ up to an arbitrarily small error. We then glue the local approximations and use the margin current $\Theta$ to absorb this error while returning to the original class. 

In this paper, we call a $\chi$-psh potential $\varphi$ has \emph{logarithmic singularity} if there is a principalization $\pi:Y\to X$ on which $\varphi\circ\pi$ is locally a positive multiple of the logarithm of the squared absolute value of a divisor equation plus a smooth function.

\begin{thm}\label{thm:reg}
Let $\chi_\varphi=\chi+dd^c\varphi$ be a positive current with $(\chi_\varphi)_{\ac}\in \bar\Upsilon_{g_s}(\omega)$ almost everywhere for some $s<1$. For every sequence $s_j<s$ with $s_j\uparrow s$, there are potentials $\varphi_j$ such that $\chi_{\varphi_j}=\chi+dd^c\varphi_j$ is a positive current which  is smooth outside a proper subvariety $Z_j$ and
\[
 \varphi_j\longrightarrow\varphi\ \text{in }L^1,\qquad
 \chi_{\varphi_j}\in\bar\Upsilon_{g_{s_j}}(\omega)
 \quad\text{on }X\setminus Z_j .
\]
Moreover, there exist principalizations $\pi_j:Y_j\to X$ and effective real divisors $D_j=\sum_k d_{jk}D_{jk}$ on $Y_j$ such that
\[\pi_j^*\varphi_j-\sum_k \frac{d_{jk}}{2\pi}\log|z_{D_{jk}}|_{h_{D_{jk}}}^2\] is smooth and by the Poincar\'e-Lelong equation, $\pi_j^*\chi_{\varphi_j}-[D_j]$
is a smooth closed semi-positive form. 
\end{thm}

\subsection{A local Bergman estimate}
Let $\Omega\Subset\C^n$ be bounded and pseudoconvex, and $\omega_0$ denote the Euclidean metric on $\C^n$. Write $D\bar D v=(\partial^2 v/\partial z_i\partial\bar z_j)_{i,j=1}^n$ for the complex Hessian of $v$. We recall Demailly's local Bergman kernel construction \cite{DemaillyRegularization}. For $w\in\operatorname{PSH}(\Omega)$, $w\not\equiv-\infty$, and $m>0$, consider the Hilbert space \[
 \mathcal H_m=\left\{f\in\OO(\Omega):
 \|f\|_m^2:=\int_\Omega |f|^2e^{-mw}\,\omega_0^n<\infty\right\},
\]
with inner product
\[
 \langle f,g\rangle_m=\int_\Omega f\overline g\,e^{-mw}\,\omega_0^n.
\]
Then the Bergman kernel $K_{m,w}(\cdot,p)\in\mathcal H_m$ is defined by
\begin{equation}\label{eq:reproducing-property}
 f(p)=\langle f,K_{m,w}(\cdot,p)\rangle_m
     =\int_\Omega f(z)\overline{K_{m,w}(z,p)}e^{-mw(z)}\,\omega_0^n(z),
\end{equation}
for all $f\in\mathcal H_m$.
For any orthonormal basis $(\sigma_\ell)$ of $\mathcal H_m$, the Bergman kernel can also be written as
\[
 K_{m,w}(z,p)=\sum_{\ell\ge1}\sigma_\ell(z)\overline{\sigma_\ell(p)},
\]
where the series and its derivatives converge locally uniformly. The diagonal restriction of the Bergman kernel can also be written as
\[
 K_{m,w}(p,p)=\|K_{m,w}(\cdot,p)\|_m^2
            =\sup_{\|f\|_m\le1}|f(p)|^2.
\]
When $K_{m,w}(p,p)>0$, the supremum is attained by the normalized kernel
\[
 k_p(z)=\frac{K_{m,w}(z,p)}{\sqrt{K_{m,w}(p,p)}},\qquad
 \|k_p\|_m^2=\int_\Omega |k_p|^2e^{-mw}\,\omega_0^n=1.
\]
If $K_{m,w}(p,p)=0$, every function in $\mathcal H_m$ vanishes at $p$.

The local Bergman approximation to $w$ is
\begin{equation}\label{eq:local-Bergman-approximation}
 \varphi_m(w)(z)=\frac1m\log K_{m,w}(z,z)
         =\frac1m\log\sum_{\ell\ge1}|\sigma_\ell(z)|^2.
\end{equation}
It is smooth outside the singular locus $\varphi_m(w)(z)=-\infty$. The same definitions and identities hold when $\omega_0^n$ is replaced by a smooth positive volume form $dV$. We write it as $K_{\Omega,m,w,dV}$.

The following lemma is essentially contained in the proof of \cite[Lemma 3.3]{LiuBirationalMinimalSlope}. 

\begin{lem}\label{bergman-inverse}
Suppose $w\in C^\infty(\Omega)$ and $D\bar D w$ has a uniform positive lower bound on $\Omega$. For every $m>0$ and $p\in\Omega$ with $K_{m,w}(p,p)>0$, one has $\bigl(D\bar D \varphi_m(w)\bigr)_p>0$ and
\begin{equation}\label{inverse}
 \bigl(D\bar D \varphi_m(w)\bigr)_p^{-1} \le \int_\Omega (D\bar D w)^{-1}\,|k_p|^2e^{-mw}\,\omega_0^n,
\end{equation}
where $A \le B$ means that $B-A$ is positive semi-definite.
\end{lem}

\begin{proof}
    Choose an orthonormal basis $(\sigma_j)$ of $\mathcal H_m$ with $\sigma_1=k_p$. Then $\sigma_j(p)=0$ for $j\geq 2$ by \eqref{eq:reproducing-property}. Then direct computation shows that \[
    m\bigl(\partial_v\bar \partial_v \varphi_m(w)\bigr)_p=\frac{\sum_{j\geq 2}|\partial_v\sigma_j(p)|^2}{K_{m,w}(p,p)}, \quad \text{ where }\partial_v=\sum_iv_i\partial_{z_i}.
    \]
    Given an arbitrary complex linear function $\ell$, set $f(z)=\ell(z-p)k_p(z)$. Since $f(p)=0$, its coefficient along $\sigma_1=k_p$ vanishes. By the Cauchy-Schwarz inequality \[
    |\partial_v f(p)|^2=\left|\sum_{j\ge2}\langle f,\sigma_j\rangle_m\,\partial_v\sigma_j(p)\right|^2\le\|f\|_m^2\sum_{j\ge2}|\partial_v\sigma_j(p)|^2.
    \]
    Note that $\partial_vf(p)=\ell(v)k_p(p)$ and $|k_p(p)|^2=K_{m,w}(p,p)>0$, we have 
    \begin{equation}\label{eq:lv-bound}
    |\ell(v)|^2 = \frac{|\partial_vf(p)|^2}{K_{m,w}(p,p)} \le \frac{\sum_{j\ge2}|\partial_v\sigma_j(p)|^2}{K_{m,w}(p,p)} \|f\|_m^2= m\bigl(\partial_v\bar \partial_v \varphi_m(w)\bigr)_p\,\|f\|_m^2, \quad \forall v\in \mathbb{C}^n.
    \end{equation}
    The function $\overline{\ell(z-p)}k_p$ has norm $\|f\|_m$ and \[
    \langle g,\overline{\ell(z-p)}k_p\rangle_m=\langle \ell(z-p)g,k_p\rangle_m=\frac{\langle \ell(z-p)g(z),K_{m,w}(z,p)\rangle_{m(z)}}{\sqrt{K_{m,w}(p,p)}}=0
    \] by \eqref{eq:reproducing-property} for all $g\in\mathcal H_m$. Therefore it is the solution of $\bar\partial s=k_p\bar\partial\bar\ell$ with minimal weighted $L^2$ norm. H\"ormander's $L^2$ estimate (Theorem A.1 of \cite{DemaillyRegularization}) gives \[
    \|f\|_m^2\leq \frac{1}{m}\int_\Omega |\ell|_{(D\bar D w)^{-1}}^2\,|k_p|^2e^{-mw}\,\omega_0^n.
    \]
Combined with \eqref{eq:lv-bound}, we get the desired one \[
|\ell|^2_{\bigl(D\bar D \varphi_m(w)\bigr)_p^{-1}}\leq \int_\Omega |\ell|_{(D\bar D w)^{-1}}^2\,|k_p|^2e^{-mw}\,\omega_0^n.
\]
\end{proof}

Now we apply this estimate after adding a large quadratic term to the weight. We regard a symmetric eigenvalue set $\Upsilon$ also as its associated set of Hermitian matrices. 

\begin{lem}\label{local}
Let $\Upsilon$ be a closed convex symmetric subset of $\RR_{\ge0}^n$ satisfying PRT. Fix $\delta>0$. There exists $c_0(\Upsilon,\delta)$ such that for $c\ge c_0(\Upsilon,\delta)$ the following estimate holds. Suppose that $\overline\Omega\subset\Omega'\subset\C^n$ for a bounded and pseudoconvex open domain $\Omega$ and an open set $\Omega'$. Suppose $u$ is psh on $\Omega'$, and there exists $\varepsilon_0>0$ such that $\ddc(u*\rho_\varepsilon)\in \Upsilon$ on $\overline\Omega$ for all $\varepsilon<\varepsilon_0$, where $\rho_\varepsilon$ is the standard mollifier. Then, for the local Bergman approximation $\varphi_m$ in \eqref{eq:local-Bergman-approximation} defined using the weight $u+c|z|^2$, we have
\[
 v_{m,c}:=\varphi_m-c|z|^2,\qquad
 D\bar D v_{m,c}+\delta\Id\in \Upsilon .
\]
For fixed $c$ the potentials $v_{m,c}$ tend to $u$ pointwise and in $L^1_{\mathrm{loc}}(\Omega)$ when $m\to\infty$.
\end{lem}

\begin{proof}
For large constant $c>0$, consider the map from $\RR_{\ge 0}$ to $\RR$ by \[
\mu_{c}(\lambda_i)=c-c^2(\lambda_i+c)^{-1}=\lambda_i-\lambda_i^2(\lambda_i+c)^{-1}.
\]
By Lemma \ref{finite}, there exists a finite set $\lambda^{(\alpha)}\in \Upsilon, \alpha=1,\ldots,k$, such that for all $\lambda\in \Upsilon$, $\lambda^{(\alpha)}_i-\frac{\delta}{2} \le \lambda_i$ for some $\alpha$ and all $i$. By monotonicity of $\mu_{c}$, for large $c$ depending only on $\lambda^{(\alpha)}$, we have \[\mu_{c}(\lambda_i)+\delta \ge \mu_{c}(\lambda^{(\alpha)}_i-\frac{\delta}{2})+\delta \ge \lambda^{(\alpha)}_i\]
for all $i$. This implies that $\mu_{c}(\lambda)+\delta\one\in\Upsilon$ since $\Upsilon$ passes PRT.

Now assume first $u$ is smooth, and apply Lemma \ref{bergman-inverse} to $w=u+c|z|^2$. Then \[
(D\bar D v_{m,c})_p \ge cI-c^2 ((D\bar D v_{m,c})_p+cI)^{-1} \ge \int_{\Omega}\Big(cI-c^2(D\bar D u+cI)^{-1}\Big)\,|k_p|^2e^{-mw}\,\omega_0^n.
\]
Hence, the convexity of $\Upsilon$ and the PRT imply $(D\bar D v_{m,c})_p+\delta\operatorname{I}\in \Upsilon.$ This completes the proof in the smooth case. 

For general $u$, fix $m$ and let $w_\varepsilon=w*\rho_\varepsilon\downarrow w$, where $w=u+c|z|^2$. Then we have \[
D\bar D w_\varepsilon-c\operatorname{I}=D\bar D(u*\rho_\varepsilon)\in \Upsilon, \qquad D\bar D \varphi_{m,\varepsilon}-c\operatorname{I}+\delta\operatorname{I}\in \Upsilon,
\]
where $\varphi_{m,\varepsilon}$ is the local Bergman approximation \eqref{eq:local-Bergman-approximation} defined using the weight $w_\varepsilon$.
We have the convergence (see \cite[Lemma 3.3]{LiuBirationalMinimalSlope}), $K_{m,w_\varepsilon}\to K_{m,w}$ in $C^\infty_{loc}(\Omega\times \Omega)$. On $\{K_{m,w}(z,z)>0\}$, we can therefore differentiate directly and use the closedness of $\Upsilon$ to get \[
D\bar D v_{m,c}+\delta\operatorname{I}=\lim_{\varepsilon\to 0}(D\bar D \varphi_{m,\varepsilon}-c\operatorname{I}+\delta\operatorname{I})\in \Upsilon.
\]
This proves the nonsmooth case. 

The $L^1$ and pointwise  convergence comes from Demailly \cite{DemaillyRegularization}.
\end{proof}

\subsection{Global Bergman approximation with a background error}
In this section, we glue the local approximation into a global one, allowing a small error $5\delta\omega$ in the Hessian inequality. This error is used to absorb the change of metric between nearby points and the derivatives introduced by gluing.
\begin{prop}\label{additive}
Suppose $\chi_\varphi=\chi+\ddc\varphi$ is a positive current such that $(\chi_\varphi)_{\ac}\in \bar\Upsilon_{g_s}(\omega)$ almost everywhere. For every $\delta>0$ there is a quasi-positive $\chi_{\psi_\delta}=\chi+\ddc\psi_{\delta}$, smooth off a proper analytic set $Z_{\psi_\delta}$, satisfying
\[
 \chi_{\psi_\delta}+5\delta\omega\in\bar\Upsilon_{g_s}(\omega)
\]
on $X\setminus Z_{\psi_\delta}$. There exists a principalization $\pi_{\psi_\delta}: Y_{\psi_\delta} \to X$ and an effective real divisor $D_{\psi_\delta}$ on $Y_{\psi_\delta}$ such that $\pi_{\psi_\delta}^*\psi_\delta$ has logarithmic singularity on $D_{\psi_\delta}$. For fixed $\delta$, there is a sequence $\psi_m$ of such $\psi_\delta$ converging in $L^1$ to $\varphi$.
\end{prop}

For the rest of this subsection, fix $\chi_\varphi=\chi+\ddc\varphi$, $\delta>0$, and the volume form $\omega^n$. Choose $c>1$ as in Lemma \ref{local} for $\Upsilon=\overline{\Upsilon}_{g_s}$. On a finite cover by nested coordinate balls $U_i'\Subset U_i\Subset V_i\Subset\widetilde V_i$, with $\bigcup_iU_i'=X$, choose smooth potentials $q_i$ on $\widetilde V_i$ and define
\[
 \begin{gathered}
 \ddc q_i=\chi+(c+3\delta)\omega,\qquad w_i=\varphi+q_i,\\
 \varphi_{i,m}=m^{-1}\log K_{V_i,m,w_i,\omega^n}(z,z),\qquad
 v_{i,m}=\varphi_{i,m}-q_i.
 \end{gathered}
\]
Recall that $\mathcal I(m\varphi)$ is the multiplier ideal sheaf defined by
\[
 \mathcal I(m\varphi)_x
 =\{f\in\OO_{X,x}: |f|^2e^{-m\varphi}\omega^n
       \text{ is integrable near }x\},
\]
where $\OO_{X,x}$ denotes the holomorphic function germs at $x$. Let $Z_m$ be its zero set, which is a proper subvariety by Proposition 3.1 of \cite{DemaillyRegularization} for all large $m$.
\begin{lem}\label{local-approximations}
The balls can be chosen so that, for all sufficiently large $m$, each $v_{i,m}$ is smooth on $U_i\setminus Z_m$, and
\begin{equation}\label{chart}
 \chi+\ddc v_{i,m}+4\delta\omega\in \overline{\Upsilon}_{g_s}(\omega)
 \quad\text{on }U_i\setminus Z_m.
\end{equation}
Moreover,
\begin{equation}\label{overlap}
 |v_{i,m}-v_{j,m}|=O(m^{-3/2})
 \quad\text{on }(U_i\cap U_j)\setminus Z_m,
\end{equation}
uniformly over the fixed finite cover.
\end{lem}

\begin{proof}
We first compare the varying metric with a fixed one. Let $\varepsilon>0$ be the constant in Proposition \ref{prop:rescaling} with $\Upsilon=\overline{\Upsilon}_{g_s}$, and with the same $\delta$. For any $x\in U_i$, let $\omega_x$ be the form on $\widetilde V_i$ with constant coefficients, and it equals to $\omega$ at $x$. Choose the balls small enough that
\[(1-\varepsilon)\omega\le \omega_x \le (1+\varepsilon)\omega, \qquad \|(c+3\delta)(\omega-\omega_x)\|_{\omega_x}\le \delta
\]
on $\widetilde V_i$.
Choose a quadratic function $q_x$ with $\ddc q_x=\omega_x$, and put
\[
 u=w_i-m^{-1}\log(\frac{\omega^n}{\omega_0^n})-cq_{x}.
\]
For large $m$, uniformly in $i$ and $x$, one has $\|m^{-1}\ddc\log(\frac{\omega^n}{\omega_0^n})\|_{\omega_x}\le \delta$. Thus
\[
 (\ddc u)_{\ac}
 =(\chi_\varphi)_{\ac}+3\delta \omega_x+(c+3\delta)(\omega-\omega_x)-m^{-1}\ddc\log(\frac{\omega^n}{\omega_0^n})\ge (\chi_\varphi)_{\ac}+\delta \omega_x.
\]
Note that $(\chi_\varphi)_{\ac}+\delta \omega_x\in \overline{\Upsilon}_{g_s}(\omega_x)$ by Proposition \ref{prop:rescaling}. In $\omega_x$-unitary coordinates, Lemma \ref{local} applied with $\frac{\omega^n}{\omega_0^n}$ absorbed into the weight gives
\[
 \ddc \varphi_{i,m}-c\omega_x+\delta \omega_x\in \overline{\Upsilon}_{g_s}(\omega_x).
\]
At $x$, this is \eqref{chart}. The smoothness of $v_{i,m}$ on $U_i\setminus Z_m$ is standard by the proof of Proposition 3.1 of \cite{DemaillyRegularization}.

Since $w_i-w_j=q_i-q_j$ is pluriharmonic on overlaps and all kernels use $\omega^n$, the overlap comparison in \cite[proof of Theorem 3.7, equation (3.15)]{LiuBirationalMinimalSlope}, based on its Lemma 3.4, applies without change and gives
\[
 |v_{i,m}-v_{j,m}|
 \le\frac{2}{m}\log(1+C'/\sqrt m)=O(m^{-3/2}),
\]
with $C'$ uniform on the finite cover. This proves \eqref{overlap}.
\end{proof}
Now we glue these local approximations into a global one. 
\begin{proof}[Proof of Proposition \ref{additive}]
Choose a cover provided by Lemma \ref{local-approximations}. Choose smooth functions $-1\le\theta_i\le1$, equal to $1$ on $U_i'$ and to $-1$ near $\partial U_i$. Now we take the regularized maximum $\widetilde\max$ defined in Lemma I.5.18 of \cite{DemaillyComplexAnalyticGeometry} with parameter $\frac{1}{4m^{1/2}}$, and set
\[
 \psi_m=\widetilde\max\{(v_{i,m}+m^{-1/2}\theta_i)_{i:x\in U_i}\}
 \quad\text{on }X\setminus Z_m.
\]

The overlap estimate \eqref{overlap} and the common ideal $\mathcal I(m\varphi)$ allow us to apply the gluing and principalization arguments in the proof of Theorem 3.7 in \cite{LiuBirationalMinimalSlope} to show that $\psi_m$ is well defined and smooth off $Z_m$, has the required singularity type, and satisfies \begin{equation}\label{gluing-estimate}
 |\psi_m-v_{i,m}|=O(m^{-1/2})
 \qquad\text{on }U_i\setminus Z_m,
\end{equation} uniformly over the fixed cover.

For $m$ large enough, $m^{-1/2}\ddc\theta_i+\delta\omega$ is positive definite. Then \[\chi+5\delta\omega+\ddc(v_{i,m}+m^{-1/2}\theta_i)\in \overline{\Upsilon}_{g_s}(\omega)\] on $U_i$ by the Courant-Fischer-Weyl min-max principle and the condition that $\overline{\Upsilon}_{g_s}(\omega)$ passes PRT. Then\[\chi+\ddc\psi_m+5\delta\omega\in\bar\Upsilon_{g_s}(\omega).\] For example, see Corollary 2.20 and Proposition 2.21 of \cite{ChenNieXuNumericalCriterion} for the property of the $\bar\Upsilon_{g_s}$ cone in the space of matrices and Page 561-562 of \cite{ChenJEquationDHYM} for the computation of the complex Hessian of the regularized maximum function. 

  We apply Demailly's Proposition 3.1 (i) in \cite{DemaillyRegularization}  with $r=m^{-1/2}$ and combine with \eqref{gluing-estimate}, then we have
\[
 \varphi(x)-\frac{C}{\sqrt m}\le\psi_m(x)
 \le\sup_{B(x,m^{-1/2})}\varphi+\frac{C}{\sqrt m},
 \quad\forall x\in U_i,
\]
with $C$ independent of $m$. This implies the pointwise convergence almost everywhere. Moreover, the $L^1_{\loc}$ convergence in Proposition 3.1 (i) in \cite{DemaillyRegularization} implies that $\psi_m$ converges to $\varphi$ in $L^1(X)$ as $m\to\infty$.
\end{proof}

\subsection{Interpolation and removal of the background error}

The previous subsection proves the desired inequality up to an error $5\delta\omega$. We are now going to remove this, using the current $\Theta$ in Definition \ref{def:QP-big}. Write $\gamma$ for the positive constant in \eqref{margin}. We first prove a lemma. For future applications, we allow $d<n$ in this lemma:

\begin{lem}\label{mix}
For $d\le n$, $t<s<1$ and $\gamma>0$ there is $\tau_0>0$ such that
\begin{equation}\label{inclusion}
 (1-\tau)\bar\Upsilon_{g_s}+\tau(\overline{\Upsilon}_{g_2}+\gamma\Id)\subset \bar\Upsilon_{g_t}
 \qquad (0<\tau<\tau_0).
\end{equation}
The inclusion holds for Hermitian matrices with arbitrary relative eigenspaces.
\end{lem}
\begin{proof}
    For all $0\le k<d$, the proper position condition and $f_t=f_s+(s-t)f_2$ give $r(f_2^{(k)})\le r(f_t^{(k)})\le r(f_s^{(k)})$.
    Moreover,
\begin{equation}\label{contact}
 r(f_s^{(k)})=r(f_t^{(k)})\quad\Longrightarrow\quad r(f_s^{(k)})=r(f_2^{(k)}).
\end{equation}

Let $q_{\tau}$ be the monic right-Noetherian polynomial with derivative roots
\[
 r(q_{\tau}^{(k)})=(1-\tau)r(f_s^{(k)})+\tau\bigl(r(f_2^{(k)})+\gamma\bigr),
 \qquad 0\le \tau\le1.
\]
Such a polynomial is obtained by equation (5.1) of \cite{FangMaIdealGarding}. By \eqref{contact}, for $\tau_0$ small, $r(q_{\tau}^{(k)})\ge r(f_t^{(k)})$ for all $0<\tau<\tau_0<1$ and $0\le k<d$. By Definition 10.8 of Fang-Ma's dominance relationship \cite{FangMaGarding}, $f_t\triangleleft q_{\tau}$. Then by Theorem 10.10 of \cite{FangMaGarding}, $g_t\triangleleft \Pol_n q_{\tau}$, which is equivalent to
\[
 \Upsilon_{\Pol_n q_{\tau}}\subset \Upsilon_{g_t}.
\]

We apply the jointly convexity results of Liu-Xu \cite{LiuXuSolvabilityHessian}. The root parameters range over $\mathcal K_d=\{(\xi_0,\ldots,\xi_{d-1})\in\mathbb R^d:\xi_0\ge\cdots\ge\xi_{d-1}\}$ \cite[Definition 2.7]{LiuXuSolvabilityHessian}. Our vector $(r(q_{\tau}^{(k)}))_{k=0}^{d-1}$ traces an affine segment in $\mathcal K_d$ for $0\le \tau\le1$. Applying their Proposition 5.5 with $j=n$, and $i=0$, so that $R_n=\Pol_n q_{\tau}$, and then Proposition 5.4 for Hermitian matrices shows that the set of pairs
\[
 \{(H,\tau):0\le \tau\le1,\ H\in\Upsilon_{\Pol_n q_{\tau}}\}
\]
is convex. The prescribed derivative roots identify $q_0$ as a positive multiple of $f_s$ and give $q_1(x)=f_2(x-\gamma)$. The endpoint sections are therefore $\Upsilon_{g_s}$ and $\Upsilon_{g_2}+\gamma\Id$. Convexity and passing to closures give
\[
 (1-\tau)\overline{\Upsilon}_{g_s}
 +\tau(\overline{\Upsilon}_{g_2}+\gamma\Id)
 \subset\overline{\Upsilon}_{\Pol_n q_{\tau}}
 \subset\overline{\Upsilon}_{g_t},
\]
which proves \eqref{inclusion}.
\end{proof}

We now prove the main theorem of this section. 
\begin{proof}[Proof of Theorem \ref{thm:reg}]
Write $\chi_\varphi=\chi+\ddc\varphi$ and $\Theta=\chi+\ddc\varphi_\Theta$. For each $j$, use Lemma \ref{mix} with $t=s_j$ to choose $0<\tau_j<\min(1/2,1/j)$, and set $\delta_j=\tau_j\gamma/5$. Then
\[
 \Theta_j=(1-\tau_j)\chi_\varphi+\tau_j(\Theta-\gamma\omega)\in[\chi-5\delta_j\omega].
\]
By \eqref{margin}, $(\Theta-\gamma\omega)_{\rm ac}\in \overline{\Upsilon}_{g_2}(\omega)+\gamma\omega$, so $(\Theta_j)_{\rm ac}\in \bar{\Upsilon}_{g_{s_j}}(\omega)$. Moreover, \[\Theta_j=\chi-5\delta_j\omega+\ddc v_j:=\chi-5\delta_j\omega+\ddc ((1-\tau_j)\varphi+\tau_j\varphi_\Theta).\]
Apply Proposition \ref{additive} with $(\chi, \varphi)$ there equals to $(\chi-5\delta_j\omega,v_j)$ here. Then we get $\psi_j$ so that 
\[
\|\psi_j-v_j\|_{L^1}<1/j.
\]
Then \[\chi_{\psi_j}=(\chi-5\delta_j\omega+\ddc\psi_j)+5\delta_j\omega=\chi+\ddc\psi_j\in \bar\Upsilon_{g_{s_j}}(\omega)\] on $X\setminus Z_j$,
where $Z_j$ is the proper subvariety in Proposition \ref{additive}.
As $s_j\to s$, $\tau_j\to 0$. Then $v_j\to \varphi$ in $L^1$, and therefore, $\psi_j\to \varphi$ in $L^1$. The logarithmic singularity comes from Proposition \ref{additive}.
\end{proof}

\subsection{The analytic slope is bounded by the birational slope}\label{sec:upper}
As an application of Theorem \ref{thm:reg}, we prove that the analytic slope $s_{\an}$ is bounded by the birational slope $s_{\bir}$.

\begin{prop}\label{prop:upper}
Assume that $[\chi]$ is $(f_2,\omega)$ big, one has $s_{\an}\le s_{\bir}$.
\end{prop}
\begin{proof}
For any $s<s_{\an}$, let $\chi_\varphi=\chi+dd^c\varphi$ be a positive current with $(\chi_\varphi)_{\ac}\in \bar\Upsilon_{g_s}(\omega)$ almost everywhere for some $s<1$. For any sequence $s_j<s$ with $s_j\uparrow s$, let $\chi_{\varphi_j}$ and $\pi_j:Y_j\to X$ be the currents and resolutions in Theorem \ref{thm:reg}, with $\sigma_j:=\pi_j^*\chi_{\varphi_j}-[D_j]$ smooth and in $\bar\Upsilon_{g_{s_j}}(\pi_j^*\omega)$ outside the singular locus. Define $\kappa_j$ as a K\"ahler form on $Y_j$. Fix $j$, by Proposition \ref{prop:PRT-perturbation}, for any $\varepsilon>0$, there exists $\delta>0$ such that \[\sigma_j+\varepsilon\kappa_j\in \bar\Upsilon_{g_{s_j}}(\pi_j^*\omega+\delta\kappa_j)\subset \Upsilon_{g_2}(\pi_j^*\omega+\delta\kappa_j).\] By taking $\varepsilon, \delta\to 0$, we see that $L_j=[\sigma_j]=[\pi_j^*\chi_{\varphi_j}]-[D_j]$ is $f_2$-nef. Since the exceptional locus has zero smooth volume, and $F_{\omega_j}(\chi_{\varphi_j})\ge s_j$ outside the exceptional locus, we see that $\frac{V_1(L_j)}{V_2(L_j)}\ge s_j$. Thus, $s_{\bir}\ge s$ for all $s<s_{\an}$ by letting $j\to\infty$, which finishes the proof.
\end{proof}

\section{The birational slope is bounded by the analytic slope}\label{sec:lower}
In this section, we still assume that $d=n$, and after the shift, we have $\Upsilon_{g_2}\subset \RR_{>0}^n$. We start with the result with a stronger condition that $\chi\in\Upsilon_{g_2}(\omega)$ everywhere.
\begin{prop}\label{smooth}
Let $(X,\omega)$ be a compact connected K\"ahler manifold and let $\chi$ be a smooth closed real $(1,1)$-form with $\chi\in\Upsilon_{g_2}(\omega)$ everywhere. Write $V_i=\int_X G_i(\chi,\omega)$. If $s<V_1/V_2$, then there exists a positive current $\chi_\psi=\chi+\ddc\psi$ with $(\chi_\psi)_{\ac}\in \bar\Upsilon_{g_s}(\omega)$ almost everywhere.
\end{prop}
\begin{proof}
By Proposition \ref{prop:level-sets}, we have  $\bar\Upsilon_{g_s}\subset \Upsilon_{g_2}\subset\RR_{\ge 0}^n$. By the Lamari’s criterion proved in Proposition 3.2 in \cite{FuLiZhangZhangNumerical}, it suffices to prove that for all smooth strictly positive $\ddc$-closed $(n-1,n-1)$-form $\Gamma$, there exists a positive current $\xi_\Gamma$ such that $(\xi_\Gamma)_{\ac}\in \bar\Upsilon_{g_s}$, a.e., and \[\int_X (\xi_\Gamma)_{ac}\wedge\Gamma \le \int_X \chi\wedge \Gamma.\]
Let $\alpha_s$ be the continuous top form defined pointwisely by \[\alpha_s(x)=\min_{A\in \bar\Upsilon_{g_s}(\omega_x)} A\wedge\Gamma_x,\] then it suffices to show that
\[\int_X \alpha_s < \int_X \chi\wedge \Gamma\] for all $\Gamma$ and $s<V_1/V_2$. To see this, for any smooth top degree form $\beta>\alpha_s$ satisfying $\int_X \beta < \int_X \chi\wedge \Gamma$, the intersection $A\in \Upsilon_{g_s}(\omega_x)$ with $\{A\wedge\Gamma_x < \beta\}$ is a non-empty convex open set varying smoothly, so it has a smooth section $\chi_\Gamma$ by the partition of unity, and it provides the required current.

Now we prove by contradiction. Assume that \[\int_X \alpha_s \ge \int_X \chi\wedge \Gamma\] for some $s<V_1/V_2$, then using the strict monotonicity of  $\alpha_s$, after increasing $s$ slightly, we can without loss of generality, assume that the inequality is strict. Now we choose a smooth top degree form $\beta<\alpha_s$ such that \[\int_X \beta =\int_X \chi\wedge \Gamma.\]
Since $\varphi \to \ddc \varphi\wedge \Gamma$ is an elliptic operator, there exists a smooth function $\varphi$ such
\[\beta=\chi_\varphi\wedge\Gamma, \quad \chi_\varphi=\chi+\ddc\varphi.\]
Then
\[
 \chi_\varphi(x)\notin\bar\Upsilon_{g_s}(\omega_x)\qquad (x\in X).
\]
Apply Proposition \ref{prop:envelope} with $h=\varphi$ to get the quasi-psh envelop function $u$. Since $\chi_u\in L^\infty$, we see that $\chi_u=(\chi_u)_{\ac}$ and we no longer need to compute its singular part in the integral.

At any point $x$ such that $D^2 u$ exists at $x$ and $\lambda(\omega^{-1}\chi_u)\in \bar\Upsilon_{g_2}$ at $x$,
if $u=\varphi$ at $x$, then $D^2 u\le D^2\varphi$ since $u-\varphi$ achieves the maximum at $x$. Since $\Upsilon_{g_s}$ passes PRT, we see that $\chi_u(x)\notin\bar\Upsilon_{g_s}(\omega_x)$. So \[G_1(\chi_u,\omega)-sG_2(\chi_u,\omega)\le 0\] at $x$.
If $u(x)<\varphi(x)$, then $G_2(\chi_u,\omega)=0$ at $x$ by Proposition \ref{prop:envelope} unless $x$ belongs to a zero Lebesgue measure set. Then using $G_1\le G_2$ on $\bar\Upsilon_{g_2}$, we also have \[G_1(\chi_u,\omega)-sG_2(\chi_u,\omega)\le 0\] at $x$. In conclusion, we can integrate and see that
\[V_1=\int_X G_1(\chi_u,\omega)\le s\int_X G_2(\chi_u,\omega)=sV_2.\] This is a contradiction with the condition that $s<V_1/V_2$.
\end{proof}

Now we apply Proposition \ref{smooth} to $Y$ with approximate forms to get the result on $X$.
\begin{prop}\label{prop:lower}
Let $\pi:Y\to X$ be a modification from a smooth compact Kähler manifold and $D$ be an effective real divisor on $Y$. Assume that $L=[\pi^*\chi]-[D]$ is $(f_2,\pi^*\omega)$-nef, and $V_2(L)>0$. For any $s<V_1(L)/V_2(L)$, there is a quasi-positive current $T\in[\chi]$ with $T_{\ac}\in\bar\Upsilon_{g_s}(\omega)$ almost everywhere. In particular, $s_{\bir}\le s_{\an}$.
\end{prop}
\begin{proof}
By the $(f_2,\pi^*\omega)$-nefness of $L$, there are a K\"ahler form $\kappa$ on $Y$, numbers $\varepsilon_j\downarrow0$, and smooth closed real $(1,1)$-forms $\chi_{Y,j}$ such that
\[
 \omega_{Y,j}=\pi^*\omega+\varepsilon_j\kappa,\qquad
 \chi_{Y,j}\in\Upsilon_{g_2}(\omega_{Y,j})\ \text{everywhere on }Y,
 \qquad [\chi_{Y,j}]\to L.
\]
Then $V_{i,j}=\int_Y G_i(\chi_{Y,j},\omega_{Y,j})\to V_i(L)$ as $j\to\infty$ for all $i=1, 2$. Since $V_2(L)>0$, every fixed $s<V_1(L)/V_2(L)$ satisfies $s<V_{1,j}/V_{2,j}$ for all sufficiently large $j$. Now we choose the $(X,\chi,\omega)$ in Proposition \ref{smooth} as $(Y,\chi_{Y,j},\omega_{Y,j})$ to each such $j$. It gives a positive current $T_j\in[\chi_{Y,j}]$ with $(T_j)_{\ac}\in\bar\Upsilon_{g_s}(\omega_{Y,j})\subset\bar\Upsilon_{g_s}(\pi^*\omega)$ a.e., where we have used the fact that $\pi$ is an isomorphism a.e. After passing to a subsequence, $T_j$ converges weakly to a positive current $T_\infty\in L$. By Lemma 3.1 of \cite{FuLiZhangZhangNumerical}, we also have $(T_\infty)_{\ac}\in\bar\Upsilon_{g_s}(\pi^*\omega)$ a.e. Then $T=\pi_*(T_\infty+[D])$ is the required current.
\end{proof}

Finally, let's prove Theorem \ref{thm:main} in full degree.
\begin{proof}[Proof of Theorem \ref{thm:main}]
By Propositions \ref{prop:upper} and \ref{prop:lower}, $s_{\an}=s_{\bir}$.

Let $s_j\uparrow s_{\an}=s_{\bir}$, by definition, there exist positive currents $T_j\in [\chi]$ such that $(T_j)_{\ac}\in \bar\Upsilon_{g_{s_j}}(\omega)$ a.e. By weak compactness, there is a weak sequential limit $T\in[\chi]$ such that $T$ is a positive current and $T_{\ac}\in \bar\Upsilon_{g_{s_{\an}}}(\omega)$.
\end{proof}

\section{Approximation by full-degree pairs}\label{sec:degree-raising}
Fix $1\le d<n$. We use the lifted polynomials and polarizations from \eqref{eq:lifted-polynomials}. For a general polynomial $f$ of degree $d$, write $f_T(x)=(x+T)^{n-d} f(x)$, $g=\Pol_n f$, and $g_T=\Pol_n f_T$.

\subsection{Cone inclusion lemmas}
For $s<1$, Proposition \ref{prop:level-sets} gives
\begin{equation}\label{degree:level}
 \Upsilon_{g_s}=\Upsilon_{g_2}\cap\{F>s\},\qquad
 \overline{\Upsilon}_{g_s}=\Upsilon_{g_2}\cap\{F\ge s\}.
\end{equation}
By Theorem \ref{Monotonicity}, $F$ is strictly increasing in each coordinate on $\Upsilon_{g_2}$. Since $f_1$ and $f_2$ are monic of the same degree, $\lim_{t\to+\infty} F(t\one)=1$. Hence $F<1$ on $\Upsilon_{g_2}$. 

For $T>-r(f_2)$, the lifted pair $(f_{1,T},f_{2,T})$ is in strict proper position. 
In fact $f_2\prec f_1$  is equivalent to $f_1(x)+yf_2(x)$ is Fang-Ma-G{\aa}rding by Definition 10.9 of \cite{FangMaGarding}. Since the Fang-Ma-G{\aa}rding property is closed under multiplication by Proposition 10.2 \cite{FangMaGarding}, we see that $f_{1,T}(x)+yf_{2,T}(x)$ is also Fang-Ma-G{\aa}rding. Then $f_{2,T}\prec f_{1,T}$ is in a proper position.
For $T>-r(f_2)$, we have $r(f_{2,T}) = r(f_2)$. 
Then
\[
 \lim_{x\downarrow r(f_{2,T})}\frac{f_{1,T}(x)}{f_{2,T}(x)}= \lim_{x\downarrow r(f_2)}\frac{f_1(x)}{f_2(x)}=-\infty,
\]
which implies the strict proper position of $(f_{1,T},f_{2,T}).$

Applying Proposition \ref{prop:level-sets} to $(f_{1,T},f_{2,T})$ gives, for $s<1$,
\[
 \Upsilon_{g_{s,T}}=\Upsilon_{g_{2,T}}\cap\{F_T>s\},\qquad
 \overline{\Upsilon}_{g_{s,T}}=\Upsilon_{g_{2,T}}\cap\{F_T\ge s\}.
\]

We use the degree-raising construction of Chen-Nie-Xu \cite[Lemma 3.1]{ChenNieXuNumericalCriterion} and Fu-Li-Zhang-Zhang \cite[Lemma 2.2]{FuLiZhangZhangNumerical}. For every right-Noetherian polynomial $f$ of degree $d$ with positive leading coefficient and any compact $B\Subset\Upsilon_g$, they give
\begin{equation}\label{degree:compact}
 B\subset\Upsilon_{g_T}\subset\Upsilon_g
 \quad\text{for sufficiently large }T.
\end{equation}
Moreover, $\Upsilon_{g_T}\subset\Upsilon_{g_{T'}}$ for $T'>T$. Indeed, for $0\le k\le n-d$, the polynomial $f_T$ is the full-degree lift of $(x+T)^kf$. Hence $\Upsilon_{g_T}\subseteq\Upsilon_{\Pol_n((x+T)^kf)}$. Expanding \[
(x+T')^{n-d}=((x+T)+(T'-T))^{n-d}
\]
and polarizing shows that $g_{T'}>0$ on $\Upsilon_{g_T}$. This connected set contains $R\one$ for all large $R$, so it lies in $\Upsilon_{g_{T'}}$.

Applying these inclusions to $f=f_2$ and $f=f_s$ gives, for $T'>T$ in the range of the lifted pairs,
\begin{equation}
\label{NestingResult} \Upsilon_{g_{2,T}} \subset\Upsilon_{g_{2,T'}}\subset\Upsilon_{g_2}, \quad
 \Upsilon_{g_{s,T}} \subset\Upsilon_{g_{s,T'}}\subset\Upsilon_{g_s}.
\end{equation}

It follows that $F_T\le F_{T'}\le F$ on $\Upsilon_{g_{2,T}}$. Indeed, if $\lambda\in\Upsilon_{g_{2,T}}$ and $s=F_T(\lambda)<1$, then $g_{s,T}(\lambda)=0$ and $\lambda\in\overline{\Upsilon}_{g_{s,T}}$. The inclusions of the closed superlevel sets give $g_{s,T'}(\lambda)\ge0$ and $g_s(\lambda)\ge0$. Applying the same argument at level $F_{T'}(\lambda)$ gives $F_{T'}(\lambda)\le F(\lambda)$.

Now we prove the following consequence of \eqref{degree:compact}.
\begin{lem}\label{degree:finite}
Fix $C<\infty$, $\delta>0$, and a right-Noetherian polynomial $f$ of degree $d$ with positive leading coefficient. For all sufficiently large $T$,
\[
 \lambda\in\overline{\Upsilon}_g,\quad \lambda_i\ge-C
 \quad\Longrightarrow\quad \lambda+\delta\one\in\Upsilon_{g_T}.
\]
\end{lem}
\begin{proof}
Let $K=\overline{\Upsilon}_g\cap[-C,\infty)^n$. Lemma \ref{finite} gives finitely many $\lambda^{(\alpha)}\in K$ such that
\[
K \subset \bigcup_{\alpha}(\lambda^{(\alpha)}- \frac{\delta}{2}\one + \mathbb{R}^n_{>0} ).
\]
Now we apply \eqref{degree:compact} to \[
B = \{ \lambda^{(\alpha)}+\frac{\delta}{2}\one\}\subset \Upsilon_g
\] to see that for every $T$ sufficiently large, $B\subset \Upsilon_{g_T}$. Now we have $\lambda+\delta\one \in B+\mathbb{R}^{n}_{>0}\subset \Upsilon_{g_T}.$
\end{proof}
Taking $f=f_2$ and using the quasi-positivity of $\Theta$ proves that $\Theta_{\ac}-\delta\omega\in\Upsilon_{g_{2,T}}(\omega)$ for all sufficiently large $T$. Thus $[\chi]$ is also QP-$(f_{2,T},\omega)$ big with $\delta/2$ in place of $\delta$. Theorem \ref{thm:main} defines its finite threshold $s_T$. \eqref{NestingResult} gives $s_T\le s_{T'}\le s_{\an}$.

\subsection{Approximation of the analytic minimal slope}
The cone $\Upsilon_{g_2}$ need not have a common lower bound on its eigenvalues. We choose a lower bound for two fixed currents before choosing $T$.

\begin{prop}[Analytic approximation]\label{prop:analytic-approx}
Suppose that $[\chi]$ is QP-$(f_2,\omega)$ big, for each $t<s_{\an}$ there are a finite $T$ and a quasi-positive current $\chi_{\varphi_t}=\chi+\ddc\varphi_t$ with $(\chi_{\varphi_t})_{\ac}\in\Upsilon_{g_{t,T}}(\omega)$ almost everywhere. Consequently $s_T\nearrow s_{\an}<1$.
\end{prop}
\begin{proof}
For any $t<s<s_{\an}$, choose a quasi-positive current $\chi_\varphi=\chi+\ddc\varphi$ such that $(\chi_\varphi)_{\ac}\in \bar\Upsilon_{g_s}(\omega)$ almost everywhere. The QP-$(f_2,\omega)$ big class $[\chi]$ implies a quasi-positive current $\Theta\in[\chi]$ and $\delta>0$ such that
$
 \Theta_{\ac}-2\delta\omega\in\overline\Upsilon_{g_2}(\omega)$ almost everywhere on $X$.
Let $\tau$ be the constant in Lemma \ref{mix} with $\gamma=\delta$. Define $\varphi_t$ so that $\chi_{\varphi_t}=(1-\tau)\chi_\varphi+\tau\Theta$. Then $\chi_{\varphi_t}-\tau\delta\omega$ is a quasi-positive current such that
$(\chi_{\varphi_t}-\tau\delta\omega)_{\ac}\in\overline{\Upsilon}_{g_t}(\omega)$
almost everywhere. Apply Lemma \ref{degree:finite} to $f_t$ with shift $\tau\delta$. 
Then there exists $T_0$ and for every $T\geq T_0$, $(\chi_{\varphi_t})_{\ac}$ lies in $\Upsilon_{g_{t,T}}(\omega)$ almost everywhere. Thus $s_T\ge t$ for $T\geq T_0$.
Combined with the fact $s_T \leq s_{\an}$ which is proved by nesting, we have $s_T\nearrow s_{\an}$.

For the upper bound $s_{\an}<1$, we first recall that for any $\lambda\in \bar\Upsilon_{g_s}$, the convexity and symmetry of $\bar\Upsilon_{g_s}$ imply that
\[\frac{\sum_i \lambda_i}{n}\one=\frac{1}{n!}\sum_{\sigma\in S(n)}(\lambda_{\sigma(1)},\ldots,\lambda_{\sigma(n)}) \in \bar\Upsilon_{g_s},\]
which implies that $\sum_i \lambda_i\ge n r(f_s)$. Now if $\chi_\varphi=\chi+\ddc\varphi$ is a quasi-positive current such that $(\chi_\varphi)_{\ac}\in \overline\Upsilon_{g_s}(\omega)$ almost everywhere, then
\[\int_X\chi\wedge\omega^{n-1}\ge\int_X(\chi_\varphi)_{\ac}\wedge\omega^{n-1}\ge r(f_s)\int_X\omega^n.\]
Let $a$ be the topological constant $\frac{\int_X\chi\wedge\omega^{n-1}}{\int_X\omega^n}$,
then taking $s\to s_{\an}$ gives $f_1(a)-s_{\an}f_2(a)\geq 0$.
The same argument for $\Theta\in [\chi]$ gives that $a\ge r(f_2)+2\delta$. Hence $f_2(a)>0$ and we get $s_{\an}\le \frac{f_1(a)}{f_2(a)}<1$.
\end{proof}

\subsection{The birational minimal slope assuming lifted nef condition}

Now we prove a weaker version which assume the $(f_{2,T_0},\pi^*\omega)$-nef for a finite $T_0$.

\begin{prop}\label{prop:restricted}
$\sup_{(\pi,D)} \frac{V_1(L)}{V_2(L)} = s_{\an}$, where the supremum is taken under the assumption that $L$ is $(f_{2,T_0},\pi^*\omega)$-nef for some finite $T_0$ and $V_2(L)>0$.
\end{prop}

\begin{proof}
On a fixed model $(\pi,D)$, we set $L=[\pi^*\chi]-[D]$ and $V_f(L)=\int_Y G_f(L,[\pi^*\omega])$ for polynomial $f$. Expanding $f_{i,T}(x)$ gives
\begin{equation}
\label{ExpandingEquation}
     V_{f_{i,T}}(L)=
 \sum_{k=0}^{n-d}\binom{n-d}{k}T^{n-d-k}V_{x^k f_i}(L).
\end{equation}

Suppose $V_{f_2}(L)>0$ and $L$ is $(f_{2,T_0},\pi^*\omega)$-nef for some finite $T_0$. By \eqref{NestingResult}, $L$ is also $(f_{2,T},\pi^*\omega)$-nef for all $T \ge T_0$. 
By \eqref{ExpandingEquation}, $V_{f_{2,T}}(L)>0$ for large $T$, so $\frac{V_{f_{1,T}}(L)}{V_{f_{2,T}}(L)}\le s_T$. Taking $T\to\infty$ gives $\frac{V_{f_1}(L)}{V_{f_2}(L)}\le s_{\an}$ for every such $L$.

Conversely for any $s<s_{\an}$, there exists $T$ such that $s<s_T$. Then by the proof of Proposition \ref{prop:upper}, there exists $\pi:Y\to X$ and an effective real divisor $D$ on $Y$ such that $L$ is $(f_{2,T},\pi^*\omega)$-nef, and there exists $\varphi$ such that the smooth form 
\[\pi^*\chi_\varphi-[D]\in\bar\Upsilon_{g_{s,T}}(\pi^*\omega)\subset\bar\Upsilon_{g_s}(\pi^*\omega)\subset\Upsilon_{g_2}(\pi^*\omega)\] outside the exceptional locus. Since the exceptional locus has zero smooth volume, we see that $\frac{V_{f_1}(L)}{V_{f_2}(L)}\ge s$ by integration. This proves the proposition.
\end{proof}

\section{Approximation of birational models}\label{sec:lower-models}

We use the same notation as in Section \ref{sec:intro}. We first make a definition.
\begin{defn}\label{admissible-defn}
Given $[\chi]\in H^{1,1}(X,\RR)$, and any right-Noetherian polynomial $f$, we call a triple $(\pi,L,D)$ \emph{admissible} for $([\chi],f)$ if $\pi:Y\to X$ is a modification, $D$ is an effective real divisor, and $L=[\pi^*\chi]-[D]$ is $(f,\pi^*\omega)$-nef.
\end{defn}

The main theorem in this section is the following approximation theorem, which will be used to remove the $(f_{2,T_0},\pi^*\omega)$-nef condition on Proposition \ref{prop:restricted}:

\begin{thm}\label{thm:model-approx}
 Suppose that for some $\delta>0$, there is an admissible triple $(\pi_0,L_0,D_0)$ for $([\chi-\delta\omega],f_{2,T_0})$. Then for any admissible triple $(\pi:Y\to X,L,D)$ for $([\chi],f_2)$, there exist a sequence of $T_j>0$ and admissible triples $(\pi_j:Y_j\to X,L_j,D_j)$ for $([\chi],f_{2,T_j})$ such that
\begin{equation}\label{eq:moment}
 \int_{Y_j}(L_j)^k (\pi_j^*\omega)^{n-k}\ \longrightarrow\ \int_Y L^k (\pi^*\omega)^{n-k}\qquad(0\le k\le d).
\end{equation}
\end{thm}

\begin{remark}\label{reduction-blow-up}
We apply the analytic Chow-Hironaka lemma \cite[page 69]{GuillenNavarroAznarExtensionCriterion}
to the meromorphic inverse $X\dashrightarrow Y$ to get a composition of blow-ups $\widehat\pi:\widehat Y\to X$ and a modification $\mu:\widehat Y\to Y$ with
\begin{equation*}
 \widehat\pi=\pi\circ\mu\,.
\end{equation*}
Pulling back $L,D$ preserves the numerical inequalities by Lemma \ref{nonnegative intersection} and the integrals terms in Theorem \ref{thm:model-approx}. Therefore, we can without loss of generality, assume that $\pi: Y\to X$ in Theorem \ref{thm:model-approx} is obtained by blowing up smooth centers.
\end{remark}

We prove this theorem in four steps. First, the $f_2$-nef condition gives nonnegative intersection numbers on the model. These control the locus over which $L$ has negative degree on a fiber curve. An effective divisor supported over this locus can then be removed without changing any mixed integral of order at most $d$. Finally we use the reference model to return to the class $[\chi]$.

\subsection{Strongly nef condition on a model}\label{subsec:deriv-intersections}

Recall that
\[
 f_2(x)=\sum_{k=0}^d c_k^{(2)}\binom nk x^k,\qquad G_2(\chi,\omega)=\sum_{k=0}^d c_k^{(2)}\binom nk \chi^k\wedge \omega^{n-k}.
\]
We define the formal $j$-th derivative with respect to $\chi$ by
\[G_2^{(j)}(\chi,\omega)=\sum_{k=j}^d c_k^{(2)}\binom nk \frac{k!}{(k-j)!}\chi^{k-j}\wedge \omega^{n-k},\]
for all $0 \le j \le d$. By Lemma 2.22 of \cite{ChenNieXuNumericalCriterion}, $G_2^{(j)}(\chi,\omega)$ is strictly strongly positive if $\chi\in\Upsilon_{g_2}(\omega)$. We can define a similar expression for other polynomials like $f_{2,T}$ or other classes like $\pi^*\omega$.

Now we make the following definition:
\begin{defn}
Let $\Theta$ be a real closed $(p,p)$ on a smooth manifold $Y$. Then we say that $[\Theta]$ is \emph{strongly nef} if there exists strongly positive smooth closed $(p,p)$ forms $\Theta_i$ such that $[\Theta_i]\to[\Theta]$. We say that $[\Theta]$ is \emph{weakly nef} if $\Theta_i$ are weakly positive.
\end{defn}

It is trivial to see that any strongly nef class is also weakly nef. Moreover, a useful property is that if $\Theta$ is weakly nef, then
\begin{equation}\label{eq:nonnegative-intersection}
 \int_V \nu^*\Theta\wedge\xi_1\wedge\cdots\wedge\xi_{k-p}\ge0
\end{equation}
for every holomorphic map $\nu:Z\to Y$ from a compact K\"ahler manifold $Z$, every irreducible subvariety $V\subset Z$ of dimension $k\ge p$, and all smooth semi-positive closed $(1,1)$-forms $\xi_i$ on $Z$. By approximation, for all nef class $N$, $[\Theta]\wedge N$ is also strongly (weakly) nef if $[\Theta]$ is strongly (weakly) nef. Moreover, for all modification $\pi$, $\pi^*\Theta$ is strongly (weakly) nef if $\Theta$ is strongly (weakly) nef.

\begin{lem}\label{nonnegative intersection}
Let $(\pi,L,D)$ be an admissible triple for $([\chi],f_2)$. Then $G_2^{(j)}(L,\pi^*\omega)$ is strongly nef for $0\le j\le d$. Moreover, $G_2^{(j)}(L+N,\pi^*\omega)$ is also strongly nef for all $N$ nef.
\end{lem}
\begin{proof}
Choose a K\"ahler form $\kappa$ and smooth closed real $(1,1)$-forms $\chi_\ell\in\Upsilon_{g_2}(\pi^*\omega+\varepsilon_\ell\kappa)$ with $[\chi_\ell]\to L$ and $\varepsilon_\ell\downarrow0$. Then $G_2^{(j)}(L,\pi^*\omega)$ is strongly nef since it is the limit of strongly positive forms $G_2^{(j)}(\chi_\ell,\pi^*\omega+\varepsilon_\ell\kappa)$ in cohomology. Then, for any nef class $N$,
\begin{equation}\label{taylor}
 G_2^{(j)}(L+N,\pi^*\omega)=\sum_{i=0}^{d-j}\frac{N^i}{i!}G_2^{(j+i)}(L,\pi^*\omega)
\end{equation}
is also strongly nef.
\end{proof}

\subsection{The space of analytic cycles}
The space of analytic cycles is the counterpart
of Chow varieties for algebraic varieties.
For simplicity, we only consider cycles on compact K\"ahler manifolds, and we assume that all the compact K\"ahler manifolds considered in this paper are connected. For cycles on general complex analytic spaces and more details of the theory, 
we refer the reader to \cite{BarletMagnussonComplexAnalyticCyclesII}.

For each compact K\"ahler manifold $X$ and $n\in\mathbb{N}$,
denote by $\mathcal{C}_n(X)$ \emph{the Barlet space} of compact effective $n$-dimensional analytic cycles of $X$;
see \cite[\S4.1]{BarletMagnussonComplexAnalyticCyclesI}.  By \cite[Theorem 5.1.0.2]{BarletMagnussonComplexAnalyticCyclesII}, 
$\mathcal{C}_n(X)$ is a reduced complex space.  Denote by 
\[ \Sigma_n\to \mathcal{C}_n(X) \] 
the \emph{universal family of compact effective $n$-cycles} of $X$,
which is a proper analytic family of $n$-cycles; see \cite[Theorem 4.6.1]{BarletMagnussonComplexAnalyticCyclesI}.

\begin{lem}\label{lem:barlet-curves}
Let $Y$ be a compact K\"ahler manifold of complex dimension $n$.
   \begin{itemize}
       \item [\emph{(i)}] The complex space $\mathcal{C}_1(Y)$ has countably many
  compact irreducible components.  For each irreducible component $B$ of $\mathcal{C}_1(Y)$, 
  let $\Sigma_B$ be the pullback of $\Sigma_1$ to $B$.  Then the fibres $C_b$ of 
  $\Sigma_B \to B$ for all $b\in B$ have the same homology class as 1-cycles of $Y$.  Moreover, the 
  \emph{set-theoretical graph} 
  \[ |\Sigma_B|\coloneqq \{ (b, y) \in B \times Y \mid y\in \Supp C_b \} \]
  is a compact analytic subset of $B\times Y$.

  \item [\emph{(ii)}] Let $B$ be an irreducible component of $\mathcal{C}_1(Y)$. If $B$ contains a reduced irreducible 1-cycle, then such 1-cycles form a dense open subset of $B$.
   \end{itemize}
\end{lem}

\begin{proof}
    (i). The countability of irreducible components of $\mathcal{C}_1(Y)$ is proved on \cite[page 99]{BarletMagnussonComplexAnalyticCyclesII};
    see the paragraphs just following \cite[Corollary 5.8.2.6]{BarletMagnussonComplexAnalyticCyclesII}.  
    Moreover, the irreducible components are compact by \cite[Remarks (iii), page 563]{BarletMagnussonComplexAnalyticCyclesII}.
    By the remark following \cite[Lemma 6.3.2.5]{BarletMagnussonComplexAnalyticCyclesII}, the map
    \[ \Phi\colon \mathcal{C}_1(Y) \to H^{2n-2}_c(Y, \mathbb R) = H^{2n-2}(Y, \mathbb R), \quad c \mapsto [\Sigma_{1,c}]_Y \]
    is locally constant,
    where $c\in \mathcal{C}_1(Y)$ is a point, $\Sigma_{1,c}$ is the fibre of $\Sigma_1\to \mathcal{C}_1(Y)$
    over $c$, and $[\Sigma_{1,c}]_Y$ is the topological fundamental class of $\Sigma_{1,c}$
    in the sense of \cite[Definition 6.3.2.4]{BarletMagnussonComplexAnalyticCyclesII}.
    Let $B$ be an irreducible component of $\mathcal{C}_1(Y)$ equipped with the reduced structure.
    Then $B$ is a path connected; cf. \cite[Proposition 2.4.15]{BarletMagnussonComplexAnalyticCyclesI}.
    Hence $\Phi$ is constant on $B$, so the homology classes $[C_b]_{\RR}\in H_2(Y, \mathbb R)$ is constant for $b\in B$.
    Finally, $|\Sigma_B|$ is a closed analytic subset of $B\times Y$ by \cite[Proposition 4.3.3]{BarletMagnussonComplexAnalyticCyclesI};
    it is compact as $B, Y$ are compact.

    \medskip 
    (ii). For each $b\in B$, let $w(C_b)$ be the weight of the 1-cycle $C_b$.
    By \cite[Remark, page 487]{BarletMagnussonComplexAnalyticCyclesI}, $C_b$ is reduced and irreducible if and only if $w(C_b) = 1$. If $B$ contains a reduced irreducible 1-cycle, by \cite[Proposition 4.7.2]{BarletMagnussonComplexAnalyticCyclesI}, the set $\{ b\in B\mid w(C_b)\ge 2 \}$
    is a proper closed analytic subset of $B$.
    So its complement is open and dense.
\end{proof}

Keep the notation and assumption in Lemma \ref{lem:barlet-curves} (ii).
The evaluation of 1-cycles gives a holomorphic map $|\Sigma_B|\to Y$.
The following lemma is an analogue of the rigidity lemma \cite[Lemma 1.15]{DebarreHigherDimensionalGeometry} in this analytic situation.

\begin{lem}\label{resolution-graph}
    Let $Y$ be a compact K\"ahler manifold, and let $B$ be an irreducible component of $\mathcal{C}_1(Y)$
    equipped with the reduced structure.  Suppose that
    \begin{itemize}
        \item $B$ contains a reduced and irreducible curve, and that
        \item a holomorphic map 
              \[ \pi\colon Y\to X \] 
              to a compact K\"ahler manifold $X$
              contracts $C_b$ to a point for a general point $b\in B$. 
    \end{itemize}
    Then there are 
    \begin{itemize}
        \item smooth compact K\"ahler manifolds $S$ and $\mathcal C$,
        \item a proper bimeromorphic morphism $\pi_0\colon S\to B$, and
        \item holomorphic maps
              \[ p\colon\mathcal{C}\to S, \quad \pi_1\colon\mathcal{C}\to Y, \; \text{and} \quad \pi_2\colon S\to X \]
    \end{itemize}
    such that
    \[ \pi\circ\pi_1=\pi_2\circ p \quad \text{and} \quad \dim\mathcal C=\dim S+1. \]  
    Moreover, for general $s\in S$, the map $\pi_1$ sends $p^{-1}(s)$ onto
    $C_{\pi_0(s)}$ with degree one, and the compact analytic set $\pi_2(S)$
    contains $\pi(\Supp C_b)$ for every $b\in B$.
\end{lem}

\begin{proof}
    Let $\mathcal C_1(\pi)$ be the space of non-empty
    compact 1-cycles in $Y$ whose support lies in a single fibre of $\pi$.
    By \cite[Proposition 12.4.3.5]{BarletMagnussonComplexAnalyticCyclesII}, $\mathcal{C}_1(\pi)$
    is a closed analytic subset of $\mathcal{C}_1(Y)$, and there is a natural holomorphic map
    \[ f\colon \mathcal{C}_1(\pi) \to X \]
    which assigns each 1-cycle contained in $\pi^{-1}(x)$ to $x\in X$.
    By hypothesis, $\mathcal C_1(\pi)$ contains a dense open subset of $B$.
    As $B$ is irreducible, $B$ is contained in $\mathcal{C}_1(\pi)$.  Thus, restricting $f$ to $B$
    gives a holomorphic map
    \[ q\colon B \to X \]
    such that
    \[ \pi(\Supp C_b) = \{q(b)\} \quad \text{for each} \; b\in B. \]

    By \cite[Theorem 12.3.4.1]{BarletMagnussonComplexAnalyticCyclesII}, $\mathcal{C}_1(Y)$ is a K\"ahler complex analytic space.
    Hence by \cite[Lemma 12.3.2.1]{BarletMagnussonComplexAnalyticCyclesII}, $B$ is also a K\"ahler space.
    By Lemma \ref{lem:barlet-curves} (i), $B$ is compact.
    As $B$ is a compact reduced K\"ahler space, 
    by \cite[Theorem 12.4.1.4]{BarletMagnussonComplexAnalyticCyclesII}, 
    we can take a proper bimeromorphic morphism
    \[ \pi_0\colon S\to B \]
    from a compact K\"ahler manifold $S$.  Set
    \[ \pi_2\coloneqq q\circ \pi_0\colon S \to X. \]
    
    Let $\Sigma_S$ be the pullback of $\Sigma_B$ to $S$, which is a proper analytic family 
    of 1-cycles of $Y$ over $S$.  Its set-theoretic graph 
    \[ \mathcal{G}_S \coloneqq \{ (s,y)\in S\times Y\mid y\in \Supp \big((\Sigma_S)_s\big) \} \]
    is an analytic closed subset of $S\times Y$ of dimension $1+\dim S$
    (equipped with the reduced structure); see \cite[Proposition 4.3.3]{BarletMagnussonComplexAnalyticCyclesI}.
    Then the canonical projection $\mathcal{G}_S\to S$ is proper and surjective.
    The compact space $\mathcal{G}_S$ has finitely many irreducible components,
    whose images in $S$ are closed analytic subsets of $S$ \cite[Corollary 3.7.16]{BarletMagnussonComplexAnalyticCyclesI}.
    As $S$ is irreducible, there exists an irreducible component $W$ of $\mathcal{G}_S$ 
    mapping onto $S$.  By \cite[Theorem 4.3.11]{BarletMagnussonComplexAnalyticCyclesI},
    each irreducible component of $\mathcal{G}_S$ is of dimension $1+\dim S$.
    Since $W$ is a closed analytic subset of the K\"ahler space $S\times Y$,
    by \cite[Lemma 12.3.2.1]{BarletMagnussonComplexAnalyticCyclesII}, $W$ is a compact K\"ahler space of dimension $1+\dim S$.
    Denote by
    \[ \operatorname{pr}_S\colon W \to S \quad \text{and} \quad \operatorname{pr}_Y\colon W \to Y \]
    the canonical projections.
    Again by \cite[Theorem 12.4.1.4]{BarletMagnussonComplexAnalyticCyclesII}, we can take a proper bimeromorphic morphism
    \[ \rho\colon \mathcal{C} \to W \]
    from a smooth compact K\"ahler manifold $\mathcal{C}$.  Set
    \[ p\coloneqq \operatorname{pr}_S\circ\rho \quad \text{and} \quad \pi_1\coloneqq \operatorname{pr}_Y\circ\rho. \]
    It is evident that $\pi\circ\pi_1=\pi_2\circ p$.
    We include the following commutative diagram for convenience of the readers.
    \[\xymatrix{
    \mathcal{C}\ar[d]_{\rho}\ar@/^1pc/[rrrd]^{\pi_1} & & &  \\
    W\ar[r]\ar[rd]_{\operatorname{pr_S}} & \mathcal{G}_S\ar[r]\ar[d] & |\Sigma_B|\ar[r]\ar[d] & Y\ar[d]^{\pi} \\
     & S\ar[r]^-{\pi_0} & B\ar[r]^-q & X
    }\]

    Now, take a general point $s\in S$.
    By Lemma \ref{lem:barlet-curves} (ii), the fibre $C_{\pi_0(s)}$ of $\Sigma_B\to B$ of $\pi_0(s)$
    is a reduced and irreducible 1-cycle.
    By construction, the fibre $W_s$ of $\operatorname{pr}_S$ over $s\in S$
    is a non-empty closed analytic subset of $\{s\}\times \Supp C_{\pi_0(s)}$
    of dimension $\ge 1$ \cite[Corollary 2.4.30]{BarletMagnussonComplexAnalyticCyclesI}.
    Hence $W_s$ is a reduced and irreducible curve that is isomorphic to $C_{\pi_0(s)}$.

    Pick a proper analytic closed subset $Z\subset W$ such that $\rho$
    is an isomorphism over $W\setminus Z$.  Denote by $E\coloneqq \rho^{-1}(Z)$.
    It is evident that both $Z$ and $E$ have dimension $\le \dim S$.
    By \cite[Proposition 4.1.9]{BarletMagnussonComplexAnalyticCyclesI}, for a general $s\in S$, the fibres 
    $Z_s, E_s$ are finitely many points or empty.
    We can assume that $p$ is a submersion at every point of $p^{-1}(s)$.
    Indeed, by \cite[Lemma 2.3.33]{BarletMagnussonComplexAnalyticCyclesI}, the locus $N\subset \mathcal{C}$
    where $p$ is not a submersion is a closed analytic subset of $\mathcal{C}$;
    by \cite[Corollary 3.7.16]{BarletMagnussonComplexAnalyticCyclesI}, $p(N)$ is a closed analytic subset of $S$;
    by \cite[Exercise, page 259]{BarletMagnussonComplexAnalyticCyclesII}, $p(N)$ has empty interior in $S$.
    Then for a general $s\in S$, $p^{-1}(s)$ is a smooth compact curve, and $\rho$
    identifies $p^{-1}(s)\setminus E_s$ with $W_s\setminus Z_s$.
    As $W_s\setminus Z_s$ is isomorphic to an open subset of the reduced and irreducible curve $C_{\pi_0(s)}$,
    we deduce that $\pi_1$ maps $p^{-1}(s)$ onto $C_{\pi_0(s)}$ with degree one.

    Again by \cite[Corollary 3.7.16]{BarletMagnussonComplexAnalyticCyclesI}, the proper map $q\colon B\to X$
    has compact analytic image in $X$.  Since $\pi_0$ is surjective and $\pi(\Supp C_b) = \{ q(b)\}$
    for each $b\in B$, we get
    \[ \pi_2(S)= q(B)=\bigcup_{b\in B}\pi(\Supp C_b), \]
    which proves the last claim.
\end{proof}

\subsection{Image of contracted negative curves}
In this subsection, we show that the images of contracted curves satisfying 
certain negativity condition is contained in countably many compact
analytic subsets admitting an explicit dimension upper bound.

\begin{lem}\label{negative fiber}
    Let $X$ be a compact K\"ahler manifold of dimension $n\geq 2$ with a K\"ahler form $\omega$.   Let 
    \[ \pi\colon Y\to X \] 
    be a proper bimeromorphic morphism with $Y$ a compact K\"ahler manifold.  Fix 
    \begin{itemize}
        \item an integer $0\leq m\leq n-1$,
        \item a constant $c\in\RR$, and
        \item a class $L\in H^{1,1}(Y,\RR)$.
    \end{itemize}
    Assume that the class
    \[
        (L-c\pi^*\omega)(\pi^*\omega)^m\in H^{m+1,m+1}(Y,\RR)
    \]
    is weakly nef.

    Then the set of points $x\in X$ for which $\pi^{-1}(x)$ contains a
    reduced irreducible compact curve $C$ satisfying
    \[ L\cdot C\coloneqq \int_C L<0 \]
    is contained in a countable union of compact
    analytic subsets of $X$ whose dimensions are $<m$.
    In particular, when $m=0$, this set is empty.
\end{lem}

\begin{proof}
    If $m=0$, then the strongly nef is the same as the nef condition. Since $\pi^*\omega\cdot C=0$, we get
    $L\cdot C\geq 0$. Thus, we can assume $m\geq 1$ in the remaining of the proof.

    \medskip
    \emph{Step 1}.
    Let $C\subset Y$ be a reduced and irreducible curve such that $\pi(C)$ is a point $x\in X$ and $L\cdot C < 0$.
    Let $B$ be an irreducible component of $\mathcal{C}_1(Y)$
    containing $C$, that is, there is a point $b_0\in B$ such that
    the cycle $C_{b_0}$ parametrised by $b_0$ is $C$.
    By Lemma \ref{lem:barlet-curves}(i), for every $b\in B$, we have
    \begin{equation}\label{intersection-0}
        \pi^*\omega\cdot C_b = \pi^*\omega\cdot C = 0 \quad \text{and} \quad L\cdot C_b=L\cdot C.
    \end{equation}
    Moreover, by Lemma \ref{lem:barlet-curves}(ii), for a general $b\in B$, 
    the cycle $C_b$ is reduced and irreducible. Then by the projection formula \cite[Proposition 4.2.78]{BarletMagnussonComplexAnalyticCyclesI}, we get 
    \[ 0 = \pi^*\omega\cdot C_b = \omega\cdot \pi_*(C_b) , \]
    which implies that $\pi$ contracts the curve $C_b$ to a point of $X$ for a general $b\in B$.

    \medskip
    \emph{Step 2}.
    Take $p\colon\mathcal C\to S$, $\pi_0$, $\pi_1$ and $\pi_2$ as in
    Lemma \ref{resolution-graph}.  Set
    \[ t\coloneqq \dim S \quad \text{and} \quad r\coloneqq \dim\pi_2(S). \] 
    Pick a K\"ahler form $\eta$ on $S$.
    Assume that $r\geq m$.  Apply \eqref{eq:nonnegative-intersection} for $(L-c\pi^*\omega)(\pi^*\omega)^m$
    to $Z=V=\mathcal C$ and $\nu=\pi_1$. 
    Then taking $r-m$ copies of $p^*(\pi_2^*\omega)$ and $t-r$ copies of $p^*\eta$ gives
    \begin{equation}\label{U-condition}
            0 \leq \int_{\mathcal C} \pi_1^*\!\bigl((L-c\pi^*\omega)(\pi^*\omega)^m\bigr) \wedge p^*\!\bigl((\pi_2^*\omega)^{r-m}\wedge\eta^{t-r}\bigr) = \int_{\mathcal C} \pi_1^*(L-c\pi^*\omega) \wedge p^*\!\bigl((\pi_2^*\omega)^r\wedge\eta^{t-r}\bigr).
    \end{equation}
    By the proof of Lemma \ref{resolution-graph}, for general $s\in S$, the fibre 
    $F_s\coloneqq p^{-1}(s)$ is a smooth, compact, reduced and irreducible curve.
    Moreover, by Lemma \ref{resolution-graph}, the restriction of $\pi_1$ to $F_s$ has degree one onto $C_{\pi_0(s)}$.
    Hence $(\pi_1|_{F_s})_*F_s = C_{\pi_0(s)}$ as cycles.  
    Then by projection formula \cite[Proposition 4.2.78]{BarletMagnussonComplexAnalyticCyclesI}, we get
    \begin{equation}\label{fibre-int}
            \int_{F_s}\pi_1^*(L-c\pi^*\omega)
            = \int_{C_{\pi_0(s)}} (L-c\pi^*\omega) = L\cdot C_{\pi_0(s)}-c\,\pi^*\omega\cdot C_{\pi_0(s)}
             = L\cdot C,
    \end{equation}
    where we have applied $\pi^*\omega\cdot C_{\pi_0(s)} = 0$ by \eqref{intersection-0}.

    \medskip
    \emph{Step 3}.
    In this step, we determine \eqref{U-condition} in terms of $L\cdot C$. As $S$ is compact, connected and oriented, we get
    \[ H^{2t}(S,\mathbb R)\cong \mathbb R. \] Thus, for every smooth real $2t$-form $\tau$ on $S$, by Stokes' theorem on the compact manifold $\mathcal C$, there exists a unique constant $\mu\in\mathbb R$ independent of $\tau$ such that
    \[ \int_{\mathcal C}\pi_1^*(L-c\pi^*\omega)\wedge p^*\tau = \mu\int_S\tau \]
    for every smooth real $2t$-form $\tau$ on $S$. 
    
    Pick a non-empty open subset $T\subset S$ over which $p$
    is a submersion \cite[Lemma 2.3.33]{BarletMagnussonComplexAnalyticCyclesI} and for each $s\in T$,
    the restriction of $\pi_1$ to $p^{-1}(s)$ has degree one onto $C_{\pi_0(s)}$.
    Take a smooth $2t$-form $\alpha$ supported in $T$ with $\int_T \alpha = 1$.  Then
    by Fubini’s theorem and \eqref{fibre-int}, we get
    \[
            \mu\int_T\alpha = \int_{p^{-1}(T)}\pi_1^*(L-c\pi^*\omega)\wedge p^*\alpha =\int_T\left(\int_{F_s}\pi_1^*(L-c\pi^*\omega)\right)\alpha =(L\cdot C)\int_T\alpha.
    \]
    So $\mu=L\cdot C$. In particular, for $\tau = (\pi_2^*\omega)^r\wedge \eta^{t-r}$ as in \eqref{U-condition}, we get
    \begin{equation}\label{U-condition-3}
            0\le \int_{\mathcal C} \pi_1^*\!\bigl((L-c\pi^*\omega)(\pi^*\omega)^m\bigr) \wedge p^*\!\bigl((\pi_2^*\omega)^{r-m}\wedge\eta^{t-r}\bigr) = (L\cdot C)\int_S(\pi_2^*\omega)^r\wedge\eta^{t-r}.
    \end{equation}
    This gives \eqref{U-condition} in terms of $(L\cdot C)$ as desired.

    \medskip
    \emph{Step 4}.
    As $\pi_2^*\omega$ is semipositive and has rank $r$ on a non-empty open subset of $S$, we have
    \[ \int_S (\pi_2^*\omega)^r \wedge \eta^{t-r} > 0. \]
    Since $L\cdot C<0$, this is a contradiction.  Hence $r<m$.

    By Lemma \ref{resolution-graph}, the compact analytic set
    $\pi_2(S)\subseteq X$ contains the images of the supports of all cycles parametrised by $B$.
    Taking the union over the countably many irreducible components in
    Lemma \ref{lem:barlet-curves}(i) that contain a negative fibre curve proves the lemma.
\end{proof}

\subsection{Approximation by a resolution}\label{subsec:vertical-curves}

In this section, we prove a proposition about the approximation by a resolution:

\begin{prop}\label{divisor correction}
    Let $(X,\omega)$ be a compact K\"ahler manifold of dimension $n\ge 2$, and let $\pi\colon Y\to X$
    be a composition of blow-ups along smooth centres.  Let 
    \[ [\chi]\in H^{1,1}(X,\mathbb R) \quad \text{and} \quad L\coloneqq \pi^*[\chi] - [D], \]
    where the real divisor $D$ is either effective or supported on the $\pi$-exceptional divisors.  Let 
    \[ d=\deg f_2 \quad \text{and} \quad m = n-d. \]
    Assume that $G_2^{(j)}(L, [\pi^*\omega])$ is strongly (weakly) nef for every $0\le j\le d$.

    Then for every sufficiently small $\varepsilon>0$, there exist 
    \begin{itemize}
        \item a modification $\pi_\varepsilon\colon W\to Y$,
        \item effective $\mathbb Q$-divisors $D_\varepsilon, E_\varepsilon$ on $W$, and
        \item a class $L_\varepsilon\in H^{1,1}(Y, \mathbb R)$
    \end{itemize}
    such that the following properties hold.  Write
    \[ \Pi=\pi\circ\pi_{\varepsilon} \quad \text{and} \quad A_{\varepsilon} = \pi_{\varepsilon}^*L_{\varepsilon}-[E_{\varepsilon}]. \]
    Then
    \begin{enumerate}
      \item[\textup{(1)}] $L_{\varepsilon}-L$ is K\"ahler and $L_{\varepsilon}\to L$ as $\varepsilon\downarrow 0$.
      \item[\textup{(2)}] The divisor classes satisfy
            \[ \pi_{\varepsilon}^*L_{\varepsilon} =\Pi^*([\chi]+\varepsilon[\omega])-[D_{\varepsilon}]+[E_{\varepsilon}] \quad \text{in} \; H^{1,1}(W,\mathbb R),
            \]
            and
            \[ [E_{\varepsilon}]\cdot(\Pi^*\omega)^m=0 \quad \text{in} \; H^{m+1,m+1}(W,\mathbb R). \]
     \item[\textup{(3)}] Each $G_2^{(j)}(A_{\varepsilon}, \Pi^*\omega)$ is strongly (weakly) nef, and $A_{\varepsilon}+C\Pi^*\omega$ is nef for some $C>0$.
\end{enumerate}
\end{prop}

\begin{proof}
    (1)
    Pick an effective exceptional real divisor $E_0$ on $Y$ such that
    $H=\pi^*[\omega]-[E_0]$ is K\"ahler \cite[Lemma 3.5]{DemaillyPaunKahlerCone}.  
    Approximate $D+\varepsilon E_0$ on its irreducible components
    by a rational divisor $\widetilde D$, which preserves coefficient signs.
    We can assume that the absolute values of coefficients of $\widetilde{D} - (D + \varepsilon E_0)$ are $\le \varepsilon^2$.
    Set  
    \[ L_{\varepsilon} \coloneqq \pi^*([\chi]+\varepsilon[\omega])-[\widetilde D]. \]
    (Note that $\widetilde{D}$ depends on $\varepsilon$.)    
    A direct computation gives that
    \[ L_{\varepsilon} = L + \varepsilon H + [D + \varepsilon E_0 - \widetilde{D}]. \]
    By construction, we get $L_{\varepsilon} \to L$ as $\varepsilon\downarrow 0$. 
    As $(L_{\varepsilon}-L)/\varepsilon\to H$ as $\varepsilon \downarrow 0$, the
    openness of the K\"ahler cone shows that $L_{\varepsilon} - L$ is K\"ahler 
    for $\varepsilon>0$ sufficiently small.  
    In the remaining of the proof, we fix such an $\varepsilon$.

    \medskip
    (2)
    Keep the notation as above.  The proof of (2) consists of 4 steps.

    \medskip
    \emph{Step 1}.
    Pick $q\in \mathbb{N}$ such that $q\widetilde D$ is integral, and set 
    \[ \mathcal{M}\coloneqq \mathcal{O}_Y(-q\widetilde D). \]
    For each $k\in \mathbb{N}$, let $B_k\subseteq Y$ be the locus where the evaluation map
    \begin{equation}\label{evaluation-map}
        \pi^*\pi_*(\mathcal{M}^{\otimes k})\rightarrow \mathcal{M}^{\otimes k}
    \end{equation}
    is not surjective, that is, the locus where $\mathcal{M}^{\otimes k}$ is not globally generated over $X$.  Set
    \[ Z_k\coloneqq \pi(B_k), \]
    which is an analytic closed subset of $X$.
    Indeed, $B_k$ is the support of the cokernel of \eqref{evaluation-map}, so 
    $B_k$ is an analytic closed subset of $Y$ \cite[Theorem 3.3.8 ]{BarletMagnussonComplexAnalyticCyclesI};
    as $\pi$ is proper, by \cite[Corollary 3.7.16]{BarletMagnussonComplexAnalyticCyclesI}, $Z_k$
    is an analytic closed subset of $X$.
    For each $a\in \mathbb{N}$, it is evident that $B_{ak}\subseteq B_k$, 
    and hence $Z_{ak}\subseteq Z_k$.
    Thus, the sets $\{Z_{k!}\}_{k\in \mathbb{N}}$ form a descending
    chain of closed analytic subsets of the compact complex manifold $X$.
    By \cite[Corollaire 11.10]{VoisinTheorieDeHodge}, this chain stabilises
    at an analytic closed subset $Z_{\varepsilon}\subseteq X$.
    Pick $k_0\in \mathbb{N}$ such that
    \[ Z_{k!} = Z_{\varepsilon} \]
    for every $k\ge k_0$.

    \medskip
    \emph{Step 2}.
    In this step, we show that $\dim Z_{\varepsilon} < m$. 
    To this end, let $x\in X$ and assume that the fibre 
    $F\coloneqq \pi^{-1}(x)$ contains no irreducible curve
    $C$ with $L\cdot C<0$, i.e. $L\cdot C \ge 0$ for each irreducible curve $C\subseteq F_{\operatorname{red}}$,
    where $F_{\operatorname{red}}$ is the reduced analytic space associated to $F$.
    As $\pi$ is a composition of blow-ups, it is projective.  
    Pick a $\pi$-ample line bundle $\mathcal{A}$ on $Y$.
    By (1), $L_{\varepsilon}-L$ is K\"ahler, then by openness of K\"ahler cone,
    \[ L_{\varepsilon} - L - \delta c_1(\mathcal{A}) \] 
    is also K\"ahler for a $\delta>0$ sufficiently small.
    Then for each irreducible curve $C\subseteq F$, we get
    \[
      \bigl(c_1(\mathcal{M})-q\delta c_1(\mathcal{A})\bigr)\cdot C
       =q\bigl(L_{\varepsilon}-\delta c_1(\mathcal{A})\bigr)\cdot C  = q\bigl( L_{\varepsilon} - L - \delta c_1(\mathcal{A}) \bigl)\cdot C + qL \cdot C \ge 0.
    \]
    Note that $F_{\operatorname{red}}$ is projective.
    Thus, $c_1(\mathcal{M})|_{F_{\operatorname{red}}}$ is the sum of a nef
    class and the ample class $q\delta c_1(\mathcal{A})|_{F_{\operatorname{red}}}$.
    By Kleiman's criterion, $\mathcal{M}|_{F_{\operatorname{red}}}$ is ample.
    Hence by \cite[Proposition 1.2.16]{LazarsfeldPositivityI}, $\mathcal{M}|_F$ is ample. 
    By \cite[Chap. II, Lemma 5.15]{NakayamaZariskiDecomposition}, there exists a Zariski open neighbourhood
    $U$ of $x\in X$ such that $\mathcal{M}$ is ample on each fibre of $\pi$ over $U$.
    Applying \cite[Chap. II, conditions (3) and (5), page 25]{NakayamaZariskiDecomposition}
    to $\pi^{-1}(U)\to U$, we see that the evaluation map \eqref{evaluation-map}
    \[ \pi^*\pi_*(\mathcal{M}^{\otimes r})\rightarrow \mathcal{M}^{\otimes r} \]
    is surjective at every point of $F_{\operatorname{red}}$ for all sufficiently large $r\gg k_0$.
    Hence $B_r \cap F_{\operatorname{red}} = \emptyset$.
    Thus, $x\notin Z_r$.  Pick $k\ge\max\{k_0,r\}$.  Since $r$ divides $k!$,
    Step 1 gives $Z_{\varepsilon} = Z_{k!}\subseteq Z_r$.  Hence $x\notin Z_\varepsilon$.
    Consequently, for every point $z\in Z_{\varepsilon}$, the fibre $\pi^{-1}(z)$ contains 
    an irreducible curve $C\subset Y$ such that $L\cdot C < 0$. 

    By definition, we have
    \[ G_2^{(d-1)}(L,[\pi^*\omega]) = d!\,(L-c[\pi^*\omega])\,[\pi^*\omega]^m, \]
    where $c$ is the root of $f_2^{(d-1)}$. 
    By assumption, $G_2^{(d-1)}(L, [\pi^*\omega])$ is strongly (weakly) nef.
    Then Lemma \ref{negative fiber} shows that
    $Z_{\varepsilon}\subseteq\bigcup_{\nu\ge 1} S_{\nu}$, where each
    $S_{\nu}$ is a closed analytic subset of $X$ of dimension $<m$.
    Hence $\dim Z_{\varepsilon} < m$.
    In particular, if $m=0$, then $Z_{\varepsilon} = \emptyset$.

    \medskip
    \emph{Step 3}.
    In this step, we construct the modification $\pi_{\varepsilon}\colon W\to Y$.
    Set $N\coloneqq q\,k_0!$.  Let
    \[ \mathcal{I}\coloneqq \pi_*\bigl(\mathcal{O}_Y(-N\widetilde{D})\bigl) 
    = \pi_*(\mathcal{M}^{\otimes k_0!}), \]
    which is a coherent sheaf on $X$.  Write
    \[ \widetilde{D} = \widetilde{D}^+ - \widetilde{D}^-, \]
    where $\widetilde{D}^+, \widetilde{D}^-$ are effective rational divisors without common irreducible components.
    By assumption, $\widetilde{D}^-$ is $\pi$-exceptional.
    As $\pi_*\mathcal{O}_Y = \mathcal{O}_X$, we get
    \[ \pi_*\bigl(\mathcal{O}_Y(-N\widetilde{D})\bigl) = \pi_*\bigl( \mathcal{O}_Y(N\widetilde{D}^- - N\widetilde{D}^+) \bigl)
    \subseteq \pi_*\bigl( \mathcal{O}_Y(N\widetilde{D}^-)\bigl) = \mathcal{O}_X. \]
    Thus, $\mathcal{I}$ is an ideal sheaf of $\mathcal{O}_X$.

    Take a principalisation $\pi_\varepsilon\colon W\to Y$ of
    $\mathcal I\mathcal O_Y$ by blow-ups along smooth centres \cite[Theorem 1.10]{BierstoneMilmanCanonicalDesingularization}.
    There exists an effective integral divisor $F_{\varepsilon}$ on $W$ such that
    \[ \mathcal{I}\mathcal{O}_W = \mathcal{O}_W(-F_{\varepsilon}). \]
    Set
    \[ D_{\varepsilon}\coloneqq \frac{1}{N} F_{\varepsilon} \quad \text{and} \quad \Pi=\pi\circ\pi_{\varepsilon}\colon W\to X.\]
    As every local section of $\mathcal{I}$ pulls back to a section of
    $\mathcal{O}_W(-N\pi_{\varepsilon}^*\widetilde D)$, we get
    \begin{equation}\label{inclusion-subsheaves}
        \mathcal{O}_W(-ND_{\varepsilon}) = \mathcal{I}\mathcal O_W \subseteq\mathcal O_W(-N\pi_\varepsilon^*\widetilde D).
    \end{equation}
    Denote by $(N\pi_{\varepsilon}^*\widetilde{D})^+$ the positive part of $N\pi_{\varepsilon}^*\widetilde{D}$. 
    As $\mathcal{I}\mathcal{O}_W\subseteq \mathcal{O}_W$, 
    the inclusion \eqref{inclusion-subsheaves} gives
    \[ \mathcal{O}_W(-ND_{\varepsilon}) = \mathcal{I}\mathcal{O}_W \subseteq \mathcal{O}_W\cap\mathcal{O} _W(-N\pi_{\varepsilon}^*\widetilde{D})
      = \mathcal{O}_W\bigl(-(N\pi_{\varepsilon}^*\widetilde{D})^+\bigr), \]
    where the intersection is taken in the sheaf of meromorphic functions on $W$.
    Then comparing vanishing orders along prime divisors gives
    $ND_{\varepsilon}\ge (N\pi_{\varepsilon}^*\widetilde{D})^+ \ge N\pi_{\varepsilon}^*\widetilde{D}$.  Hence
    \[ E_\varepsilon\coloneqq D_{\varepsilon} - \pi_{\varepsilon}^*\widetilde{D} \]
    is an effective $\mathbb{Q}$-divisor.

    Over $X\setminus Z_{\varepsilon}$, by construction in Step 1, the evaluation map \eqref{evaluation-map}
    for $\mathcal{M}^{\otimes k_0!}$ is surjective; equivalently, the evaluation map
    \[ \pi^*\mathcal{I} \to \mathcal{O}_Y(-N\widetilde{D}) \]
    is surjective on $\pi^{-1}(X\setminus Z_{\varepsilon})$.  Thus, the induced map
    \[ \Pi^*\mathcal{I} \to \mathcal{O}_W(-N\pi_{\varepsilon}^*\widetilde{D}) \]
    is surjective on $\Pi^{-1}(X\setminus Z_{\varepsilon})$.  Then the inclusion \eqref{inclusion-subsheaves}
    is identity on $\Pi^{-1}(X\setminus Z_{\varepsilon})$.  Therefore,
    \[ \Pi(\Supp E_{\varepsilon})\subseteq Z_{\varepsilon}. \]

    \medskip
    \emph{Step 4}.
    We finish the proof of (2) in this step.
    Pulling back $L_{\varepsilon}$ to $W$ gives
    \[ \pi_{\varepsilon}^*L_{\varepsilon} = \Pi^*([\chi]+\varepsilon[\omega]) - [\pi_{\varepsilon}^*\widetilde{D}]
      =\Pi^*([\chi]+\varepsilon[\omega]) - [D_{\varepsilon}] + [E_{\varepsilon}] \quad \text{in} \; H^{1,1}(W,\mathbb{R}).
    \]
    It remains to prove the vanishing. 
    If $m=0$, then $Z_{\varepsilon}$ is empty, so by Step 3, $E_{\varepsilon}=0$. 
    Suppose that $m>0$, and let $Q$ be an irreducible component of $E_{\varepsilon}$. 
    Let $\mu\colon\widehat{Q}\to W$ be a
    resolution of $Q$ followed by its inclusion in $W$. 
    Since $\dim\Pi(Q)<m$, the map $\Pi\circ\mu$ has rank $<m$.
    Thus, $(\Pi\circ\mu)^*\omega^m=0$ as a differential form. 
    The projection formula gives
    \[ [Q]\cdot[\Pi^*\omega]^m = \mu_*\bigl((\Pi\circ\mu)^*[\omega]^m\bigr)=0. \]
    Then summing over the irreducible components of $E_\varepsilon$ with their coefficients 
    gives $[E_\varepsilon]\cdot[\Pi^*\omega]^m=0$ in $H^{m+1,m+1}(W,\mathbb{R})$.  This concludes (2) as desired.

    \medskip
    (3)
    Using $E_\varepsilon(\Pi^*\omega)^m=0$, and apply the K\"ahler condition of $L_\varepsilon-L$ to \eqref{taylor}, we have for all $0\le j\le d$, \[G_2^{(j)}(\pi_\varepsilon^*L_\varepsilon-E_\varepsilon,\Pi^*\omega)=\pi_\varepsilon^*G_2^{(j)}(L_\varepsilon,\pi^*\omega)\] is strongly (weakly) nef.
    
    Recall from the construction in (2) that
    \[ A_\varepsilon=\Pi^*([\chi]+\varepsilon[\omega])-[D_\varepsilon] \quad \text{and} \quad \mathcal{I}\mathcal{O}_W=\mathcal{O}_W(-ND_{\varepsilon}), \]
    where $\mathcal I\subseteq\mathcal O_X$ is a coherent ideal sheaf and $N$
    is a positive integer such that $ND_\varepsilon$ is integral. 
    Pick a finite open cover $\{U_i\}$ of $X$ such that $\mathcal{I}$
    is generated on each $U_i$ by holomorphic functions
    $g_{i1},\dots,g_{ir_i}$.  As in Lemma 2.1(ii) of \cite{DemaillyPaunKahlerCone}, let $\{\rho_i^2\}$ be
    a smooth partition of unity subordinate to this cover, and define
    \[\psi\coloneqq \frac{1}{2\pi N}(\log \sum_i\rho_i^2\sum_{\ell=1}^{r_i}|g_{i\ell}|^2), \]
    then there exists $C_0>0$ such that $\ddc\psi\geq -C_0\omega$ on $X$ in the sense of currents.

    Since $\mathcal I\mathcal O_W=\mathcal O_W(-ND_\varepsilon)$, $\psi\circ\Pi-\frac{1}{2\pi N}\log|s|^2$ extends to a smooth function for every local defining equation $s$ of $ND_\varepsilon$. Then the Poincar\'e-Lelong formula gives a smooth closed real $(1,1)$-form
\[
  \ddc(\psi\circ\Pi)-[D_\varepsilon] \ge -C_0\Pi^*\omega
\]
in the class $-[D_\varepsilon]$, where by abuse of notation, $[D_\varepsilon]$ both means the current of integration on $D_\varepsilon$ and the cohomology class of this current. Thus, for $C>0$ such that $\chi+(\varepsilon+C-C_0)\omega$ is semipositive, $A_{\varepsilon}+C[\Pi^*\omega]$ is nef as required.
\end{proof}

\subsection{From strongly nef to admissible}
In this subsection, we transfer the strongly nef condition in Proposition \ref{divisor correction} to the admissible condition.

\begin{lem}\label{raise}
Let $f_2$ be a monic right-Noetherian polynomial of degree $d<n$. If $X$ is a smooth K\"ahler manifold with a nef class $[\omega]$ and another (1,1)-class $[\chi]$ such that $[\chi+C\omega]$ is nef for some $C$ and that $G_2^{(j)}(\chi,\omega)$ is strongly (weakly) nef for $0\le j\le d$. Then for every $\varepsilon>0$, there exists $T_0$ such that $G_{2,T}^{(j)}(\chi+\varepsilon\omega,\omega)$ is strongly (weakly) nef for all $T>T_0$ and $0\le j\le n$.
\end{lem}
\begin{proof}
Fix $0\le j\le d$. For polynomials of degree at most $n-j$, we use the basis
\[
 f_2^{(j)}(x),\ldots,f_2^{(d)}(x),\quad
 (x+C)^{d-j+1},\ldots,(x+C)^{n-j}.
\]
Now we claim that for every $\varepsilon>0$, there exists $T_0$ such that the coefficients of $(f_{2,T})^{(j)}(x+\varepsilon)$ in this basis are positive for all $T>T_0$. 
Indeed, if we assume that
\begin{equation}\label{eq:f2Tj1}
(f_{2,T})^{(j)}(x+\varepsilon) = \sum_{k=j}^{d}a^{(j)}_k f_2^{(k)}(x) + \sum_{\ell=d-j+1}^{n-j}b^{(j)}_{\ell}(x+C)^{\ell}
\end{equation}
where $a^{(j)}_k, b^{(j)}_{\ell}$ are the coefficients, then it is easy to check that $a^{(j+1)}_{k} = a^{(j)}_{k-1}, b^{(j+1)}_{\ell} = (\ell+1)b^{(j)}_{\ell+1}$. So it suffices to show that $a^{(j)}_k, b^{(j)}_{\ell}$ are positive when $j=0$. To prove this positivity, by Taylor expansion,
\[
f_{2,T}(x+\varepsilon) = (x+\varepsilon+T)^{n-d}\sum_{k=0}^{d}\frac{\varepsilon^k}{k!}f_2^{(k)}(x).
\]
For $0\leq k\leq d$, the leading term of $a^{(0)}_{k}$ is $\frac{\varepsilon^{k}}{k!}T^{n-d}$.
For $\ell>d$, the leading term of $b^{(0)}_{\ell}$ is
$\binom{n-d}{\ell-d}\,T^{n-\ell}$. So we have proved the required positivity for large $T$ when $0\le j\le d$.

If $j>d$, then
\begin{equation}\label{eq:f2Tj2}
(f_{2,T})^{(j)}(x+\varepsilon) = \sum_{\ell=0}^{n-j} b^{(j)}_{\ell}(x+C)^{\ell}
\end{equation} with coefficients $b^{(j+1)}_{\ell} = (\ell+1)b^{(j)}_{\ell+1}>0$ for all sufficiently large $T$.

Now we polarize \eqref{eq:f2Tj1} and \eqref{eq:f2Tj2} to write $G_{2,T}^{(j)}(\chi+\varepsilon\omega,\omega)$ as positive linear combinations of $G_2^{(k)}(\chi,\omega)\omega^{k-j}$ and $(\chi+C\omega)^\ell \omega^{n-j-\ell}$ to prove that it is strongly (weakly) nef.
\end{proof}

Next we improve it to the $(f_{2,T},\pi^*\omega)$ nefness.
\begin{lem}\label{lem:weakly-nef-and-nef}
Let $\omega$ be a K\"ahler form on $X$ of dimension $n\ge 2$, and let $\pi:Y\to X$ be a modification, and $\chi$ be a smooth closed real $(1,1)$-form on $Y$. If $f$ is a  monic right-Noetherian polynomial of degree $n$, then $G^{(j)}(\chi,\pi^*\omega)$ is strongly (weakly) nef for all $0\le j\le n$ if and only if $[\chi]$ is $(f,\pi^*\omega)$-nef.
\end{lem}
\begin{proof}
If $[\chi]$ is $(f,\pi^*\omega)$-nef, then there are a Kähler form $\kappa$ on $Y$, $\varepsilon_j\downarrow0$, and smooth closed forms $\chi_j\in\Upsilon_{g}(\pi^*\omega+\varepsilon_j\kappa)$ with $[\chi_j]\to [\chi]$. Then $G^{(j)}(\chi_j,\pi^*\omega+\varepsilon_j\kappa)$ are all strongly positive. By taking the limit, we see that $G^{(j)}(\chi,\pi^*\omega)$ is strongly nef.

Conversely, suppose that $G^{(j)}(\chi,\pi^*\omega)$ is weakly nef for all $0\le j\le n$. Fix a K\"ahler metric $\kappa$ on $Y$. Then for any $\delta>0$, the Taylor expansion \eqref{taylor} gives, for each $j$, each $p$-dimensional irreducible $V$ of $Y$ with $p\ge n-j$, a lower bound for the mixed integral
\[
 \int_V G^{(j)}(\chi+\delta\kappa,\pi^*\omega)\,\kappa^{p-n+j}
 \ \ge\ \frac{n!}{(n-j)!}\delta^{n-j}\int_V\kappa^p .
\]
Here only the final Taylor term is used and all other integrated terms are nonnegative by the weakly nef condition. For fixed $\delta>0$, replace $\pi^*\omega$ by $\pi^*\omega+\varepsilon\kappa$ with small $\varepsilon=\varepsilon(\delta)>0$.
The difference between $G^{(j)}(\chi+\delta\kappa,\pi^*\omega)$ and $G^{(j)}(\chi+\delta\kappa,\pi^*\omega+\varepsilon\kappa)$ can be bounded uniformly in $V$. So that the mixed integral can still be strictly positive. By Theorem 7.2 of \cite{FuLiZhangZhangNumerical}, there exists $\varphi$ on $Y$ such that $\chi+\delta\kappa+\ddc\varphi\in \Upsilon_g(\pi^*\omega+\varepsilon\kappa)$. Taking $\delta, \varepsilon \downarrow0$ proves the $(f,\pi^*\omega)$-nefness. 
\end{proof}

\subsection{Returning to the original class}
\begin{proof}[Proof of Theorem \ref{thm:model-approx}]
Fix $\varepsilon>0$ sufficiently small. In Proposition \ref{divisor correction},
write $\pi_\varepsilon:W_\varepsilon\to Y$, $\Pi=\pi\circ\pi_\varepsilon$, and
\[
 A_\varepsilon=\pi_\varepsilon^*L_\varepsilon-[E_\varepsilon]
           =\Pi^*([\chi]+\varepsilon[\omega])-[D_\varepsilon].
\]
Then by Proposition \ref{divisor correction}(3), Lemma \ref{raise}, and Lemma \ref{lem:weakly-nef-and-nef},
$A_\varepsilon+\varepsilon\Pi^*[\omega]$ is $(f_{2,T},\Pi^*\omega)$-nef for all sufficiently large $T$.
On the reference model $\pi_0:Y_0\to X$, the hypothesis gives
\[
 L_0=\pi_0^*([\chi]-\delta[\omega])-[D_0],\qquad D_0\geq0.
\]
Choose a finite $T\geq T_0$ sufficiently large.
By \eqref{NestingResult}, $L_0$ is also $(f_{2,T},\pi_0^*\omega)$-nef.

First fix a common smooth K\"ahler model $Z$ of $Y$ and $Y_0$ over $X$.
Concretely, by the analytic Chow-Hironaka lemma \cite[page 69]{GuillenNavarroAznarExtensionCriterion}, 
we can resolve the indeterminacy of $\pi_0^{-1}\circ\pi:Y\dashrightarrow Y_0$
by blow-ups along smooth centers.
The resulting modifications $u:Z\to Y$ and $v:Z\to Y_0$ satisfy
$\rho:=\pi\circ u=\pi_0\circ v$.
For each $\varepsilon$, resolve $\pi_\varepsilon^{-1}\circ u:Z\dashrightarrow W_\varepsilon$
in the same way. This gives modifications
$s_\varepsilon:Z_\varepsilon\to Z$ and $p_\varepsilon:Z_\varepsilon\to W_\varepsilon$
with $u\circ s_\varepsilon=\pi_\varepsilon\circ p_\varepsilon$. Set
\[
 q_\varepsilon:=v\circ s_\varepsilon:Z_\varepsilon\to Y_0,\qquad
 \rho_\varepsilon:=\rho\circ s_\varepsilon
              =\Pi\circ p_\varepsilon=\pi_0\circ q_\varepsilon.
\]
We include a commutative diagram as following for convenience of the readers.
\[\xymatrix{
 & Z_{\varepsilon}\ar[ld]_{p_{\varepsilon}}\ar[rd]^{s_{\varepsilon}}\ar@/^2pc/[rrdd]^{q_{\varepsilon}} & & \\
 W_{\varepsilon}\ar[rd]^{\pi_{\varepsilon}}\ar@/_2pc/[rrdd]_{\Pi} & & Z\ar[ld]_u\ar[rd]^v\ar[dd]^{\rho} & \\
 & Y\ar[rd]^{\pi} & & Y_0\ar[ld]^{\pi_0} \\
 & & X & 
}\]
Thus $p_\varepsilon^*(A_\varepsilon+\varepsilon\Pi^*[\omega])$ and $q_\varepsilon^*L_0$ are classes on the same model $Z_\varepsilon$.
For $\tau=2\varepsilon/(\delta+2\varepsilon)$, set
\[
 \widehat L_\varepsilon:=(1-\tau)p_\varepsilon^*(A_\varepsilon+\varepsilon\Pi^*[\omega])
                         +\tau q_\varepsilon^*L_0,\qquad
 \widehat D_\varepsilon:=(1-\tau)p_\varepsilon^*D_\varepsilon
                         +\tau q_\varepsilon^*D_0.
\]
Both pullbacks of divisors are effective and $0<\tau<1$, so
$\widehat D_\varepsilon$ is an effective real divisor. Substituting the two class
identities above gives
\[
 \widehat L_\varepsilon+[\widehat D_\varepsilon]
 = (1-\tau)\rho_\varepsilon^*([\chi]+2\varepsilon[\omega])
       +\tau\rho_\varepsilon^*([\chi]-\delta[\omega]) = \rho_\varepsilon^*[\chi]
    +\bigl(2\varepsilon(1-\tau)-\delta\tau\bigr)
                                      \rho_\varepsilon^*[\omega]
  = \rho_\varepsilon^*[\chi].
\]
To check nefness, by Lemma \ref{lem:weakly-nef-and-nef}, $p_\varepsilon^*(A_\varepsilon+\varepsilon\Pi^*[\omega])$ and $q_\varepsilon^*L_0$ are both $(f_{2,T},\rho_\varepsilon^*\omega)$-nef since the pullback of weakly nef forms are still weakly nef. Then we use the definition of $(f_{2,T},\rho_\varepsilon^*\omega)$-nef and the convexity of $\Upsilon_{g_{2,T}}$ to show that $\widehat L_\varepsilon$ is also $(f_{2,T},\rho_\varepsilon^*\omega)$-nef. Hence
$(\rho_\varepsilon,\widehat L_\varepsilon,\widehat D_\varepsilon)$ is admissible
for $([\chi],f_{2,T})$.

To prove \eqref{eq:moment}, put
\[
 B_\varepsilon:=(1-\tau)
        \bigl(u^*L_\varepsilon+\varepsilon\rho^*[\omega]\bigr)
           +\tau v^*L_0 .
\]
The identity $A_\varepsilon=\pi_\varepsilon^*L_\varepsilon-[E_\varepsilon]$ gives
$\widehat L_\varepsilon=s_\varepsilon^*B_\varepsilon
 -(1-\tau)p_\varepsilon^*[E_\varepsilon]$.
By Proposition \ref{divisor correction}(2),
$[E_\varepsilon](\Pi^*[\omega])^{n-d}=0$.
For $0\leq k\leq d$, pulling this identity back by $p_\varepsilon$ and multiplying
by $(\rho_\varepsilon^*[\omega])^{d-k}$ shows that every term containing
$p_\varepsilon^*[E_\varepsilon]$ vanishes in \eqref{eq:moment}. The projection formula gives
\[
 \int_{Z_\varepsilon}\widehat L_\varepsilon^k(\rho_\varepsilon^*\omega)^{n-k}
 =\int_Z B_\varepsilon^k(\rho^*\omega)^{n-k}
 \longrightarrow
 \int_Y L^k(\pi^*\omega)^{n-k}.
\]
Indeed, $L_\varepsilon\to L$ and $\tau\to0$, so
$B_\varepsilon\to u^*L$ on $Z$, and the last integral follows by the projection
formula for $u$. Taking any sequence $\varepsilon_j\downarrow0$ gives the claimed triples.
\end{proof}

Now we are ready to prove Theorem \ref{thm:lower-degree}.

\begin{proof}[Proof of Theorem \ref{thm:lower-degree}]
By hypothesis, $[\chi]$ is QP-$(f_2,\omega)$ big. Let $\delta$ be the constant in Definition \ref{def:QP-big}, then $[\chi]-\delta[\omega]$ is also QP-$(f_2,\omega)$ big. By Proposition \ref{prop:restricted}, there exists a reference model $L_0$ for $([\chi]-\delta[\omega],f_{2,T_0})$ in Theorem \ref{thm:model-approx}. We also have $s_{\an}\le s_{\bir}$ by Proposition \ref{prop:restricted}.

Now if $L$ is $(f_2,\pi^*\omega)$-nef and $V_2(L)>0$. By Theorem \ref{thm:model-approx}, there exist a sequence of $T_j>0$ and admissible triples $(\pi_j, L_j, D_j)$ for $([\chi], f_{2,T_j})$ such that $\lim_{j\to \infty}\frac{V_1(L_j)}{V_2(L_j)} = \frac{V_1(L)}{V_2(L)}$. Then Proposition \ref{prop:restricted} implies that $s_{\an}\ge s_{\bir}$. The remaining part are proved by Proposition \ref{prop:analytic-approx}. 
\end{proof}

\section{Proofs of the Hessian volume theorems}\label{sec:hessian-volume}

Throughout this section $2\le d<n$. 
Denote by $\mathcal E_{d,\omega,\QP}$ the cone of $\QP$-$(x^d,\omega)$ big classes of
Definition \ref{def:QP-big}: $[\chi]\in \mathcal E_{d,\omega,\QP}$ if it contains a
closed quasi-positive current $\Theta$ such that, for some $\delta>0$,
\begin{equation}\label{eq:volume-margin}
 \Theta_{\ac}-2\delta\omega\in\overline{\Gamma}_d(\omega)\qquad\text{almost everywhere}.
\end{equation}
The singular part of a quasi-positive current is positive semi-definite.
Consequently $\mathcal E_{d,\omega,\QP}\subset\mathcal E_{d,\omega}$. Convexity of
$\Gamma_d$ and perturbation by small smooth forms make $\mathcal E_{d,\omega,\QP}$ an
open convex cone. We first prove the Morse inequality for the Hessian volume and the nonnegative pairing of $d$-positive currents with movable products.
These give the variation formula for the Hessian volume on $\mathcal E_{d,\omega,\QP}$ and implies the duality and the identification of $\mathcal E_{d,\omega,\QP}$ with the $d$-big cone. Orthogonality then follows from homogeneity.

\subsection{A Morse inequality for the Hessian volume}\label{subsec:volume-morse}

For a polynomial $f$, write $\kappa\wedge G_f'(\chi,\omega)=\left.\frac{d}{dt}\right|_{t=0}G_f(\chi+t\kappa,\omega)$. We first recall  Proposition 4.3 of Fu-Li-Zhang-Zhang \cite{FuLiZhangZhangNumerical}, whose proof adapts Tosatti's argument in Section 2.3 of \cite{TosattiMorse}.

\begin{prop}\label{mass concentration}
 Let $(Y,\omega_Y)$ be a compact K\"ahler manifold of dimension $n$, and $f$ be monic right-Noetherian of degree $2\le d \le n$. Suppose that $[\chi]\in H^{1,1}(Y,\RR)$ contains a smooth representative in $\Upsilon_g(\omega_Y)$ and that a K\"ahler class $\kappa$ satisfies \[
\int_YG_f(\chi,\omega_Y)>\int_Y \kappa\wedge G_f'(\chi,\omega_Y).
 \]  
 Then there exists $T>0$ and a closed quasi-positive current $\Theta\in[\chi-\kappa]$ with \[
 \Theta_{\ac}\in \overline{\Upsilon}_{g_T}(\omega_Y) \subset \overline{\Upsilon}_g(\omega_Y) \quad a.e.
 \]
\end{prop}

They also have a version which allows the degeneration of $\chi$, but we still need to prove the following version which allows the degeneration of $\omega$. It is also an extension of Tosatti's transcendental Morse inequality in Theorem 1.1 of \cite{TosattiMorse}.

\begin{thm}\label{morse inequality}
Let $\pi:Y\to X$ be a smooth K\"ahler modification, with $D$ being an effective divisor, and $L=\pi^*[\chi]-D$ being $(x^d, \pi^*\omega)$-nef.  Then for every K\"ahler class $\eta$ on $X$ such that \[
\int_Y L^d[\pi^*\omega]^{n-d}> d\,\pi_*\bigl(L^{d-1}[\pi^*\omega]^{n-d}\bigr)\cdot \eta,
\] we have $[\chi]-\eta\in \mathcal E_{d,\omega,\QP}$.
Moreover
\begin{equation}\label{morse-eq}
    \Vol_{d,\omega}([\chi]-\eta)\ge \int_Y L^d[\pi^*\omega]^{n-d}-d\,\pi_*\bigl(L^{d-1}[\pi^*\omega]^{n-d}\bigr)\cdot \eta.
\end{equation}
\end{thm}

 \begin{proof}
Fix any $c>0$ and then $\tau>0$, so that \[
c\int_X\omega^n<\int_Y L^d[\pi^*\omega]^{n-d}-d\,\pi_*\bigl(L^{d-1}[\pi^*\omega]^{n-d}\bigr)\cdot \eta',\] where $\eta'=\eta+\tau[\omega]$.
We are going to construct a quasi-positive current in $[\chi]-\eta$ with a strict $\Gamma_d$ margin and Hessian density at least $c$. 

By Remark \ref{reduction-blow-up}, we may assume that $\pi:Y\to X$ is a finite composition of blow-ups with smooth centers. By Lemma \ref{nonnegative intersection} and Proposition \ref{divisor correction}, for small $\varepsilon>0$, 
there are a smooth K\"ahler modification $\pi_\varepsilon: Y_\varepsilon\to Y$ with $\Pi=\pi\circ\pi_\varepsilon$ and a class \[
A_\varepsilon=\Pi^*([\chi]+\varepsilon[\omega])-D_\varepsilon, \text{ with } D_\varepsilon\ge 0,
\]
such that $A_\varepsilon+C[\Pi^*\omega]$ is nef for some $C>0$, and all $G_{x^d}^{(j)}(A_\varepsilon,\Pi^*\omega)$ are strongly nef. 
Proposition \ref{divisor correction} also gives \[
L_\varepsilon\to L,\quad 
A_\varepsilon=\pi^*_\varepsilon L_\varepsilon-E_\varepsilon,\quad E_\varepsilon\cdot (\Pi^*\omega)^{n-d}=0.
\]
Therefore, expanding the powers of $A_\varepsilon$ in the following integrals, we get \[
\int_{Y_\varepsilon}A_\varepsilon^d(\Pi^*\omega)^{n-d}=\int_YL_\varepsilon^d(\pi^*\omega)^{n-d}\to \int_Y L^d[\pi^*\omega]^{n-d},
\]
and \[
\int_{Y_\varepsilon}A_\varepsilon^{d-1}(\Pi^*\omega)^{n-d}\Pi^*\eta'=\int_YL_\varepsilon^{d-1}(\pi^*\omega)^{n-d}\pi^*\eta'\to \int_Y L^{d-1}[\pi^*\omega]^{n-d}\pi^*\eta'.
\]

Set $f=x^d-c$, $f_T=(x+T)^{n-d}f$. By Lemma \ref{nonnegative intersection}, $\pi_*\bigl(L^{d-1}[\pi^*\omega]^{n-d}\bigr)\cdot \eta'\ge 0$, so the choice of $c$ and the preceding convergence imply \[
\int_{Y_\varepsilon}G_f(A_\varepsilon,\Pi^*\omega)
=\int_{Y_\varepsilon}A_\varepsilon^d(\Pi^*\omega)^{n-d}-c\int_X\omega^n\to \int_Y L^d[\pi^*\omega]^{n-d}-c\int_X\omega^n>0.
\]
For $1\le j\le d$, the constant term $-c$ disappears when taking derivatives, so $G_f^{(j)}(A_\varepsilon,\Pi^*\omega)=G_{x^d}^{(j)}(A_\varepsilon,\Pi^*\omega)$ are also strongly nef. Together with $A_\varepsilon+C[\Pi^*\omega]$ is nef, we can therefore apply Lemma \ref{raise} with $f_2=f=x^d-c$ to get that $A_\varepsilon+\varepsilon[\Pi^*\omega]$ is relatively $f_T$-nef for all sufficiently large $T$. 

Fix $\varepsilon$, and let $T\to \infty$. By $T^{d-n}f_T(x)\to f(x)$, we have \[
T^{d-n}\int_{Y_\varepsilon}G_{f_T}(A_\varepsilon+\varepsilon\Pi^*\omega,\Pi^*\omega)\to \int_{Y_\varepsilon}(A_\varepsilon+\varepsilon\Pi^*\omega)^d(\Pi^*\omega)^{n-d}-c\int_X\omega^n,
\]
and \[
T^{d-n}\int_{Y_\varepsilon}G'_{f_T}(A_\varepsilon+\varepsilon\Pi^*\omega,\Pi^*\omega)\Pi^*\eta'\to d\int_{Y_\varepsilon}(A_\varepsilon+\varepsilon\Pi^*\omega)^{d-1}(\Pi^*\omega)^{n-d}\Pi^*\eta'.
\]
As $\varepsilon\to 0$, the limit of their difference
\[
\begin{multlined}
 \int_{Y_\varepsilon}(A_\varepsilon+\varepsilon\Pi^*\omega)^d(\Pi^*\omega)^{n-d}-c\int_X\omega^n
   -d\int_{Y_\varepsilon}(A_\varepsilon+\varepsilon\Pi^*\omega)^{d-1}(\Pi^*\omega)^{n-d}\Pi^*\eta'\\
 \xrightarrow{\varepsilon\to0} \int_Y L^d[\pi^*\omega]^{n-d}-c\int_X\omega^n-d\,\pi_*\bigl(L^{d-1}[\pi^*\omega]^{n-d}\bigr)\cdot\eta'>0.
\end{multlined}
\]
Choose $0<\varepsilon<\tau/2$ sufficiently small, then fix a finite $T$ large enough that
\[\int_{Y_\varepsilon}G_{f_T}(A_\varepsilon+\varepsilon\Pi^*\omega,\Pi^*\omega)
 >
 \int_{Y_\varepsilon}G'_{f_T}(A_\varepsilon+\varepsilon\Pi^*\omega,\Pi^*\omega)\Pi^*\eta'.
\]
Since $A_\varepsilon+\varepsilon[\Pi^*\omega]$ is relatively $f_T$-nef, we have smooth closed forms $\theta_j\in \Upsilon_{\Pol_{n,f_T}}(\Pi^*\omega+\varepsilon_j\kappa)$ where $\varepsilon_j\downarrow 0$, $\kappa$ is a fixed K\"ahler form on $Y_\varepsilon$, and $[\theta_j]\to A+\varepsilon[\Pi^* \omega]$. For all sufficiently large $j$,
\[
\int_{Y_\varepsilon}G_{f_T}([\theta_j],\Pi^*\omega+\varepsilon_j\kappa)
>\int_{Y_\varepsilon}
 G'_{f_T}([\theta_j],\Pi^*\omega+\varepsilon_j\kappa)(\Pi^*\eta'+\varepsilon_j[\kappa]).
\]
By Proposition \ref{mass concentration}, there are closed quasi-positive currents $\Theta_j\in [\theta_j]-\Pi^*\eta'-\varepsilon_j[\kappa]$, such that \[
(\Theta_j)_{\rm ac}\in\overline{\Upsilon}_{\Pol_{n,f_T}}(\Pi^*\omega+\varepsilon_j\kappa).
\]
Since $ \overline{\Upsilon}_{\Pol_{n,f_T}}\subset [-C_T,\infty)^n$ for a uniform constant $C_T$, and the singular part of $\Theta_j$ is positive, we get $\Theta_j\ge -C_T(\Pi^*\omega+\varepsilon_j\kappa).$
Hence $\Theta_j+C_T(\Pi^*\omega+\varepsilon_j\kappa)$ have bounded mass against $\kappa^{n-1}$. Pass to a weak limit, \[
\Theta\in A_\varepsilon+\varepsilon[\Pi^*\omega]-\Pi^*\eta'=\Pi^*([\chi]+(2\varepsilon-\tau)[\omega]-[\eta])-D_\varepsilon,\qquad \Theta\ge-C_T\Pi^*\omega.
\]
By \eqref{degree:compact} and Proposition \ref{prop:level-sets} for $(x^d-c,x^d)$, \[
\overline{\Upsilon}_{\Pol_{n,f_T}}\subset\overline{\Upsilon}_{\Pol_n(x^d-c)}=\left\{\lambda\in\Gamma_d:\sigma_d(\lambda)\ge c\binom nd\right\}.
\]
The exceptional image and the image of $D_\varepsilon$ have measure zero, so this condition passes to the pushforward almost everywhere. Consequently the current \[
S=\Pi_*(\Theta+[D_\varepsilon])+(\tau-2\varepsilon)\omega\in[\chi]-\eta
\]
is quasi-positive and satisfies \[
 S_{\ac}-(\tau-2\varepsilon)\omega\in\Gamma_d(\omega),\qquad S_{\ac}^{d}\wedge\omega^{n-d}\ge c\omega^n \quad\text{almost everywhere}\,.
\]   
Thus $[\chi]-\eta\in \mathcal E_{d,\omega,\QP}$ and Corollary \ref{cor:hessian-volume} gives $\Vol_{d,\omega}([\chi]-\eta)\ge c\int_X\omega^n$.
Since this holds for every $c>0$ with $c\int_X\omega^n\le\int_Y L^d[\pi^*\omega]^{n-d}-d\,\pi_*\bigl(L^{d-1}[\pi^*\omega]^{n-d}\bigr)\cdot\eta$, taking the supremum over such $c$ proves \eqref{morse-eq}.
 \end{proof}

\subsection{Testing movable products with a singular potential}\label{subsec:volume-tests}
Recall from Definition \ref{def:d-classes} that $\mathcal E_{d,\omega}$ is the cone of real $(1,1)$-classes containing a closed $d$-positive current $\Theta$, meaning that
\[
\Theta\wedge\xi_1\wedge\cdots\wedge\xi_{d-1}\wedge\omega^{n-d}\ge0
\]
as a measure for every choice of local smooth real $(1,1)$-forms $\xi_i\in\Gamma_d(\omega)$.
\begin{lem}\label{test}
Let $\pi:Y\to X$ be a smooth Kähler modification, and let $\Phi$ be a smooth closed real $(n-1,n-1)$-form on $Y$. Suppose that on the biholomorphic locus of $\pi$,
\begin{equation*}
 \Phi=\xi_1\wedge\cdots\wedge\xi_{d-1}\wedge(\pi^*\omega)^{n-d},
\end{equation*}
where the $\xi_i$ are smooth real $(1,1)$-forms whose eigenvalues relative to $\pi^*\omega$ lie in $\Gamma_d$. For every $[\chi]\in\mathcal E_{d,\omega}$,
\begin{equation*}
 \int_Y\pi^*\chi\wedge\Phi\ge0\,.
\end{equation*}
\end{lem}
\begin{proof} By Remark \ref{reduction-blow-up}, we may assume that $\pi:Y\to X$ is a composition of blow-ups. Choose a closed $d$-positive current $\Theta\in[\chi]$. Write $\Theta=\chi+\ddc u$ with an upper semicontinuous potential $u\in L^1(X)$, normalized by $\sup_X u=0$.
Choose a quasi-psh function $\rho\le0$, smooth off the exceptional divisor $E$, with logarithmic poles along it and $\ddc\rho\ge-C\kappa$ for a Kähler form $\kappa$; take $\rho=0$ if $\pi$ is the identity. For $\varepsilon>0$, put $w=u\circ\pi+\varepsilon\rho$. Since $\pi$ is biholomorphic outside $E$, $w\in L^1_{\loc}(Y\setminus E)$, and\[
 (\ddc w+\pi^*\chi+\varepsilon C\kappa)\wedge\Phi=\pi^*\Theta\wedge\Phi+\varepsilon(\ddc\rho+C\kappa)\wedge\Phi\ge0
\] on $Y\setminus E$.

Since $d\ge2$, the current $\Theta\wedge\omega^{n-2}$ is positive, hence has measure coefficients by \cite[Chapter III, Proposition 1.14]{DemaillyComplexAnalyticGeometry}. The map $\gamma\mapsto\gamma\wedge\omega^{n-2}$ has a smooth pointwise inverse, so $\Theta$ also has measure coefficients. The same holds for $\ddc w$ off $E$.

Fix a coordinate ball $U$, compactly contained in a larger coordinate chart in $Y\setminus E$, and a compact set $K\Subset U$. All convolutions below are coefficientwise in these coordinates. Let $\eta_\delta\ge0$ have integral one and support in $B(0,\delta)$, where $\delta<\operatorname{dist}(K,\partial U)$, and put $w_\delta=w*\eta_\delta$. For a smooth function $a$ on $\overline U$ and a finite signed measure $\mu$ on $U$,
\[
 a(x)(\mu*\eta_\delta)(x)-(a\mu)*\eta_\delta(x)=\int_U\eta_\delta(x-y)\bigl(a(x)-a(y)\bigr)\,d\mu(y),
 \qquad x\in K.
\]
Since $|a(x)-a(y)|\le\delta\|\nabla a\|_{L^\infty(U)}$ on the convolution support, Fubini's theorem gives
\[
 \big\|a(\mu*\eta_\delta)-(a\mu)*\eta_\delta\big\|_{L^1(K)}\le\delta\|\nabla a\|_{L^\infty(U)}\,|\mu|(U).\]
Apply this to the real coefficient measures of $\ddc w$ and the smooth coefficients of $\Phi$. For the smooth top-degree form $(\pi^*\chi+\varepsilon C\kappa)\wedge\Phi$, apply the same estimate with $\mu$ equal to Euclidean volume. Thus the signed top-degree form $r_\delta$ defined by
\[ (\ddc w_\delta+\pi^*\chi+\varepsilon C\kappa)\wedge\Phi=\big[(\ddc w+\pi^*\chi+\varepsilon C\kappa)\wedge\Phi\big]*\eta_\delta+r_\delta,\]
satisfies
\[
 \|r_\delta\|_{L^1(K)}
 \le C_{\varepsilon,U,K}\delta\bigl(1+|\ddc w|(U)\bigr)
 \longrightarrow0,
\]
where $|\ddc w|(U)$ is the sum of the total variations of its coefficient measures and the constant is independent of $\delta$. Since $(\ddc w+\pi^*\chi+\varepsilon C\kappa)\wedge\Phi\ge0$ and $\eta_\delta\ge0$, their convolution is nonnegative. The defining identity for $r_\delta$ therefore gives
\begin{equation}\label{eq:volume-smoothed-lower-bound}
 \ddc w_\delta\wedge\Phi
 \ge-(\pi^*\chi+\varepsilon C\kappa)\wedge\Phi+r_\delta\,.
\end{equation}

Choose smooth convex $\zeta_k$ with $0\le \zeta_k'\le1$, constant for $t\le-k-1$ and equal to $t$ for $t\ge-k+1$. Direct computation gives
\begin{equation*}
 \begin{aligned}
 \ddc \zeta_k(w_\delta)\wedge\Phi
 &=\zeta_k'(w_\delta)\ddc w_\delta\wedge\Phi+\zeta_k''(w_\delta)\sqrt{-1}\partial w_\delta
       \wedge\bar\partial w_\delta\wedge\Phi\\
 &\ge-\zeta_k'(w_\delta)(\pi^*\chi+\varepsilon C\kappa)\wedge\Phi+\zeta_k'(w_\delta)r_\delta\\
 &\ge-\zeta_k'(w_\delta)(\pi^*\chi+\varepsilon C\kappa)\wedge\Phi -|r_\delta|.
 \end{aligned}
\end{equation*}
For fixed $\varepsilon$ and $k$, let $\delta\downarrow0$ on each such $K$. The $1$-Lipschitz property of $\zeta_k$ gives $\zeta_k(w_\delta)\to \zeta_k(w)$ in $L^1(K)$. Dominated convergence theorem applies to the bounded continuous function $\zeta_k'$. Together with $\|r_\delta\|_{L^1(K)}\to0$, this proves
\begin{equation}\label{eq:volume-truncation}
 \ddc \zeta_k(w)\wedge\Phi
 \ge-\zeta_k'(w)(\pi^*\chi+\varepsilon C\kappa)\wedge\Phi\,.
\end{equation}
Since $w\le\varepsilon\rho$, $\zeta_k(w)$ is bounded and constant near the divisor. Thus both sides of \eqref{eq:volume-truncation} vanish there, and the inequality holds on all of $Y$.

Since $d\Phi=0$, \[
 0=\int_Y\ddc \zeta_k(w)\wedge\Phi\ge-\int_Y\zeta_k'(w)(\pi^*\chi+\varepsilon C\kappa)\wedge\Phi.
\]
Since $\zeta_k'(w)\to1$ almost everywhere and $0\le \zeta_k'\le1$, by dominated convergence theorem as $k\to\infty$ 
\[
 \int_Y\pi^*\chi\wedge\Phi
 +\varepsilon C\int_Y\kappa\wedge\Phi\ge0.
\]
Letting $\varepsilon\downarrow0$, we get $\int_Y\pi^*\chi\wedge\Phi\ge0$.

\end{proof}

\begin{prop}\label{prop:mixed}
Let $2\le d<n$ and $m=n-d$. On a smooth Kähler modification $\pi:Y\to X$,
let $L_1,\ldots,L_{d-1}$ be  $(x^d,\pi^*\omega)$-nef.
Their product $\pi_*(L_1\cdots L_{d-1}[\pi^*\omega]^m)$ is a limit in cohomology of
\[
 (\Pi_j)_*[\theta_{1,j}\wedge\cdots\wedge\theta_{d-1,j}\wedge(\Pi_j^*\omega)^m],
\]
where $\Pi_j:Y_j\to X$ are smooth Kähler modifications and each $\theta_{i,j}$
is a smooth closed form strictly in $\Gamma_d(\Pi_j^*\omega)$ on the biholomorphic locus.
\end{prop}

\begin{proof}
By Remark \ref{reduction-blow-up}, we may assume that $\pi:Y\to X$ is a composition of blow-ups along smooth centers. Apply Proposition \ref{divisor correction} to each $L_i$. For fixed $\varepsilon$, choose a common smooth resolution $\pi_\varepsilon:Y_\varepsilon\to Y$ of the resulting modifications, and set $\Pi=\pi\circ\pi_\varepsilon$. Then we get $L_{i,\varepsilon}\to L_i$ as $\varepsilon\downarrow0$, and get $A_{i,\varepsilon}=\pi_\varepsilon^*L_{i,\varepsilon}-[E_{i,\varepsilon}]$.
By Proposition \ref{divisor correction}(2), $[E_{i,\varepsilon}]\cdot[\Pi^*\omega]^m=0$ for each $i$. Expanding the product and applying the projection formula gives
\[
 \Pi_*\bigl(A_{1,\varepsilon}\cdots A_{d-1,\varepsilon}[\Pi^*\omega]^m\bigr)
 =\pi_*\bigl(L_{1,\varepsilon}\cdots L_{d-1,\varepsilon}[\pi^*\omega]^m\bigr)
 \longrightarrow \pi_*\bigl(L_1\cdots L_{d-1}[\pi^*\omega]^m\bigr).
\]

By Lemma \ref{raise} and \ref{lem:weakly-nef-and-nef}, there exists $T$ sufficiently large that every $A_{i,\varepsilon}+\varepsilon[\Pi^*\omega]$ is $(f_T,\Pi^*\omega)$-nef, where $f_T(x)=(x+T)^m x^d$. Choose a Kähler form $\kappa$ on $Y_\varepsilon$, then there exist $\varepsilon_j\downarrow0$ and smooth closed real $(1,1)$-forms $\theta_{i,j}$ such that
\[
 [\theta_{i,j}]\longrightarrow A_{i,\varepsilon}+\varepsilon[\Pi^*\omega],
 \qquad \theta_{i,j}\in\Upsilon_{g_{T}}(\Pi^*\omega+\varepsilon_j\kappa).
\]
On the biholomorphic locus of $\Pi$, there exists $C_T$ such that $\theta_{i,j}+C_T(\Pi^*\omega+\varepsilon_j\kappa)\ge 0$. So the  Courant-Fischer-Weyl min-max principle implies that
\[\lambda\Big((\Pi^*\omega)^{-1}(\theta_{i,j}+C_T(\Pi^*\omega+\varepsilon_j\kappa))\Big)\in \lambda\Big((\Pi^*\omega+\varepsilon_j\kappa)^{-1}(\theta_{i,j}+C_T(\Pi^*\omega+\varepsilon_j\kappa))\Big)+\RR_{>0}^n.\]
By substract $C_T\one$, we see that
\[\lambda\Big((\Pi^*\omega)^{-1}(\theta_{i,j}+C_T\varepsilon_j\kappa)\Big)\in \lambda\Big((\Pi^*\omega+\varepsilon_j\kappa)^{-1}\theta_{i,j}\Big)+\RR_{>0}^n\in \Upsilon_{g_{T}}\subset \Gamma_d.\] Now we take $j\to\infty$ first, and then let $\varepsilon\downarrow0$ to get the required smooth forms $\theta_{i,j}+C_T\varepsilon_j\kappa$.
\end{proof}

\begin{prop}\label{prop:volume-testing}
For every $[\chi]\in\mathcal E_{d,\omega}$ and every
$\Xi\in\mathcal M_{d,\omega}$,
\begin{equation}\label{test-claim}
 [\chi]\cdot\Xi\ge0 .
\end{equation}
\end{prop}
\begin{proof}
Let $\Xi=\pi_*(A_1\cdots A_{d-1}[\pi^*\omega]^{n-d})$ be a generator. By
Proposition \ref{prop:mixed},
there are modifications $\Pi_j:Y_j\to X$ and smooth closed forms
$\Phi_j=\theta_{1,j}\wedge\cdots\wedge\theta_{d-1,j}\wedge(\Pi_j^*\omega)^{n-d}$
such that $(\Pi_j)_*[\Phi_j]\to\Xi$. Each factor $\theta_{i,j}$ is strictly
$d$-positive off the exceptional locus. For $[\chi]\in\mathcal E_{d,\omega}$,
Lemma \ref{test} gives $\int_{Y_j}\Pi_j^*[\chi]\wedge\Phi_j\ge0$.
The projection formula and continuity of the cohomological pairing give
$[\chi]\cdot\Xi\ge0$ for each generator. The inequality extends to the closed convex cone they generate.
\end{proof}

\subsection{First variation, cone duality, and orthogonality}\label{subsec:volume-variation}

In this subsection, we finish the proof of three theorems about the Hessian volume.

\begin{prop}\label{first}
On the open cone $\mathcal E_{d,\omega,\QP}$, the volume $\Vol_{d,\omega}$ is locally $C^{1,1}$.
For every maximizing sequence, the limit $\lim_j (\pi_j)_*\bigl(L_j^{d-1}[\pi_j^*\omega]^{n-d}\bigr)$ exists and is equal to  $\frac{D\Vol_{d,\omega}([\chi])}{d}$.
\end{prop}
\begin{proof}

Fix an inner product and its norm $\| \cdot\|$ on $H^{1,1}(X,\mathbb R)$ and a linear choice of smooth
representatives. For small $\xi\ne0$, $\xi\in H^{1,1}(X,\mathbb R)$, put $\eta=C_0\|\xi\|[\omega]$. Choose large $C_0$ such that $\eta\pm\xi$ are all K\"ahler.

Apply Proposition \ref{morse inequality} to the class $[\chi]+\xi+\eta$ and $L+ \pi^*(\xi+\eta)$. Subtracting $\eta$ gives that
\[
 \Vol_{d,\omega}([\chi]+\xi)\geq \int_Y \bigl(L+\pi^*(\xi+\eta)\bigr)^d[\pi^*\omega]^{n-d}-d\,\pi_*\Bigl(\bigl(L+\pi^*(\xi+\eta)\bigr)^{d-1}[\pi^*\omega]^{n-d}\Bigr)\cdot\eta .
\]
Then we want to estimate the right-hand side term by expansion.
Indeed choose $K$ such that $K[\omega]-[\chi]$ is Kähler there.
Then the class $K[\pi^*\omega]-L=[D]+\pi^*(K[\omega]-[\chi])$ has nonnegative pairing
with $L^\ell [\pi^*\omega]^{n-1-\ell}$ for $0\le\ell<d$, by Lemma \ref{nonnegative intersection} with $f_2=x^d$.
So that 
\begin{equation}\label{eq:L-mass-bound}
0\le\int_Y L^r [\pi^*\omega]^{n-r}\le K\int_Y L^{r-1} [\pi^*\omega]^{n-r+1}\le\ldots\le K^r\int_X\omega^n
\end{equation} for $0\le r\le d$.
By taking the upper bound, we see that
\begin{equation}\label{eq:Volume-upper-bound}
\Vol_{d,\omega}([\chi])\le K^d\int_X\omega^n.
\end{equation}
We also have 
\[
\int_Y \bigl(L+\pi^*(\xi+\eta)\bigr)^d[\pi^*\omega]^{n-d} \geq \int_Y L^d[\pi^*\omega]^{n-d} + d\int_Y L^{d-1}(\pi^*\xi+\pi^*\eta)[\pi^*\omega]^{n-d}
\]
by Lemma \ref{nonnegative intersection}.
By expansion,
\[
 \pi_*\Bigl(\bigl(L+\pi^*(\xi+\eta)\bigr)^{d-1}[\pi^*\omega]^{n-d}\Bigr)
 =\sum_{k=0}^{d-1}\binom{d-1}{k}\pi_*\Big(L^{d-1-k}(\pi^*\xi+\pi^*\eta)^k[\pi^*\omega]^{n-d}\Big).
\]
Since $\xi+\eta,\eta$ is chosen to be K\"ahler, we can bound the representative of $\xi+\eta,\eta$ by multiples of $\|\xi\|\omega$. Then for $k\geq1$, this gives that 
\[
\begin{split}
&\sum_{k=1}^{d-1}\binom{d-1}{k}\pi_*\Big(L^{d-1-k}(\pi^*\xi+\pi^*\eta)^k[\pi^*\omega]^{n-d}\Big)\cdot\eta \\
&\leq \sum_{k=1}^{d-1}\binom{d-1}{k}2^kC_0^{k+1}\|\xi\|^{k+1}\pi_*\Big(L^{d-1-k}[\pi^*\omega]^{k+1+n-d}\Big)\le  C\|\xi\|^2,
\end{split}
\]
where the constant $C$ depends only on $d$, $C_0$, $K$, $\int_X\omega^n$ and an upper bound of $\|\xi\|$ by \eqref{eq:L-mass-bound}.
Combined these expansion equations, we obtain that
\[
\begin{split}
     \Vol_{d,\omega}([\chi]+\xi)
     \ge& \int_Y L^d[\pi^*\omega]^{n-d}
      +d\int_Y L^{d-1}(\pi^*\xi+\pi^*\eta)[\pi^*\omega]^{n-d}\\
      &-d\pi_*(L^{d-1}[\pi^*\omega]^{n-d})\cdot \eta-C\|\xi\|^2\\
     =& \int_Y L^d[\pi^*\omega]^{n-d}+d\,\pi_*\bigl(L^{d-1}[\pi^*\omega]^{n-d}\bigr)\cdot\xi-C\|\xi\|^2 .
\end{split}
\]

Fix $[\chi]\in \mathcal E_{d,\omega,\QP}$ and take any maximizing sequence $\{L_j\}$ and any sequential limit $P$ of $\{(\pi_j)_*\bigl(L_j^{d-1}[\pi_j^*\omega]^{n-d}\bigr)\}$.
Then
\begin{equation}\label{support}
 \Vol_{d,\omega}([\chi]+\xi)\ge \Vol_{d,\omega}([\chi])+dP\cdot\xi-C\|\xi\|^2.
\end{equation}
Note that \[|\pi_*\bigl(L^{d-1}[\pi^*\omega]^{n-d}\bigr)\cdot\xi| \le \pi_*\bigl(L^{d-1}[\pi^*\omega]^{n-d}\bigr)\cdot\eta \le C_0K^{d-1}\|\xi\|\int_X\omega^n.\] By taking the sequential limit to $P$ and using \eqref{support}, we see that $\Vol_{d,\omega}$ is locally Lipschitz on $\mathcal E_{d,\omega,\QP}$.

For the reverse bound, the concavity and homogeneity of $\sigma^{1/d}_d$, combined with \eqref{analytic-volume}, imply the concavity and homogeneity of $\Vol_{d,\omega}^{1/d}$. Define $\varepsilon_{\pm} = \Vol_{d,\omega}^{1/d}([\chi]\pm\xi)-\Vol_{d,\omega}^{1/d}([\chi])$,
then the binary expansion gives
\[
\Vol_{d,\omega}([\chi]\pm\xi)=(\Vol_{d,\omega}^{1/d}([\chi])+\varepsilon_{\pm})^d=\Vol_{d,\omega}([\chi]) + \sum_{k=1}^{d}\binom{d}{k}\Vol_{d,\omega}^{(d-k)/d}([\chi])\varepsilon_{\pm}^k.
\]
Then
\[
\begin{multlined}
\Vol_{d,\omega}([\chi]+\xi)+\Vol_{d,\omega}([\chi]-\xi)-2\Vol_{d,\omega}([\chi]) \\
 = d\Vol_{d,\omega}^{(d-1)/d}([\chi])(\varepsilon_{+}+\varepsilon_{-}) + \sum_{k=2}^{d}\binom{d}{k}\Vol_{d,\omega}^{(d-k)/d}([\chi])(\varepsilon_{+}^k + \varepsilon_{-}^k).
\end{multlined}
\]
The concavity of $\Vol_{d,\omega}^{1/d}$ gives that $\varepsilon_{+}+\varepsilon_{-} \le 0$. For $k\geq2$, the local Lipschitz bound and \eqref{eq:Volume-upper-bound} controls all the remainder by $C'\|\xi\|^2$ for some constant $C'$. 
So we obtain that:
\[
    \Vol_{d,\omega}([\chi]+\xi)+\Vol_{d,\omega}([\chi]-\xi)-2\Vol_{d,\omega}([\chi])  \leq C'\|\xi\|^2
\]
Combined with \eqref{support} for both $\xi$ and $-\xi$ gives
\begin{equation}
\label{C11Bound}
|\Vol_{d,\omega}([\chi]+\xi)-\Vol_{d,\omega}([\chi])-dP\cdot\xi| \le (C+C')\|\xi\|^2,
\end{equation}
which implies that $\Vol_{d,\omega}$ is differentiable and
$dP$ is it derivative. Since $P$ is an arbitrary subsequential limit, we obtain
\[
 (\pi_j)_*\bigl(L_j^{d-1}[\pi_j^*\omega]^{n-d}\bigr)
 \longrightarrow \np{[\chi]^{d-1}}_{d,\omega}
 =\frac{D\Vol_{d,\omega}([\chi])}{d}.
\]
Finally, \eqref{C11Bound} gives the local Hessian upper bound and lower bound of $\Vol_{d,\omega}$ in the viscosity sense, which implies the local $C^{1,1}$ regularity.
\end{proof}

Then we can give the proof of Theorem \ref{thm:dual}.

\begin{proof}[Proof of Theorem \ref{thm:dual}]
By \eqref{test-claim} we have $\mathcal E_{d,\omega}\subseteq
\mathcal M_{d,\omega}^{\vee}$. We show that $\mathcal M_{d,\omega}^{\vee}$ is contained in $\overline{\mathcal E_{d,\omega,\QP}}$. 
First, $\Vol_{d,\omega}$ tends to zero at $\partial \mathcal E_{d,\omega,\QP}$.
Indeed, assume $[\chi_j] \in \mathcal E_{d,\omega,\QP}$ converges to $[\chi]\in\partial \mathcal E_{d,\omega,\QP}$ . If $\limsup_{j\to\infty}\Vol_{d,\omega}([\chi_j]) > 0$, then we apply Proposition \ref{morse inequality} to $\eta=t\omega$ and use the uniform bound on $\pi_*\bigl(L^{d-1}[\pi^*\omega]^{n-d}\bigr)\cdot \omega$ by \eqref{eq:L-mass-bound} to find $t>0$ such that $\chi_j-t\omega\in \mathcal E_{d,\omega,\QP}$ for all $j$. This is a contradiction to the fact that $\mathcal E_{d,\omega,\QP}$ passes PRT.

Given $\xi\in\mathcal M_{d,\omega}^{\vee}$, follow the ray
$[\chi_t]=[\omega]+t\xi$, $t\ge0$. As long as $[\chi_t]\in \mathcal E_{d,\omega,\QP}$, 
Lemma \ref{first} gives \[
 \frac{d}{dt}\Vol_{d,\omega}([\chi_t])=d\,\np{[\chi_t]^{d-1}}_{d,\omega}\cdot\xi\ge0.
\]
Indeed, $\np{[\chi_t]^{d-1}}_{d,\omega}$ is a limit of generators of $\mathcal M_{d,\omega}$.
Since $\Vol_{d,\omega}([\chi_0])=\Vol_{d,\omega}([\omega])>0$, the ray cannot meet $\partial\mathcal E_{d,\omega,\QP}$. Since $\mathcal E_{d,\omega,\QP}$ is a cone, $\frac{[\chi_t]}{t} \in \mathcal E_{d,\omega,\QP}$.
Letting $t\to\infty$ yields $\xi\in\overline{\mathcal E_{d,\omega,\QP}}$ and then $\mathcal{M}^{\vee}_{d,\omega}\subset \overline{\mathcal E_{d,\omega,\QP}}.$

Finally suppose $[\chi_j]\in \mathcal E_{d,\omega,\QP}$ tends to $[\chi]$. For each $j$, take
a closed quasi-positive current $\Theta_j$ as in \eqref{eq:volume-margin}. Its singular part is positive, and its absolutely continuous part $\Theta_{j, \ac}$ lies in $\Gamma_d\subseteq\Gamma_2$. For any Hermitian matrix $A=(a_{ij})$ with eigenvalues $\lambda=(\lambda_i)\in\Gamma_2$, 
\[|a_{ij}|^2\le \sum_{i,j}|a_{ij}|^2=\sum_i\lambda_i^2=(\sum_i\lambda_i)^2-2\sigma_2(\lambda)\le (\tr A)^2,\]
so the coefficient mass of $\Theta_j$ is bounded by a constant times
$\int_X \Theta_j\wedge\omega^{n-1}=[\chi_j]\cdot[\omega]^{n-1}$.
Taking weak limit of $\Theta_{j}$ gives a representative $\Theta$ of $[\chi]$.
Since the defining linear inequalities of $\Gamma_d$ are preserved under the weak limit, $\Theta$ is $d$-positive. Thus $\overline{\mathcal E_{d,\omega,\QP}} \subset \mathcal E_{d,\omega}$ and then
\begin{equation}
\label{DualEquation}
    \mathcal E_{d,\omega}=\overline{\mathcal E_{d,\omega,\QP}}=\mathcal M_{d,\omega}^{\vee}.
\end{equation}
 
The bipolar theorem gives 
$ \mathcal E_{d,\omega}^{\vee}=\mathcal M_{d,\omega}^{\vee\vee} = \overline{\operatorname{conv}}(\mathcal M_{d,\omega})$.
$ M_{d,\omega}$ is a closed convex cone, so $\overline{\operatorname{conv}}( \mathcal M_{d,\omega}) = \mathcal M_{d,\omega}$.
Then we obtain the reverse duality $\mathcal E_{d,\omega}^{\vee}=\mathcal M_{d,\omega}$.
\end{proof}

Since a class is $d$-big if and only if it is $\QP$-$(x^d,\omega)$ big in Definition \ref{def:QP-big}, such that we can define the function $\Vol_{d,\omega}$ on $d$-big classes. Then we prove the analogy of other two parts of Corollary 1.2 of \cite{TosattiMorse}.

\begin{thm}\label{thm:gradient}
The volume $\Vol_{d,\omega}$ is locally $C^{1,1}$ on the $d$-big cone. For every $d$-big $[\chi]$ and every admissible sequence of
$L_j=\pi_j^*[\chi]-[D_j]$ on modifications $\pi_j:Y_j\to X$ satisfying
\[
 \int_{Y_j} L_j^d[\pi_j^*\omega]^{n-d}\longrightarrow\Vol_{d,\omega}([\chi]),
\]
the classes $(\pi_j)_*\bigl(L_j^{d-1}[\pi_j^*\omega]^{n-d}\bigr)$ converge in $H^{n-1,n-1}(X,\RR)$ to a limit $\np{[\chi]^{d-1}}_{d,\omega}$ independent of the sequence.
Then for any $[\xi]\in H^{1,1}(X,\mathbb R)$,
\[
 \left.\frac{d}{dt}\right|_{t=0}\Vol_{d,\omega}([\chi]+t[\xi])=d\,\np{[\chi]^{d-1}}_{d,\omega}\cdot[\xi] .
\]
\end{thm}
\begin{proof}
By \eqref{DualEquation}, $\mathcal E_{d,\omega}=\overline{\mathcal E_{d,\omega,\QP}}$. 
Taking interiors gives the space of all $d$-big classes
$\operatorname{int}\mathcal E_{d,\omega}$ equals to $\mathcal E_{d,\omega,\QP}$, since a nonempty open
convex cone in a finite-dimensional space is the interior of its closure. Lemma \ref{first} therefore gives local $C^{1,1}$ regularity on the $d$-big cone and the first variation formula in every direction $[\xi]\in H^{1,1}(X,\mathbb R)$.
\end{proof}

\begin{thm}\label{thm:orthogonality}
For every $d$-big $[\chi]$, one has
\[
 [\chi]\cdot \np{[\chi]^{d-1}}_{d,\omega}=\Vol_{d,\omega}([\chi]),\qquad
 \lim_{j\to\infty}\int_{D_j} L_j^{d-1}[\pi_j^*\omega]^{n-d}=0 .
\]
\end{thm}
\begin{proof}
For an interior class $[\chi]$, Lemma \ref{first} identifies $\np{[\chi]^{d-1}}_{d,\omega}$ for
every maximizing sequence. Scaling both the class and the subtracted effective
divisor shows that
\[
 \Vol_{d,\omega}(s[\chi])=s^d \Vol_{d,\omega}([\chi])\qquad(s>0).
\]
Differentiating at $s=1$
gives $[\chi]\cdot \np{[\chi]^{d-1}}_{d,\omega}=\Vol_{d,\omega}([\chi])$. The projection formula gives
\[
 [D_j]\cdot L_j^{d-1}[\pi_j^*\omega]^{n-d}=[\chi]\cdot (\pi_j)_*\bigl(L_j^{d-1}[\pi_j^*\omega]^{n-d}\bigr)-\int_{Y_j} L_j^d[\pi_j^*\omega]^{n-d}\longrightarrow0 .
\]
\end{proof}

\section{Hessian volume and the mass of the envelope}\label{sec:volume-equivalence}

In this section, we prove that the $d$-volume $\Vol_{d,\omega}([\chi])$ defined in our Corollary \ref{cor:hessian-volume} is the same as the mass $M_\chi$ of the envelope considered by Pang-Sun-Wang-Zhou
in \cite[(1.2)]{PangSunWangZhouOptimalIntegrability}. We assume $2\le d<n$ and take $m=d$ in their notation.

Let $[\chi]\in\mathcal E_{d,\omega}$. We denote by $\mathrm{SH}_d(X,\chi,\omega)$
the space of $(\chi,\omega,d)$-subharmonic functions. The positivity condition
in \cite[Section 2.1]{PangSunWangZhouOptimalIntegrability} is precisely
the $d$-positivity of $\chi_u=\chi+\ddc u$ in Definition \ref{def:d-classes}.
Thus, by the $\partial\bar\partial$-lemma, this space is nonempty.
Here we always take the upper semicontinuous representative
$u(x)=\lim_{r\downarrow0}\operatorname*{ess\,sup}_{B(x,r)}u$.
For $u\in\mathrm{SH}_d(X,\chi,\omega)$, let
\[
 H_{\chi,d}(u)=\np{\chi_u^d}\wedge\omega^{n-d}
\]
be its non-$d$-polar Hessian measure as in \cite[Section 2.2]{PangSunWangZhouOptimalIntegrability}.
Set
\[
 V_{\chi,d}=\Bigl(\sup\{u\in\mathrm{SH}_d(X,\chi,\omega):u\le0\}\Bigr)^*,
 \qquad M_\chi=\int_X H_{\chi,d}(V_{\chi,d}),
\]
where the star denotes upper semicontinuous regularization.
Since every normalized potential $u$ with $\sup_X u=0$ satisfies $u\le V_{\chi,d}$,
the monotonicity of the total mass \cite[Lemma 2.5]{PangSunWangZhouOptimalIntegrability}
gives
\begin{equation}\label{eq:maximal-hessian-mass}
 M_\chi=\sup_{u\in\mathrm{SH}_d(X,\chi,\omega)}\int_X H_{\chi,d}(u).
\end{equation}

\begin{thm}\label{thm:volume-equivalence}
Extend $\Vol_{d,\omega}$ by zero to the boundary of $\mathcal E_{d,\omega}$.
Then for every $[\chi]\in\mathcal E_{d,\omega}$,
\[
 \Vol_{d,\omega}([\chi])=M_\chi.
\]
In particular, the following four conditions are equivalent.
\begin{enumerate}
 \item $M_\chi>0$.
 \item $\mathrm{SH}_d(X,\chi-\delta\omega,\omega)\ne\varnothing$ for some $\delta>0$.
 \item $[\chi]\in\operatorname{int}\mathcal E_{d,\omega}$.
 \item $[\chi]$ is $\QP$-$(x^d,\omega)$-big.
\end{enumerate}
\end{thm}

The equivalence of the first three conditions was announced 
in \cite[Remark 1.6]{PangSunWangZhouOptimalIntegrability} as statements to be proved by them in a subsequent work, and we provide an independent proof here. The key to the volume identity is to use the same sequence of logarithmic
potentials for both inequalities. Their Hessian masses approach the birational
volume, while Theorem \ref{thm:orthogonality} controls the contribution of
the divisors when we test against a solution of the Hessian equation.

\begin{proof}
Suppose first that $[\chi]$ is $d$-big. By \eqref{DualEquation} and the proof
of Theorem \ref{thm:gradient}, it is $\QP$-$(x^d,\omega)$-big. For the pair
$f_1=x^d-1$, $f_2=x^d$, we have
$F_\omega(\eta)=1-\omega^n/(\eta^d\wedge\omega^{n-d})$ on $\Gamma_d(\omega)$.
Thus, by \eqref{analytic-volume},
\[
 v:=\frac{\Vol_{d,\omega}([\chi])}{\int_X\omega^n}>0,\qquad
 s_{\an}=1-\frac1v .
\]
Choose $0<v_j<v$ with $v_j\uparrow v$, and put $s_j=1-1/v_j$.
We use the construction at the end of the proof of Proposition \ref{prop:restricted}.
By Theorem \ref{thm:lower-degree}, we can choose $T_j$ so large that $s_j<s_{T_j}$.
Applying Theorem \ref{thm:reg} to the lifted pair as in the proof of
Proposition \ref{prop:upper} and undoing the shift, we obtain quasi-positive
currents $\chi_{\varphi_j}$ with logarithmic singularities, modifications
$\pi_j:Y_j\to X$ and effective real divisors $D_j$ such that
\[
 \theta_j=\pi_j^*\chi_{\varphi_j}-[D_j]
 \quad\text{is smooth},\qquad
 L_j=[\theta_j]=\pi_j^*[\chi]-[D_j].
\]
The class $L_j$ is $(f_{2,T_j},\pi_j^*\omega)$-nef, hence
$(x^d,\pi_j^*\omega)$-nef by \eqref{NestingResult}.
Outside a proper analytic subset $Z_j\subset X$ containing the exceptional
image of $\pi_j$ and $\pi_j(\Supp D_j)$, the form $\chi_{\varphi_j}$
is smooth. By \eqref{NestingResult} and \eqref{degree:level}, on $U_j=X\setminus Z_j$
we have
\begin{equation}\label{eq:volume-log-approx}
 \chi_{\varphi_j}\in\Gamma_d(\omega),\qquad
 h_j:=\frac{\chi_{\varphi_j}^d\wedge\omega^{n-d}}{\omega^n}\ge v_j .
\end{equation}
Since the singular part of $\chi_{\varphi_j}$ is positive, we have
$\varphi_j\in\mathrm{SH}_d(X,\chi,\omega)$. Normalize $\sup_X\varphi_j=0$.

As explained in the paragraph after (2.4) of \cite{PangSunWangZhouOptimalIntegrability}, the measure $H_{\chi,d}(\varphi_j)$ gives no mass to the pluripolar, hence $d$-polar set $Z_j$,
and the smooth form $\theta_j^d\wedge(\pi_j^*\omega)^{n-d}$ gives no mass to
$\pi_j^{-1}(Z_j)$. Thus, by Lemma 2.2(plurifine locality property) of \cite{PangSunWangZhouOptimalIntegrability} and \eqref{eq:maximal-hessian-mass},
\[
 v_j\int_X\omega^n
 \le\int_{Y_j}L_j^d[\pi_j^*\omega]^{n-d}=\int_{Y_j}\theta_j^d\wedge(\pi_j^*\omega)^{n-d}
 =\int_X H_{\chi,d}(\varphi_j)\le M_\chi .
\]
The intersection numbers are bounded above by $\Vol_{d,\omega}([\chi])$.
Since $v_j\uparrow v$, the $L_j$ form a maximizing sequence and
$0<\Vol_{d,\omega}([\chi])\le M_\chi$.

For the reverse inequality, we apply \cite[Theorem 1.5]{PangSunWangZhouOptimalIntegrability}
with $g=(\int_X\omega^n)^{-1}$ to obtain $u\in\mathrm{SH}_d(X,\chi,\omega)$ such that
\[
 H_{\chi,d}(u)=\frac{M_\chi}{\int_X\omega^n}\,\omega^n,\qquad
 V_{\chi,d}-C\le u\le V_{\chi,d}.
\]
Since $V_{\chi,d}\ge\varphi_j$, the potential $u$ is locally bounded on $U_j$.
Extending $h_j$ by zero on $Z_j$, we apply the mixed Hessian inequality
\cite[Lemma 2.3, (2.6)]{PangSunWangZhouOptimalIntegrability} to get
\[
 H_{\chi,d}\bigl((1-t)\varphi_j+tu\bigr)
 \ge\left((1-t)h_j^{1/d}
 +t\left(\frac{M_\chi}{\int_X\omega^n}\right)^{1/d}\right)^d\omega^n,
 \qquad 0<t<1.
\]
On $U_j$, subtract $(1-t)^dh_j\omega^n$ from both sides, divide by $d\,t$
and let $t\downarrow0$. By multilinearity of mixed Hessian measures for locally
bounded potentials and \eqref{eq:volume-log-approx}, we obtain
\begin{equation}\label{eq:volume-mixed-lower}
 \chi_u\wedge\chi_{\varphi_j}^{d-1}\wedge\omega^{n-d}
 \ge\left(\frac{M_\chi}{\int_X\omega^n}\right)^{1/d}
 h_j^{(d-1)/d}\omega^n
 \ge c_j\omega^n, \quad \text{ on }U_j,
\end{equation}
where $c_j=\bigl(M_\chi/\int_X\omega^n\bigr)^{1/d}v_j^{(d-1)/d}$.

By G{\aa}rding's inequality on $\pi_j^{-1}(U_j)$ and continuity,
$\theta_j^{d-1}\wedge(\pi_j^*\omega)^{n-d}$ is a smooth closed positive
$(n-1,n-1)$-form on $Y_j$. We claim that
\begin{equation}\label{eq:volume-mixed-integral}
 \int_{Y_j}\pi_j^*\chi\wedge\theta_j^{d-1}\wedge(\pi_j^*\omega)^{n-d}\ge c_j\int_X\omega^n .
\end{equation}
The proof of \eqref{eq:volume-mixed-integral} is the same as
that of Lemma \ref{test}, except that we retain the lower bound
$c_j(\pi_j^*\omega)^n$ from \eqref{eq:volume-mixed-lower}
and choose $\rho$ with logarithmic poles along $\pi_j^{-1}(Z_j)$.
We omit the details.

Since the $L_j$ form a maximizing sequence, Theorem \ref{thm:orthogonality} give
\[
\int_{Y_j}\pi_j^*\chi\wedge\theta_j^{d-1}\wedge(\pi_j^*\omega)^{n-d}=\int_{Y_j}L_j^d[\pi_j^*\omega]^{n-d}
   +\int_{D_j}\theta_j^{d-1}\wedge(\pi_j^*\omega)^{n-d}\longrightarrow\Vol_{d,\omega}([\chi]).
\]
Combined with \eqref{eq:volume-mixed-integral} proves $\lim_{j\to\infty}c_j\le v$. Substituting the definition of $c_j$ and
using $v_j\uparrow v>0$, we obtain
$M_\chi\le v\int_X\omega^n=\Vol_{d,\omega}([\chi])$.

Finally, let $[\chi]\in\partial\mathcal E_{d,\omega}$. For every $\delta>0$,
$[\chi+\delta\omega]$ is $d$-big and
$V_{\chi,d}\in\mathrm{SH}_d(X,\chi+\delta\omega,\omega)$.
In the expansion of $H_{\chi+\delta\omega,d}(V_{\chi,d})$ in the proof
of \cite[Lemma 2.5]{PangSunWangZhouOptimalIntegrability}, all terms containing
$\delta\omega$ are nonnegative. Thus \eqref{eq:maximal-hessian-mass} gives
\[
 0\le M_\chi\le\int_X H_{\chi+\delta\omega,d}(V_{\chi,d})
 \le M_{\chi+\delta\omega}
 =\Vol_{d,\omega}([\chi]+\delta[\omega]).
\]
The right-hand side tends to zero as $\delta\downarrow0$ by the proof
of Theorem \ref{thm:dual}. Hence $M_\chi=0$ on the boundary.
Consequently $M_\chi>0$ holds precisely on the $d$-big cone.
By Definition \ref{def:d-classes}, condition (2) is exactly $d$-bigness.
The proof of Theorem \ref{thm:gradient} identifies this cone with both
$\operatorname{int}\mathcal E_{d,\omega}$ and $\mathcal E_{d,\omega,\QP}$,
which proves the remaining equivalences.
\end{proof}

\appendix
\appendixheading{The complex Hessian bound for the envelope}{Y. Xu}{app:yulun-xu}
Throughout this appendix, let $(X,\omega)$ be a compact connected K\"ahler manifold of complex dimension $n$, and let $d=\deg f_2$ satisfy $1\le d\le n$. Assume that $[\chi]$ contains a smooth closed representative in $\Upsilon_{g_2}(\omega)$ everywhere. Choose such a representative as $\chi$. For $w\in C^2(X,\RR)$ write $\chi_w=\chi+\ddc w$. For a real $(1,1)$-form $\eta$, we have
\[
 G_2(\eta,\omega)=g_2(\lambda(\omega^{-1}\eta))\,\omega^n.
\]
Given a smooth real function $h$ and $\beta>1$,
consider the penalized equation
\begin{equation}\label{eq:penalized}
G_2(\chi_{u_{\beta}},\omega)= e^{\beta(u_{\beta}-h)}\omega^n, \quad \chi_{u_\beta}\in\Upsilon_{g_2}(\omega).
\end{equation}
We first give a priori estimate independent of $\beta$. Set $v_2=\frac{\int_X G_2(\chi,\omega)}{\int_X\omega^n}$. Since $\chi\in\Upsilon_{g_2}(\omega)$, the form $G_2(\chi,\omega)$ is positive everywhere, so $v_2>0$.
\begin{lem}\label{lem:fixed-reference}
 There is a fixed smooth real potential \(\psi\), normalized by
\(\sup_X\psi=0\), such that \(\chi_{\psi}\in\Upsilon_{g_2}(\omega)\) and \(G_2(\chi_{\psi},\omega)=v_2\omega^n\).
\end{lem}

\begin{proof}
For \(d\ge2\), consider the polynomial \(f_2-v_2\). Since \(f_2'>0\) on
\((r_0,\infty)\), its largest root is strictly larger than \(r_0\ge r_1\), where \(r_k=r(f_2^{(k)})\) for \(k=0,1\).
All positive-order derivatives agree with those of \(f_2\). Thus \(f_2-v_2\)
is strictly right-Noetherian, in the sense that the first inequality
in its root sequence is strict. Its polarization \(g_2-v_2\) has the same
first derived component as \(g_2\). The zero potential is therefore a
subsolution for the fixed K\"ahler equation of Fang-Ma \cite{FangMaSpectral} and Liu-Xu
\cite[Theorem 1.2]{LiuXuSolvabilityHessian}. Its cohomological compatibility is
\(\int_X(G_2(\chi,\omega)-v_2\omega^n)=0\). That theorem gives a smooth normalized
\(\psi\) with \(\chi_{\psi}\in\Upsilon^1_{g_2}(\omega)\) and
\(G_2(\chi_{\psi},\omega)=v_2\omega^n>0\). The branch characterization above gives
\(\chi_{\psi}\in\Upsilon_{g_2}(\omega)\).
For \(d=1\) we have \(c_1^{(2)}=1/n\), so it suffices to solve the Poisson
equation
\[
 \tr_\omega(\ddc\psi)=n\left(v_2-\frac{G_2(\chi,\omega)}{\omega^n}\right),
\]
whose right-hand side has zero mean.
\end{proof}

Fix a solution \(u_\beta\), set \(v=u_\beta-\psi\), and write \(\lambda=\lambda(\omega^{-1}\chi_{u_\beta})\).
Taking the logarithm of the density in \eqref{eq:penalized} gives
\begin{equation}\label{eq:log-penalty}
 \log g_2(\lambda)=\beta\bigl(v-(h-\psi)\bigr).
\end{equation}

\begin{lem}\label{lem:comparison}
The potentials \(v\) are uniformly bounded for \(\beta\ge1\). The
densities satisfy
\begin{equation}\label{eq:density-cap}
     0<G_2(\chi_{u_\beta},\omega)\le M\omega^n,\qquad M=\max\left\{1,\max_X\left|\frac{G_2(\chi_h,\omega)}{\omega^n}\right|\right\}.
\end{equation}
\end{lem}

\begin{proof}
At a minimum of \(v\), \(\chi_{u_\beta}\ge\chi_{\psi}\), and at a maximum the opposite
ordering holds. Monotonicity on \(\Upsilon_{g_2}\) and \eqref{eq:log-penalty} give
\[
 \min_X(h-\psi)\le v-\frac{\log v_2}{\beta}\le\max_X(h-\psi).
\]
At a point maximizing \(u_\beta-h\), we have \(\chi_{u_\beta}\le\chi_h\).
Since \(\chi_{u_\beta}\in\Upsilon_{g_2}(\omega)\), the PRT implies that \(\chi_h\in\Upsilon_{g_2}(\omega)\) at this point. The density function $g_2=\frac{G_2}{\omega^n}$ attains its
maximum there, and \(G_2(\chi_{u_\beta},\omega)\le G_2(\chi_h,\omega)\),
proving \eqref{eq:density-cap}.
\end{proof}

\begin{lem}
\label{lem:xu-potential}
Let \(u_\beta\) be a smooth solution of \eqref{eq:penalized} with \(\beta\ge1\).
In an \(\omega\)-unitary frame diagonalizing \(\chi_{u_\beta}\), order
its eigenvalues as \(\lambda_1\ge\cdots\ge\lambda_n\). Write
\[
 (\log g_2)_i=\frac{\partial\log g_2}{\partial\lambda_i}(\lambda),\qquad
 Lz=\sum_i(\log g_2)_i\,z_{i\bar i}.
\]
There exist \(\varepsilon_2,\gamma_0,\Lambda>0\), depending only on
\(X,\omega,\chi,f_2\) and the upper density bound \(M\) in
\eqref{eq:density-cap}, such that
\begin{equation}\label{eq:xu-case-two}
 \lambda_1\ge\Lambda,\quad \lambda_n\ge-\gamma_0\lambda_1
 \quad\Longrightarrow\quad
 -Lu_\beta\ge 1+\varepsilon_2\sum_i(\log g_2)_i .
\end{equation}
\end{lem}

\begin{proof}
Choose \(\delta>0\) so that \(\chi-\delta\omega\in\Upsilon^1_{g_2}(\omega)\)
throughout \(X\), where \(\Upsilon^1_{g_2}\) denotes the set satisfying the C-subsolution condition.
Let \(\theta^1\) be the first element of the dual unitary coframe and put
\(\eta_1=\sqrt{-1}\,\theta^1\wedge\overline{\theta^1}\).
Since \(\eta_1\wedge\eta_1=0\), the function
\[
 r\longmapsto\frac{G_2(\chi-\delta\omega+r\eta_1,\omega)}{\omega^n}
\]
is affine. In a unitary frame diagonalizing \(\chi-\delta\omega\), its slope
is a convex combination of the derivatives \(\partial_{\lambda_i}g_2\)
at \(\lambda_\omega(\chi-\delta\omega)\). These derivatives are positive on \(\Upsilon^1_{g_2}\). Compactness gives a positive lower bound for
the slope, uniform in the point and the choice of \(\theta^1\).
We may therefore fix \(R>0\) such that
\(G_2(\chi-\delta\omega+R\eta_1,\omega)\ge eM\omega^n\). By concavity of \(\log g_2\),
linearization at \(\chi_{u_\beta}\) gives
\begin{equation}\label{eq:unshifted-comparison}
 1\le \log\frac{G_2(\chi-\delta\omega+R\eta_1,\omega)}
                     {G_2(\chi_{u_\beta},\omega)}\le -Lu_\beta-\delta\sum_i(\log g_2)_i+R(\log g_2)_1.
\end{equation}

Choose \(t>0\) such that \(t\omega\in\Upsilon_{g_2}(\omega)\) and
\(g_2(t\one)\ge M\). Applying the same concavity inequality to \(t\omega\) gives
\[
 0\le \log g_2(t\one)-\log g_2(\lambda)
 \le t\sum_i(\log g_2)_i-\sum_i(\log g_2)_i\lambda_i.
\]
If \(\lambda_1>0\) and \(\lambda_n\ge-\gamma_0\lambda_1\), ellipticity
and the ordering of the eigenvalues imply
\[
 \lambda_1(\log g_2)_1-\gamma_0\lambda_1\sum_i(\log g_2)_i
 \le \sum_i(\log g_2)_i\lambda_i\le t\sum_i(\log g_2)_i .
\]
Thus \((\log g_2)_1\le(\gamma_0+t/\lambda_1)\sum_i(\log g_2)_i\). Take
\[
 \gamma_0=\min\left\{\frac14,\frac{\delta}{4R}\right\},
 \qquad
 \Lambda=\max\left\{1,\frac{4Rt}{\delta}\right\}.
\]
For \(\lambda_1\ge\Lambda\) we obtain \(R(\log g_2)_1\le(\delta/2)\sum_i(\log g_2)_i\).
Substituting into \eqref{eq:unshifted-comparison} proves
\eqref{eq:xu-case-two} with \(\varepsilon_2=\delta/2\).
\end{proof}

\begin{prop}
\label{prop:auxiliary-estimates1}
There is a constant $C$ depending on the upper bound of $\|h\|_{\infty}$ such that for all sufficiently large \(\beta\),
\begin{equation}
 \|\partial\bar\partial u_{\beta}\|_\infty
 \leq
 C\bigl(1+\|\nabla u_{\beta}\|_\infty^2+\|\nabla h\|_\infty^2+\|\nabla^2h\|_\infty\bigr).
 \label{eq:aux-estimates}
\end{equation}
\end{prop}
\begin{proof}
This kind of Hou-Ma-Wu type estimate essentially follows the proof of \cite[Proposition 5.2]{XuRegularizationHolder} (see also \cite{SzekelyhidiFullyNonlinear}). The only difference is that in \cite[Proposition 5.2]{XuRegularizationHolder} we don't assume that $\Upsilon^1_{g_2}$ is a cone and we don't assume that $g_2$ is homogeneous of degree one. Both of these assumptions are used in Case 2 of \cite[Proposition 5.2]{XuRegularizationHolder} to get the estimate of $(\log g_2)_k(u_{\beta})_{k \bar k}$. In our case, we can use Lemma \ref{lem:xu-potential} to get the desired estimate.
\end{proof}

\begin{prop}\label{prop:mixed-bound}
There is a constant \(C>0\) depending on $\|h\|_{C^2}$ such that every smooth solution of \eqref{eq:penalized}
with \(\beta\ge1\) satisfies
\begin{equation}\label{eq:uniform-mixed}
 \|\nabla u_{\beta}\|_{L^{\infty}(X)}\le C,
\end{equation}
and
\begin{equation}\label{eq:c2}
 \|\ddc u_{\beta}\|_{L^{\infty}(X)}\le C.
\end{equation}
\end{prop}

\begin{proof}
If \eqref{eq:uniform-mixed} fails, there is a sequence of solutions $u_{\beta_j}$ satisfying
\begin{equation*}
G_2(\chi_{u_{\beta_j}},\omega)=e^{\beta_j(u_{\beta_j}-h_j)}\omega^n
\end{equation*}
where there exists a uniform constant $C_1$ such that
\begin{equation*}
\|h_j\|_{C^2}\le C_1,
\end{equation*}
for any $j$ and 
\begin{equation}\label{eq:blowup-scale}
K_j = \|\partial_X u_{\beta_j}\|_{C^0(X)} \rightarrow \infty,\qquad |\partial_X u_{\beta_j}(x_j)| = K_j. 
\end{equation}
Choose holomorphic charts $\Psi_j:B_{2r}\to X$ with
$\Psi_j(0)=x_j$ and $(\Psi_j^*\omega)(0)=\omega_0(0)$, whose coefficients
and inverses have uniform bounds. Here $\omega_0$ denotes the Euclidean K\"ahler form on $\C^n$. On $B_{rK_j}\subset\C^n$, put

\[
\begin{gathered}
\Phi_j(z)=\Psi_j(z/K_j),\qquad
v_j(z)=u_{\beta_j} (\Phi_j(z)),\\
\omega_j=K_j^2\Phi_j^*\omega,\qquad \chi_j=\Phi_j^*\chi.
\end{gathered}
\]
Then $\omega_j\to\omega_0$ and $\chi_j\to0$ locally uniformly. Recall that we have a uniform $C^0$ estimate for $u_{\beta_j}$ using Lemma \ref{lem:comparison}. This implies that $v_j$ has uniform $C^0$ bound. Combining this with \eqref{eq:blowup-scale} and Proposition \ref{prop:auxiliary-estimates1}, we get
\begin{equation}\label{eq:rescaled-bounds}
\|v_j\|_{L^{\infty}(B_{rK_j})}+\|\partial v_j\|_{L^{\infty}(B_{rK_j})}+\|\partial \bar\partial v_j\|_{L^{\infty}(B_{rK_j})}\le C_1,
\qquad |\partial v_j|(0)=1.
\end{equation}
for a constant $C_1$ independent of $j,r$. In particular, $\|v_j\|_{C^{1,\alpha}(B_{rK_j})}\le C_2$ for a uniform constant $C_2$ independent of $r$ and $j$. 

Define the rescaled density by
\begin{equation*}
 G_j(z)=K_j^{-2d}\left(\frac{G_2(\chi_{u_{\beta_j}},\omega)}{\omega^n}\right)(\Phi_j(z)).
\end{equation*}
By Lemma \ref{lem:comparison}, the density in parentheses is uniformly bounded. Hence
\begin{equation}\label{eq:rescaled-density}
G_j(z) = O(K_j^{-2d}).
\end{equation}
In the coordinate $(z)$, we have that 
\begin{equation*}
\chi_j = O(K_j^{-2}),\qquad \omega_j \to \omega_0,
\end{equation*}
with respect to the Euclidean coordinates.

Using \eqref{eq:rescaled-bounds}, we have that:
\begin{equation}\label{eq:rescaled-expansion}
G_j(z)= c_d^{(2)} \sigma_d(\lambda_{\omega_0}(\ddc v_j)) + O(K_j^{-2}).
\end{equation}

Combining \eqref{eq:rescaled-density} and \eqref{eq:rescaled-expansion}, we can get that:
\begin{equation*}
\sigma_d(\lambda_{\omega_0}(\ddc v_j)) = O(K_j^{-2}).
\end{equation*}

According to \cite[Lemma 2.14]{GhoshJinWangXuGeodesics}, we have that
\begin{equation*}
\sigma_i(\lambda_{\omega_0}(\ddc v_j)) \ge o(1)
\end{equation*}
for any $i \le d-1$. Let $j$ go to $\infty$, we can use the property that the non-pluripolar product is continuous under uniform convergence to get that 
\begin{equation*}
\lambda_{\omega_0}(\ddc v) \in \overline{\Gamma}_d, \qquad \sigma_d(\lambda_{\omega_0}(\ddc v)) =0
\end{equation*}
Here $v$ is a limit of a subsequence of $v_j$ in $C^{1,\alpha}$ sense.

 Combining \cite[Theorem 3.6]{BlockiWeakSolution} and \cite[Theorem 3.2]{DinewKolodziejLiouville}, we can get that $v$ 
 is a constant function. We can also
using the terminology in  \cite[Section 6]{SzekelyhidiFullyNonlinear} to say that $v$ is a $\Gamma_d$-solution on $\C^n$. Using \cite[Theorem 20]{SzekelyhidiFullyNonlinear}, $v$ is a constant function. However, using \eqref{eq:rescaled-bounds}, we have that $|\partial v|(0)=1$. This is a contradiction. This concludes the proof of \eqref{eq:uniform-mixed}. \eqref{eq:c2} follows from  \eqref{eq:uniform-mixed} and  Proposition \ref{prop:auxiliary-estimates1}.
\end{proof}

Now we get a priori estimate which depends on $\beta$. Then we use this to prove the existence of $u_\beta$:
\begin{prop}
For any $h \in C^{\infty}$, there exists a smooth solution $u_\beta$ solving (\ref{eq:penalized}).
\end{prop}
\begin{proof}
We consider the following continuity path:
\begin{equation}\label{e continuity}
    G_2(\chi_{u_{\beta,t}},\omega) = e^{\beta u_{\beta,t}-t \beta h + (1-t)(\log v_2 -\beta \psi)}\omega^n,  \quad \chi_{u_{\beta,t}}\in \Upsilon_{g_2}(\omega).
\end{equation}
Here $\psi$ is defined by Lemma \ref{lem:fixed-reference}. It is obvious that we can take $u_{\beta,0}= \psi$ to be the solution to the above equation for $t=0$. Lemma \ref{lem:comparison} and Proposition \ref{prop:mixed-bound} imply that there exists a uniform constant $C$, independent of $t$ such that $u_{\beta,t}$ satisfies the a priori estimate:
\begin{equation*}
    \|u_{\beta,t}\|_{\infty}+ \|\nabla u_{\beta,t} \|_{\infty} + \|\ddc u_{\beta,t}\|_{\infty} \le C
\end{equation*}
This implies that $\lambda(\omega^{-1}\chi_{u_{\beta,t}})$ lies in a fixed compact set in $\Upsilon_{g_2}$. As a result, (\ref{e continuity}) is uniformly elliptic. Moreover,  $g_2(A_{u_{\beta,t}})^{1/d}$ is concave by \cite{FangMaIdealGarding}. Then, we can use complex Evans-Krylov estimate to get that for any $k\ge 2$ and $\alpha \in (0,1)$, there exists a constant $C_k$ independent of $t$ such that:
\begin{equation*}
    ||u_{\beta,t}||_{C^{k,\alpha}}\le C_k.
\end{equation*}
This implies the closedness of the continuity path (\ref{e continuity}). The openness of the continuity path follows from the implicit function theorem, using the fact that $\beta>0$. As a result, (\ref{e continuity}) is solvable for any $t \in [0,1]$. This concludes the proof.
\end{proof}

Go back to the estimates independent of $\beta$. By taking the limit, we get the following:

\begin{prop}\label{prop:envelope}
For every smooth real $h$, let $u_\beta$ be the solution of \eqref{eq:penalized}. Then as $\beta\to\infty$, there exists a subsequence of $u_{\beta}$ which converges in $C^{1,\alpha}$ to $u$ for all $0<\alpha<1$ and $D^2 u_{\beta}$ converges to $D^2u$ weakly in $L^p$ for all $1<p<\infty$. Then $u \leq h$ is a quasi-psh function, and
\[
\chi_u \in L^\infty, \qquad \lambda(\omega^{-1}\chi_u)\in \bar\Upsilon_{g_2} \quad \text{a.e.},
\qquad
\one_{\{u<h\}}\Big(g_2(\lambda(\omega^{-1}\chi_u))\Big) = 0
\quad \text{a.e.}
\]
\end{prop}

\begin{proof}
By Proposition \ref{prop:mixed-bound} and the standard elliptic estimate, $\|u_\beta\|_{W^{2,p}}\le C_p$ for all $p>1$. By Sobolev embedding theorem and the diagonal argument, we can find the required converging subsequence. Moreover, the uniform complex Hessian bound in \ref{prop:mixed-bound} implies that $\chi_u\in L^\infty$. So $u$ is quasi-psh. Since $\lambda(\omega^{-1}\chi_{u_\beta})\in \bar\Upsilon_{g_2}$ for all $\beta$ and $\bar\Upsilon_{g_2}$ is convex, by Mazur's lemma, we also see that $\lambda(\omega^{-1}\chi_u)\in \bar\Upsilon_{g_2}$ a.e.

By Lemma \ref{lem:comparison} and \eqref{eq:penalized}, $u_\beta\le h+\beta^{-1}\log M$. Let $\beta\to\infty$ implies that $u\le h$. Moreover, for any nonempty compact
$K\subset\{u<h\}$, there exists $\delta>0$ such that $\delta<\min_K(h-u)$. Then for $\beta$ in the subsequence and large enough, $\delta<\min_K(h-u_\beta)$ by the $C^{1,\alpha}$ convergence. Then $g_2(\lambda(\omega^{-1}\chi_{u_\beta}))=e^{\beta(u_\beta-h)}\le e^{-\beta\delta}$ on $K$. By Bedford-Taylor theory \cite{BedfordTaylorCapacity}, $g_2(\lambda(\omega^{-1}\chi_{u_\beta}))$ converges weakly to $g_2(\lambda(\omega^{-1}\chi_u))$. This implies that $\one_{\{u<h\}}\Big(g_2(\lambda(\omega^{-1}\chi_u))\Big) = 0$ a.e.
\end{proof}

In the proof, we have used Mazur's lemma:
\begin{lem}[Mazur]
If $V$ is a Banach space, and $x_i\rightharpoonup x\in V$, then for every $m$, there are $N_m$ and coefficients $a_{m,j}\ge0$ with $\sum_{j=m}^{N_m}a_{m,j}=1$ such that as $m\to\infty$, we have
\[
\|\sum_{j=m}^{N_m}a_{m,j}x_j-x\|_V\to 0.
\]
\end{lem}

\begingroup
\small
\bibliographystyle{plain}
\bibliography{references}

\begin{center}
\begin{minipage}{0.88\textwidth}
\small
\textbf{Gao Chen}\\[0.35em]
University of Science and Technology of China\\
No.\ 96 Jinzhai Road, Baohe District, Hefei, Anhui 230000, P.\,R.\ China\\[0.35em]
\href{mailto:chengao1@ustc.edu.cn}{\texttt{chengao1@ustc.edu.cn}}\\
\textbf{Junbang Liu}\\[0.35em]
Department of Mathematics\\
The Hong Kong University of Science and Technology\\
Clear Water Bay, Kowloon, Hong Kong\\[0.35em]
\href{mailto:junbangliu@ust.hk}{\texttt{junbangliu@ust.hk}}\\
\textbf{Sijie Nie}\\[0.35em]
University of Science and Technology of China\\
No.\ 96 Jinzhai Road, Baohe District, Hefei, Anhui 230000, P.\,R.\ China\\[0.35em]
\href{mailto:niesijie@mail.ustc.edu.cn}{\texttt{niesijie@mail.ustc.edu.cn}}
\end{minipage}
\end{center}
\begin{center}
\begin{minipage}{0.88\textwidth}
\small
\textbf{Santai Qu}\\[0.35em]
Beijing Institute of Mathematical Sciences and Applications\\
No. 544, Hefangkou Village Huaibei Town, Huairou District Beijing 101408, P.\,R.\ China\\[0.35em]
\href{mailto:qusantai@bimsa.cn}{\texttt{qusantai@bimsa.cn}}
\end{minipage}
\end{center}
\begin{center}
\begin{minipage}{0.88\textwidth}
\small
\textbf{Yulun Xu} (Appendix \ref{app:yulun-xu})\\[0.35em]
Department of Mathematics, University of Toronto\\
40 St.\ George Street, Toronto, ON M5S 2E4, Canada\\[0.35em]
\href{mailto:yulun.1.xu@gmail.com}{\texttt{yulun.1.xu@gmail.com}}
\end{minipage}
\end{center}

\endgroup
\end{document}